\documentclass[11pt]{article}

\usepackage[T1]{fontenc}
\usepackage{lmodern}
\usepackage[hmargin=0.9in,vmargin=1in]{geometry}
\usepackage{microtype}
\usepackage{amsmath,amssymb,amsthm}
\usepackage{enumitem}
\usepackage{graphicx}
\usepackage{xcolor}
\usepackage[hidelinks]{hyperref}

\graphicspath{{fig/}}
\allowdisplaybreaks[1]
\newtheorem{theorem}{Theorem}
\newtheorem{lemma}{Lemma}
\newtheorem{proposition}{Proposition}
\newtheorem{corollary}{Corollary}
\newtheorem{claim}{Claim}[theorem]
\theoremstyle{definition}
\newtheorem{assumption}{Assumption}
\newtheorem{definition}{Definition}
\theoremstyle{remark}
\newtheorem*{remark}{Remark}

\newcommand{\checktext}[1]{\textcolor{blue}{#1}}

\title{On the identifiability of autonomous stochastic differential equations from time marginals}
\author{%
  Penghao Yu\\
  Department of Mathematics\\
  National University of Singapore\\
  \texttt{penghaoyu@u.nus.edu}
  \and
  Qianxiao Li\\
  Department of Mathematics\\
  Institute for Functional Intelligent Materials\\
  National University of Singapore\\
  \texttt{qianxiao@nus.edu.sg}
}
\date{}

\begin{document}
\maketitle

\begin{abstract}
For a system driven by an autonomous stochastic differential equation,
we study whether the marginal laws over time from a single initial
distribution determine the state-dependent drift and diffusion matrix.
For SDE in $\mathbb R^d$, considering initial densities in  $BC^2(\mathbb R^d)$ equipped with the $\|\cdot\|_{BC^2}+\|\cdot\|_{L^1}$ norm, we prove that for each SDE with sufficiently smooth drift and diffusion satisfying uniform
ellipticity, a comeager set of initial densities
generates marginals that uniquely identify the SDE.
We also prove that for special cases, such as heat flow on the flat torus, such set of initial densities can be strengthened from being comeager to being $L^1$-open and dense. Numerical experiments support the recovery of the dynamics in practice. 
\end{abstract}

\section{Introduction}
In many population studies, observations at successive times come from
different individuals. In single-cell RNA sequencing, for example, gene
activity is estimated from RNA extracted from a cell, a procedure that
destroys the cell~\cite{sha2024reconstructing}. The measured gene
activities give the coordinates of a state vector, so measurements on a
group of cells at one time sample the marginal distribution of that state.

At observation times $0=t_0<\cdots<t_N$, write
$\widehat{\mu}_i=n_i^{-1}\sum_{j=1}^{n_i}\delta_{x_{ij}}$ for the
empirical distribution of the $n_i$ observations at time $t_i$.
We simulate from each snapshot to the next using an autonomous SDE
with drift $f_\theta$ and diffusion matrix $H_\theta$, and fit parameters
$\theta$ by minimizing the overall Wasserstein discrepancy between
the simulated and observed samples.

The theoretical problem is derived from the learning problem, we replace the empirical distributions
by the underlying temporal marginals of this evolution throughout
the observation interval. We study when the temporal marginals uniquely determine the drift and diffusion matrix of the SDE that governs the evolution.

It is known that identifiability can fail for some choices of the SDE and initial distribution.
For example, distinct SDEs starting from a common invariant distribution produce the same temporal marginals. For applications that rely on marginal
observations to study the dynamic, this motivates finding classes of dynamics and initial distributions for which unique recovery is possible. Guan et al.\ give such a
result for linear SDEs with additive noise, showing that the marginals
from a single initial law without certain rotational symmetries
determine both the drift and the diffusion~\cite{guan2026linear}. However, this result requires the restrictiveness of the linear class to hold, since even an
initial law without those rotational symmetries can be invariant under
distinct nonlinear SDEs~\cite{liu2026inversions}. This leaves open how
broadly nonlinear dynamics can be identified from the marginals of a
single evolution.

Some approaches distinguish SDEs by using more information than the marginals.
Botvinick-Greenhouse and Yang use multiple starting distributions to
identify the drift with known diffusion~\cite{botvinick2026transport},
and linear inverse modeling uses covariances between states at different
times~\cite{penland2019nyquist}. This will require preparing different
starting populations or linking measurements of the same cell across
times, both of which are beyond the observations available in many practical applications, such as in the single-cell RNA experiment described 
above. One can also obtain uniqueness from a single transient
evolution by restricting the admissible family of SDEs, as Guan et al.\ show for gradient drift and constant scalar diffusivity~\cite{guan2026gradient}, yet such assumptions are not practical for general problems.

With one observed evolution, the question can also be posed as an inverse
problem for the forward Kolmogorov equation. The spectral result of
Nakagiri and Yamamoto needs enough initial functions to excite each
eigenspace in independent directions, which a single initial function
cannot do when an eigenspace has dimension greater than
one~\cite{nakagiri1989identification}. Nguyen and Malysheva give a rank
condition on the observed densities that yields drift uniqueness with
known diffusion~\cite{nguyen2026beyond}, yet the question of which initial laws produce
enough variation is left unanswered in the paper.

\begin{figure}[!t]
    \centering
    \begin{minipage}[c]{0.69\linewidth}
        \centering
        \includegraphics[width=\linewidth]{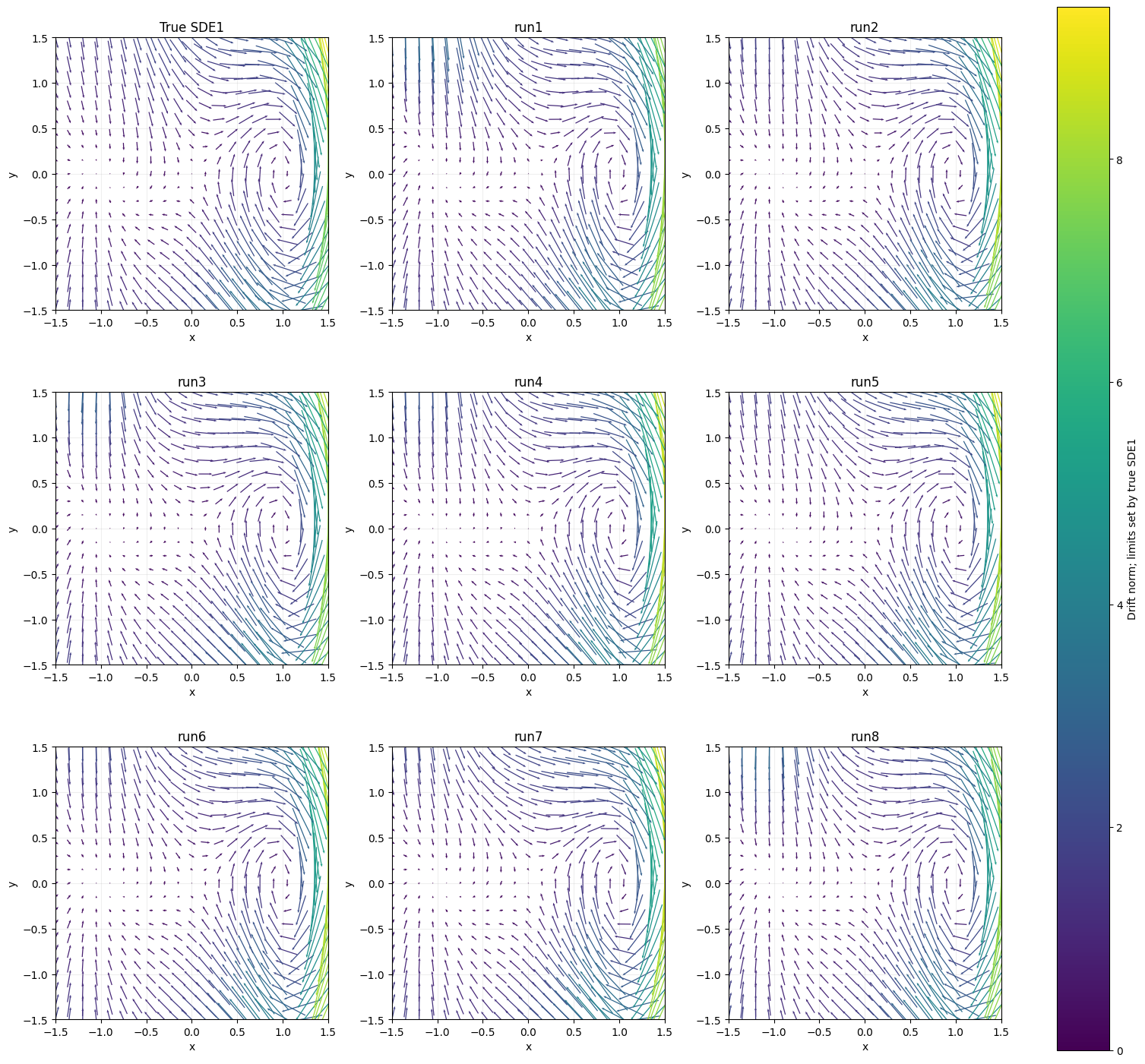}
    \end{minipage}\hfill
    \begin{minipage}[c]{0.26\linewidth}
        \centering
        \includegraphics[width=\linewidth,viewport=310 331 620 641,clip]{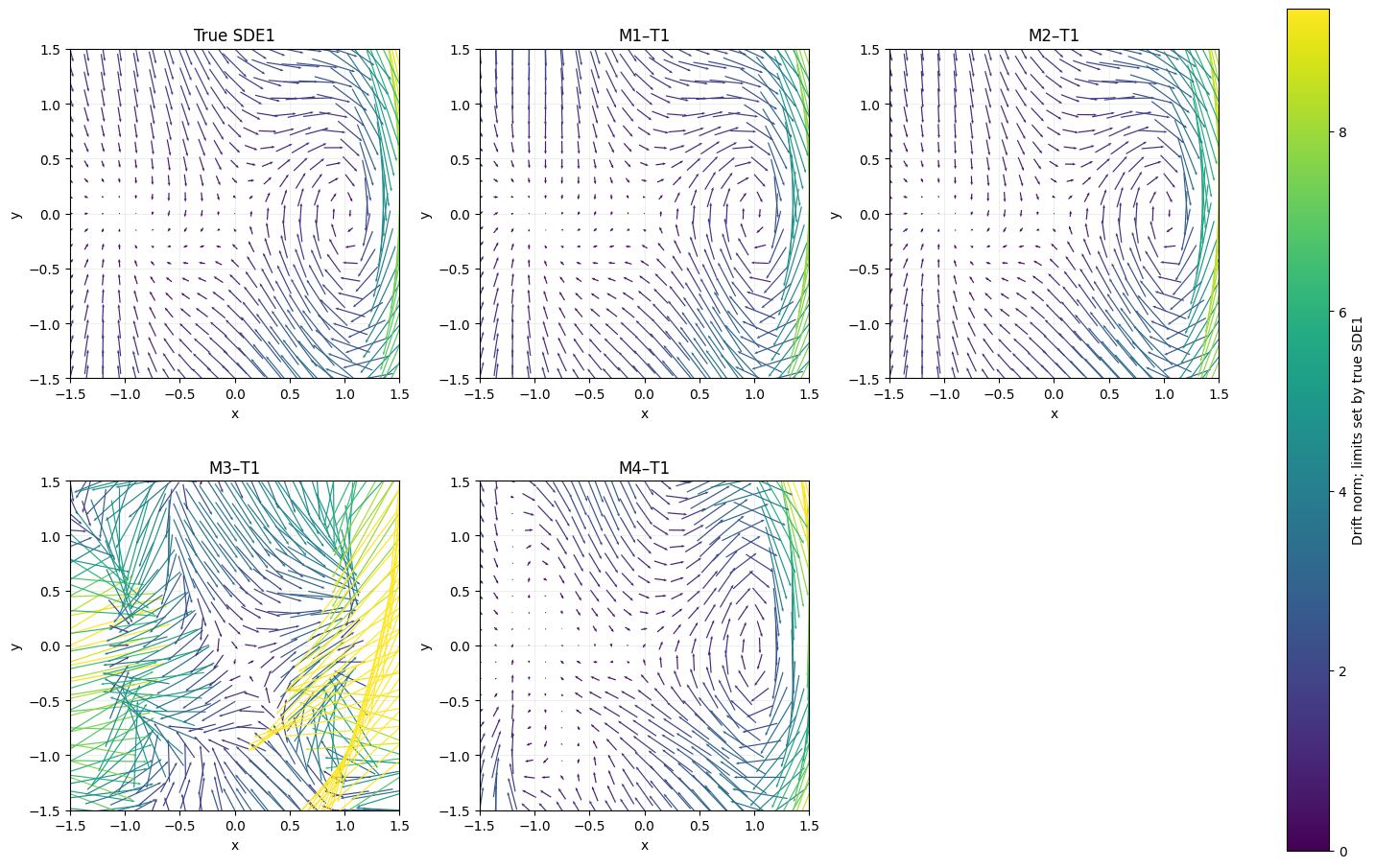}

        \smallskip
        \includegraphics[width=\linewidth,viewport=0 8 313 314,clip]{exp1_0924_learned_drift.png}
    \end{minipage}
    \caption{Drift recovery from simulated marginals of a two-dimensional
    SDE. Left, the reference drift and joint fits from eight different initial
    mixtures. Right, fits to the same transient marginals with learned
    diffusion (M1) and covariance fixed at $I_2$ (M3).}
    \label{fig:main1-intro-drift}
\end{figure}

To add more theory-guaranteed uniqueness in identifying the dynamical system, optimal transport (OT)
and Schr\"odinger bridge methods have been chosen in practice. OT methods
couple the populations observed at successive
times~\cite{schiebinger2019ot,sha2024reconstructing}, and a Schr\"odinger bridge selects a
path law relative to a reference process~\cite{lavenant2024toward}. These
constructions specify an interpolation over the observed interval, which is generally time dependent and requires additional evolution rules for extrapolation beyond observed time interval. 
Furthermore, the choice of reference also matters for recovery of the drift, with OT fixing zero diffusion and Schr\"odinger bridge choosing fixed reference path. However, fixing diffusion to different magnitude from that of the true diffusion will affect the recovery of drift, as shown in the right panel of Figure~\ref{fig:main1-intro-drift}. Also, both methods capture the curl-free component of the drift and can miss out the circulation in the underlying dynamics~\cite{nguyen2026beyond}.\par

Despite the unavailability of broader uniqueness results, 
simulations such as those of Yang et al.\ show that one can successfully fit both drift and diffusion from snapshots~\cite{yang2022ensemble}. In our experiment shown in the left panel of Figure~\ref{fig:main1-intro-drift}, the recovered drifts stay close to the reference drift across different initial laws, illustrating broader existence of joint recovery. Motivated by these experimental results, we study whether it can be proven theoretically that some uniqueness exists in joint recovery of drift and diffusion, with temporal marginals starting from a single initial distribution. 

Unlike the linear cases~\cite{guan2026linear},for a smooth, strictly positive initial density $\rho_0$ with globally
Lipschitz $\nabla\log\rho_0$, the SDE
$dX_t=\tfrac{c}{2}\nabla\log\rho_0(X_t)\,dt+\sqrt{c}\,dB_t$ has
invariant density $\rho_0$ for every $c>0$. When $X_0\sim\rho_0$,
varying $c$ produces distinct drift--diffusion pairs with identical
time marginals. While the linear class is sufficiently restrictive, however,
that one can choose initial densities that is invariant under no
nontrivial linear SDE as shown in~\cite{guan2026linear}.
Furthermore, in real problems, the initial distribution and the evolution dynamic are the intrinsic property of the system, where the observations describe this system's evolution from its initial distribution according of to its dynamic. To identify that system, it suffices that
its time marginals distinguish it from every other admissible SDE
started from the same distribution. We therefore study how widely this unique
identifiability holds for drift-diffusion-initial distribution triples.
To study identifiability, we use the Fokker--Planck equation, which
relates the unknown drift--diffusion pair to the time marginals over
the observation interval. We show that variation over time in the
density, its gradient, and its Hessian can supply enough independent
relations to determine the pair.

Our main result, Theorem~\ref{thm:main_comeager_identifiability}, allows
nonlinear drift and state-dependent diffusion on $\mathbb R^d$. For
each fixed sufficiently smooth, uniformly elliptic drift--diffusion
pair, the initial densities whose time marginals identify the pair
form a comeager subset of the probability densities in
$BC^2(\mathbb R^d)$, equipped with the norm
$\|\cdot\|_{BC^2}+\|\cdot\|_{L^1}$.

Heat flow on the $d$-dimensional flat torus provides a compact setting
in which we can strengthen the conclusion. In this case, the
identifying initial densities contain an open and dense subset in the
relative $L^1$ topology on probability densities
(Theorem~\ref{thm:main_open_dense_torus}).

Our results provides theoretical guarantee on uniquely identifying the autonomous SDE driving the evolution. The multi-dimensional non-linear drift and state-dependent diffusion provides a much larger choice of dynamics, and the wide existence of the drift-diffusion-initial distribution triple also makes it reasonable to assume that the underlying dynamical system falls into this class of unique identifiability. Joint learning of drift-diffusion pair enables capturing of circulation in the drift and avoids the effect of unmatched diffusion magnitude on the drift recovery. Furthermore, autonomous SDE provides a basis for extrapolation, with availability to provide predictions on the future evolution beyond the observed window. These advantages are demonstrated in the numerical experiments in Section~\ref{sec:main1-numerics}.

\section{Notation and preliminaries}
\label{sec:main1-preliminaries}

Fix an integer dimension $d\geq1$ and a time interval $[0,T]$ with $T>0$.
We write $E$ for the state space, taking
$E=\mathbb R^d$ for the first theorem and $E=\mathbb{T}^d$ for the second.
Here $\mathbb{T}^d=\mathbb R^d/\mathbb Z^d$ is the flat torus, which we
represent by the unit cube with periodic boundary conditions.

We write $\mathrm{Sym}_d$ for the real symmetric $d\times d$ matrices,
$\preceq$ for the Loewner order, and $|\cdot|$ for the Euclidean or
Frobenius norm as appropriate. For a multi-index $\alpha$, we write
$\partial^\alpha$ for the corresponding spatial derivative.

Let $dx$ denote Lebesgue measure on $\mathbb R^d$ and normalized
Lebesgue measure on $\mathbb{T}^d$. We write
\begin{equation}
    \mathcal P_{L^1}(E)
    = \left\{\rho\in L^1(E,dx) : \rho\geq 0\ \text{a.e.},\
                    \int_E \rho(x)\,dx=1\right\}
    \label{eq:main1-probability-densities}
\end{equation}
for the set of probability densities with respect to $dx$.

We write $BC^k(E)$ for the space of functions whose derivatives through
order $k$ are bounded and uniformly continuous, with norm
$\|u\|_{BC^k(E)}=\sum_{|\alpha|\leq k}\|\partial^\alpha u\|_\infty$.
For the Euclidean theorem, we use the class of initial densities
\begin{equation}
    \mathcal P'=\mathcal P_{L^1}(\mathbb R^d)\cap BC^2(\mathbb R^d),
    \qquad
    \|u\|_{BC^2+L^1}=\|u\|_{BC^2(\mathbb R^d)}+\|u\|_{L^1(\mathbb R^d)}.
\end{equation}
We give $\mathcal P_{L^1}(E)$ the relative $L^1$ topology and
$\mathcal P'$ the topology of the sum norm. A set is comeager if it
contains a countable intersection of open dense sets in the class under
consideration. Lemma~\ref{lem:P_prime_is_Baire} establishes that $\mathcal P'$
is complete, so every comeager subset of $\mathcal P'$ is dense by the
Baire category theorem.

For an initial density $\rho_0\in\mathcal P_{L^1}(E)$, consider the
autonomous SDE
\begin{equation}
    dX_t=f(X_t)\,dt+\sigma(X_t)\,dB_t,\qquad X_0\sim\rho_0.
    \label{eq:main1-sde}
\end{equation}
Here $B_t$ is a standard $d$-dimensional Brownian motion, $f$ is the
drift, and $\sigma$ is the diffusion. We write
$H=\sigma\sigma^\top$ for the diffusion matrix in the forward equation
and take $\sigma(x)=H(x)^{1/2}$, the symmetric positive semi-definite square root.
The notation $X_0\sim\rho_0$ means that $X_0$ has density $\rho_0$.
On $\mathbb{T}^d$, we use the periodic lifts of $f$ and $\sigma$ and
take the solution modulo $\mathbb Z^d$.

\begin{assumption}[Admissible drift--diffusion pairs]
\label{ass:admissible_coefficients}
We write $\mathcal{A}(E)$ for the class of pairs $(f,H)$ with
$f:E\to\mathbb R^d$ and $H:E\to\mathrm{Sym}_d$ that satisfy the
following conditions.
\begin{enumerate}[label=\textup{(A\arabic*)},leftmargin=*,itemsep=0.3em]
    \item The drift $f$ and diffusion $\sigma$ are globally
    Lipschitz. Thus they have at most linear growth on $\mathbb R^d$ and
    are bounded on $\mathbb{T}^d$ by periodicity.
    \item For some $\beta\in(0,1)$, $f\in C_{\mathrm{loc}}^{1,\beta}$ and
    $H\in C_{\mathrm{loc}}^{2,\beta}$. The first derivatives of $f$ and
    derivatives of $H$ of orders zero through two are bounded.
    \item There are constants $0<\lambda\leq\Lambda<\infty$ such that
    $\lambda I_d\preceq H(x)\preceq\Lambda I_d$ for every $x\in E$.
\end{enumerate}
\end{assumption}

The Lipschitz and growth bounds in (A1) give a unique global solution
of \eqref{eq:main1-sde}. For an admissible pair, we write
$P(x,t;f,H,\rho_0)$ for its marginal density and use $P(x,t)$ when the
triple is fixed. Let $\mathcal F$ be the forward Fokker--Planck operator
associated with $(f,H)$. With this notation, the density satisfies
\begin{equation}
    \partial_t P=\mathcal F P,\qquad
    \mathcal F q=-\sum_{i=1}^d\partial_i(f_iq)
                 +\tfrac12\sum_{i,j=1}^d\partial_{ij}(H_{ij}q),
    \qquad P(\cdot,0)=\rho_0.
    \label{eq:main1-fokker-planck}
\end{equation}
This equation holds in the weak sense and holds pointwise when (A2) is satisfied and that $P$ is
continuously differentiable in time and twice continuously differentiable
in space. The regularity assumption in (A2) allows us to expand the
forward operator in terms of the density, its gradient, and its Hessian.
The bounds in (A3) make the second-order part uniformly parabolic.
The lower bound prevents diffusion from degenerating in any direction as well as providing sufficient regularity in the density through the time interval, 
and the upper bound keeps the entries of $H$ in the second-order part of the Fokker--Planck equation uniformly bounded.

\subsection{The numerical problem}\label{sec:numerical-notation}
For the numerical problem of learning drift-diffusion pairs from snapshots on $\mathbb R^d$, let
$\theta\in\Theta\subseteq\mathbb R^p$ be the trainable parameters. We parameterize the drift by
$f_\theta\colon\mathbb R^d\to\mathbb R^d$ and the diffusion by
$\sigma_\theta\colon\mathbb R^d\to\mathbb R^{d\times d}$, and set
$H_\theta(x)=\sigma_\theta(x)\sigma_\theta(x)^\top$. For example, a
feedforward neural network (FFN) with one hidden layer has the form
$x\mapsto A_2 a(A_1x+b_1)+b_2$, where $a$ is the activation function acting componentwise and all the
weights and biases are included in trainable parameter $\theta$. For $\sigma_\theta$,
the $d^2$ outputs are arranged into a $d\times d$ matrix. We use
FFNs for the drift and for the learned state-dependent diffusion in
Section~\ref{sec:main1-numerics}.

To simulate the snapshot at $t_{i+1}$, we start from the observed
points at $t_i$ and evolve them by Euler--Maruyama algorithm. For a step of
length $\Delta s$, the update is
\begin{equation}
    Z_{k+1}=Z_k+f_\theta(Z_k)\,\Delta s
       +\sigma_\theta(Z_k)\sqrt{\Delta s}\,\xi_k,
    \qquad \xi_k\overset{\mathrm{iid}}{\sim}\mathcal N(0,I_d).
    \label{eq:main1-snapshot-prediction}
\end{equation}
We compare the empirical law $\mu$ of the simulated endpoints with
the empirical law $\nu$ of the observations at $t_{i+1}$ using the
squared $2$-Wasserstein distance
\begin{equation*}
    W_2^2(\mu,\nu)
      =\min_{\gamma\in\Pi(\mu,\nu)}\int |x-y|^2\,d\gamma(x,y),
\end{equation*}
where $\Pi(\mu,\nu)$ is the set of couplings of $\mu$ and $\nu$.

For efficient backpropagation, we use sliced Wasserstein as a
surrogate for $W_2$ and approximate its square using $L$ projection
directions,
\begin{equation}
    \mathrm{SW}_2^2(\mu,\nu)
    \approx \frac{1}{L}\sum_{\ell=1}^{L}
    W_2^2\bigl((\pi_{\omega_\ell})_\#\mu,
               (\pi_{\omega_\ell})_\#\nu\bigr),
    \label{eq:main1-sliced-wasserstein}
\end{equation}
where $(\pi_\omega)_\#\mu$ is the law of $\omega^\top X$ for
$X\sim\mu$ and $\omega$ is a unit direction. Each one-dimensional
comparison is computed by sorting the projected samples, which
makes it inexpensive to differentiate through the simulated
endpoints. As the training loss, we sum the squared discrepancies $\mathrm{SW}_2^2$ over successive slices used in training, weighting each term by the time between the two slices.

\section{Main results}
\label{sec:main1-results}

\subsection{Identifiability and non-degeneracy}

We observe the time marginals $P(\cdot,t)$ for $0\leq t\leq T$ from a
single initial density $\rho_0 = P(0,\cdot)$ and study whether they determine the
admissible drift--diffusion pair $(f,H)$. The information comes from how
the marginal density changes under the given pair, so we formulate
identifiability for the triple $(f,H,\rho_0)$.

\begin{definition}[Identifiable triple]
\label{def:notation_good_triple}
Let $(f,H)\in\mathcal{A}(E)$ and $\rho_0\in\mathcal P_{L^1}(E)$. We say
that $(f,H,\rho_0)$ is identifiable on $[0,T]$ if equality of the
marginals
\begin{equation}
    P(\cdot,t;f,H,\rho_0)
      =P(\cdot,t;\widetilde f,\widetilde H,\widetilde\rho_0)
      \quad\text{for every }t\in[0,T]
\end{equation}
with those of any admissible competing triple implies that
$f(x)=\widetilde f(x)$ and $H(x)=\widetilde H(x)$ for every $x\in E$,
and that $\rho_0=\widetilde\rho_0$ almost everywhere on $E$.
\end{definition}

When $P$ is continuously differentiable in time and twice continuously
differentiable in space, we can expand the forward operator in
\eqref{eq:main1-fokker-planck} pointwise as
\begin{equation}
    \mathcal F P
    = \left(\tfrac12\sum_{i,j=1}^d \partial_{ij}H_{ij}
                          -\nabla\cdot f\right)P
      +(\operatorname{div}H-f)\cdot\nabla_x P
      +\tfrac12 H:\nabla_x^2 P .
    \label{eq:main1-pointwise-fp}
\end{equation}
Here $(\operatorname{div}H)_i=\sum_{j=1}^d\partial_j H_{ij}$ and
$A:B=\sum_{i,j=1}^d A_{ij}B_{ij}$. At a fixed point $x$, the scalar,
vector, and symmetric matrix multiplying $P$, $\nabla_x P$, and
$\nabla_x^2P$ in \eqref{eq:main1-pointwise-fp} depend only on the pair
$(f,H)$ in a neighborhood of $x$. Thus each time gives an equation for the
same unknown terms, with $\partial_tP(x,t)$ determined by the marginal densities over the
observation interval.

Let $\mathrm{upper}(A)$ list the upper-triangular entries of
$A\in\mathrm{Sym}_d$ in a fixed order. For a fixed triple $(f,H,\rho_0)$
and point $x\in E$, let $I_x$ be the set of times $t\in(0,T)$ at which
$P(\cdot,t)$ is twice continuously differentiable on a neighborhood of $x$. For $t\in I_x$, we define
\begin{equation}
    G(x,t;f,H,\rho_0)
       =\bigl(P,\nabla_x P,\mathrm{upper}(\nabla_x^2 P)\bigr)(x,t)
       \in\mathbb R^D,\qquad D=1+d+\tfrac{d(d+1)}2 .
    \label{eq:main1-spatial-jet}
\end{equation}

\begin{definition}[Non-degeneracy]
\label{def:notation_very_good_triple}
The triple $(f,H,\rho_0)$ is non-degenerate at $x\in E$ if
\begin{equation}
    \operatorname{span}\{G(x,t;f,H,\rho_0):t\in I_x\}=\mathbb R^D.
    \label{eq:main1-rank}
\end{equation}
We call such an $x$ a non-degenerate point.
The triple is non-degenerate if its non-degenerate points are dense in $E$.
\end{definition}

\begin{remark}
For Theorem~\ref{thm:main_comeager_identifiability} on $\mathbb R^d$,
Lemma~\ref{lem:mending_full_regularity} with $k=2$ gives the required
regularity for every $\rho_0\in\mathcal P'$. For the torus heat flow in
Theorem~\ref{thm:main_open_dense_torus}, convolution with the periodic
heat kernel gives a smooth density at positive times for every $L^1$
initial density. Thus, in both theorems, $I_x=(0,T)$ for every $x\in E$,
so $G(x,t;f,H,\rho_0)$ is well defined on $E\times(0,T)$.
\end{remark}

At a non-degenerate point, one can choose $D$ time points in $I_x$ at which
the vectors in \eqref{eq:main1-spatial-jet} are linearly independent.
For a classical solution, the forward equations at these times determine
$H(x)$ and $\operatorname{div}H(x)-f(x)$. By continuity of $H(x)$, the diffusion matrix $H$ can be fully determined by its values at non-degenerate points, which is a dense set of points. The knowledge of $H$ determines
its divergence and hence the drift $f$. This implies that non-degeneracy can lead to identifiability, as characterized in Proposition~\ref{prop:main1-rank} below.  When the marginals are stationary, the spatial data
are the same at every time, so repeated observations provide a single equation at each point and resulting in loss of information \cite{guan2026gradient,liu2026inversions}.

\begin{proposition}[Non-degeneracy implies identifiability]
\label{prop:main1-rank}
Suppose the density of an admissible triple is $C^{1,2}$ in time and space
on $(0,T)\times E$. If the triple is non-degenerate, then it is identifiable.
\end{proposition}

We defer the proof to Section~\ref{app:main1-euclidean}.

\subsection{Generic identifiability}
\label{sec:main1-euclidean}

For a fixed admissible pair $(f,H)$ on $\mathbb R^d$, we study the
initial densities in $\mathcal P'$ that identify this pair. Sufficient regularity allows the application of Proposition~\ref{prop:main1-rank},
so the identifying set contains every $\rho_0$ for which
$(f,H,\rho_0)$ is non-degenerate. It therefore suffices to show that
the non-degenerate initial densities are comeager in $\mathcal P'$.

\begin{theorem}[Comeager identifiability on $\mathbb R^d$]
\label{thm:main_comeager_identifiability}
Let $m=2D+2$, with $D$ as in \eqref{eq:main1-spatial-jet}, and let
$(f,H)\in\mathcal{A}(\mathbb R^d)$. Assume in addition that
$f\in C^{m+1}$ and $H\in C^{m+2}$, with all positive-order derivatives
through these respective orders bounded. The initial densities
$\rho_0\in\mathcal P'$ for which $(f,H,\rho_0)$ is non-degenerate on $[0,T]$
form a comeager subset of $\mathcal P'$ in the $BC^2+L^1$ norm.
Consequently the identifiable initial densities are also comeager in
$\mathcal P'$.
\end{theorem}

\paragraph{Proof outline.}
We use Palczewski's theorem on Feynman--Kac representation~\cite{palczewski2023}, stated
as Theorem~\ref{thm:mending_palczewski_classical}, to
construct a $C^{1,2}$ solution of the Fokker--Planck equation on
$(0,T)\times\mathbb R^d$. Lemma~\ref{lem:mending_density_identification} then
identifies this solution as the marginal density $P(x,t)$ of the
original SDE.

Palczewski's interior derivative estimates
(Theorem~\ref{thm:mending_palczewski_derivatives}) give higher spatial
regularity of $P$ for $0<t<T$ when the drift, diffusion matrix, and
initial density have sufficiently many bounded spatial derivatives.
Lemma~\ref{lem:mending_full_regularity} then extends this regularity to
$t=0$, allowing us to use the forward equation to obtain the right
time derivatives of $G(x,t)$ needed for its Taylor expansion at $t=0$.

The central step is Theorem~\ref{thm:existence_of_very_good_point_at_x},
which constructs, for each $x$, a Schwartz probability density $\rho_x$
that makes $x$ a non-degenerate point of $(f,H,\rho_x)$. Prescribing
its spatial derivatives at $x$ through order $2D$ makes
$\partial_t^jG(x,0)$ for $0\leq j<D$ a basis of $\mathbb R^D$.
The Taylor remainder uses spatial regularity through order $m=2D+2$,
and its bound gives full rank at positive times. The use of local derivatives makes this construction
independent of a discrete spectral expansion (cf.~\cite{nakagiri1989identification}).

The resulting densities can be combined to impose non-degeneracy at
every point of a finite grid. Lemmas~\ref{lem:finite_very_good_grid_dense}
and~\ref{lem:finite_very_good_grid_open} show that the initial densities
non-degenerate on a given grid form an open dense set. Intersecting these
sets over a countable family of grids whose union is dense in
$\mathbb{R}^d$ yields the comeager set of initial densities in
Theorem~\ref{thm:very_good_densities_are_comeager}.

The proof is given in Section~\ref{app:main1-euclidean}.

By Lemma~\ref{lem:P_prime_is_Baire}, $\mathcal P'$ is complete in
the sum norm, so the non-degenerate initial densities are dense
in that norm. Since convergence in this norm implies
$L^1$ convergence and $\mathcal P'$ is itself $L^1$-dense in
$\mathcal P_{L^1}(\mathbb R^d)$, we obtain the following corollary.

\begin{corollary}[$L^1$ density]
\label{cor:main1-l1-dense}
For each pair in Theorem~\ref{thm:main_comeager_identifiability}, its
non-degenerate initial densities in $\mathcal P'$ are dense in
$\mathcal P_{L^1}(\mathbb R^d)$ in the $L^1$ norm.
\end{corollary}

The conclusion cannot in general be strengthened to identification for
every initial density in $\mathcal P'$. For example, the pairs
$(f(x),H(x))=(-x,2I_d)$ and $(\widetilde f(x),\widetilde H(x))=(-2x,4I_d)$
give the same stationary marginals from a standard Gaussian initial law.
Simple conditions such as nonstationary alone is also insufficient, as the pairs
$f_a(x_1,x_2)=a(x_2,-x_1)$ and
$H_a=\bigl(\begin{smallmatrix}3&-a\\-a&3\end{smallmatrix}\bigr)$
for $a=1,2$ give the same nonstationary marginals starting from
$0.3\mathcal N(0,\operatorname{diag}(1,2))
 +0.7\mathcal N(0,\operatorname{diag}(2,3))$.

\begin{figure}[!t]
    \centering
    \includegraphics[width=0.73\linewidth]{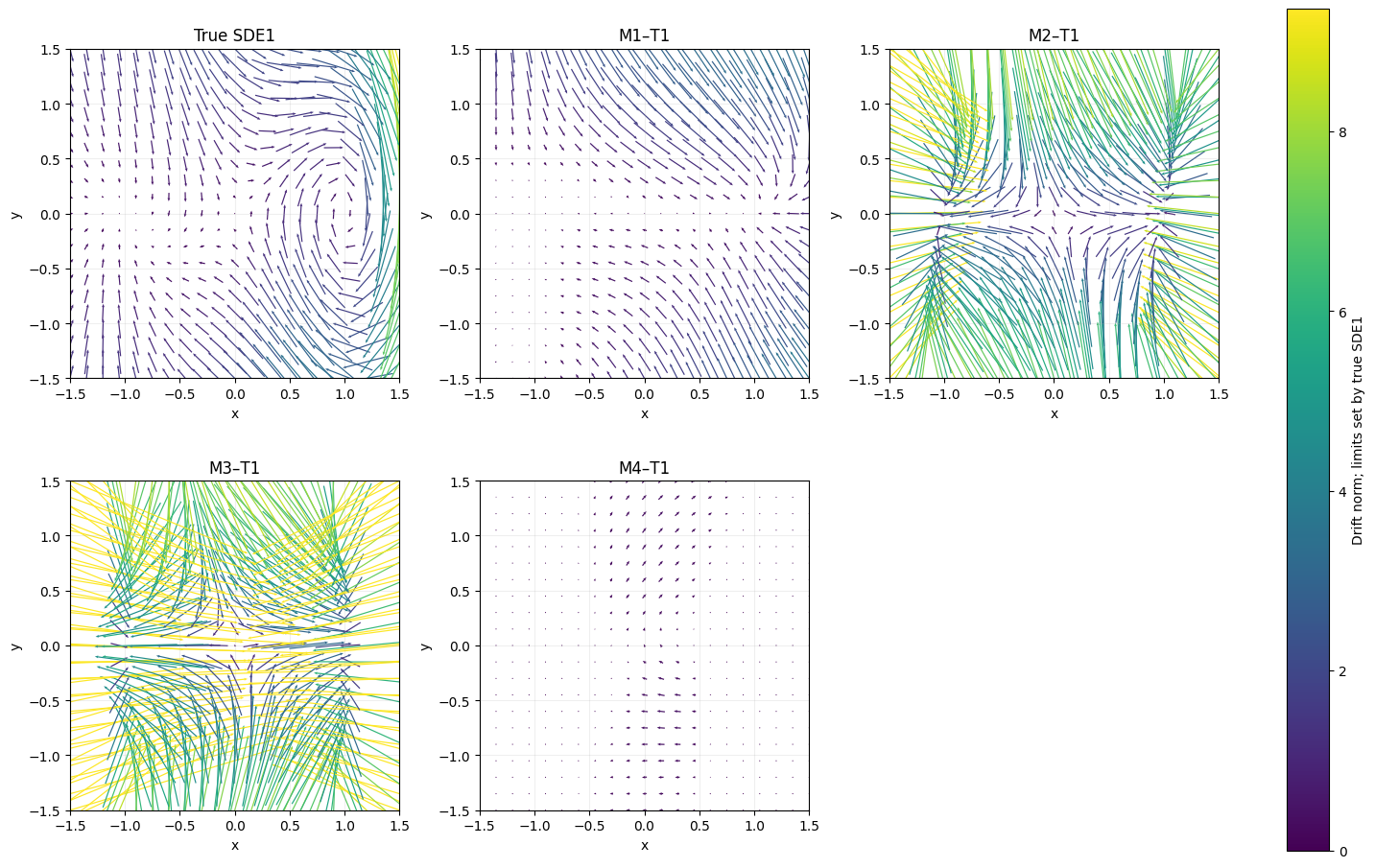}

    \smallskip
    \includegraphics[width=0.84\linewidth]{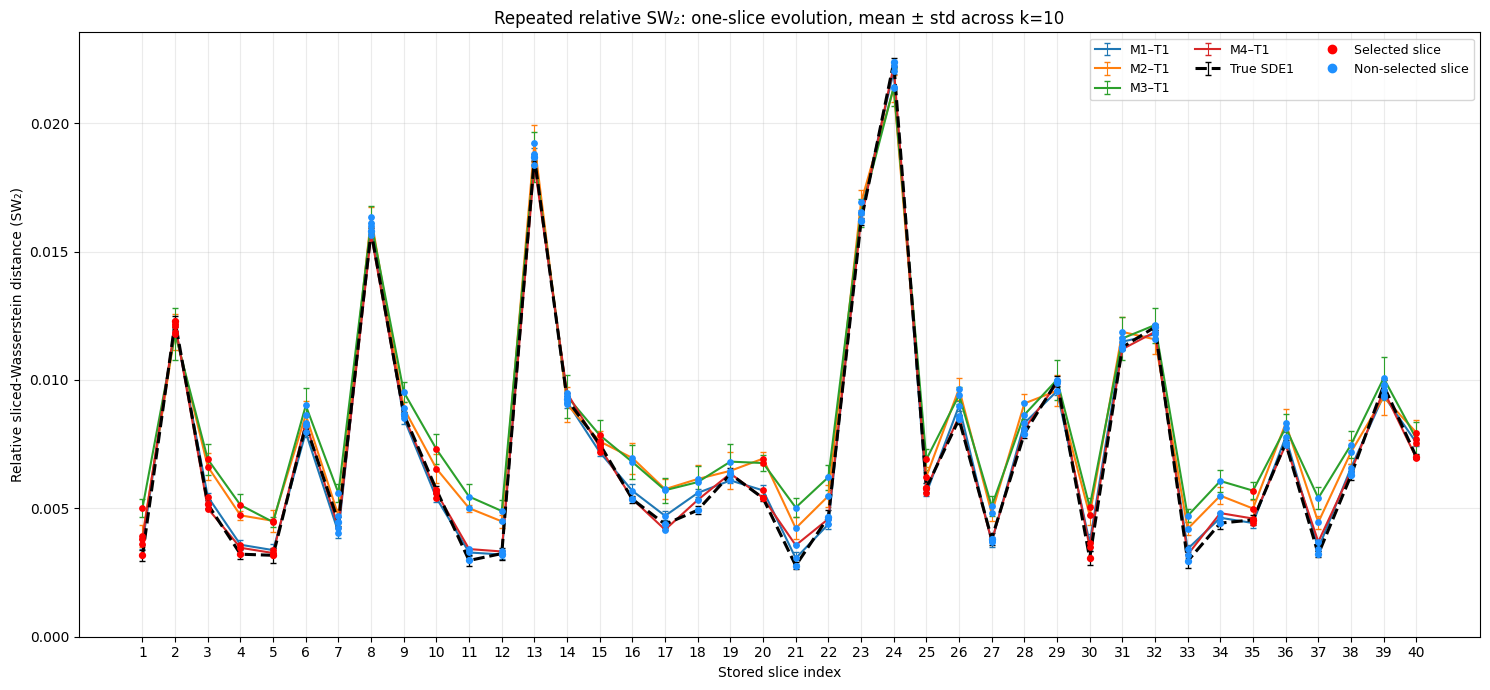}
    \caption{Recovery for \eqref{eq:main1-constant-sde} from an initial law close to the invariant distribution.
    Top, the true drift and four fitted drifts.
    Bottom, the one-step sliced Wasserstein distance $\mathrm{SW}_2$
    from each predicted marginal to the next empirical marginal, restarting
    the simulation at each recorded time. The dashed black curve is the
    reference SDE. Error bars show the standard deviation over ten
    simulation trials. Red markers indicate times used in training and blue
    markers indicate held-out times.}
    \label{fig:main1-equilibrium}
\end{figure}

Figure~\ref{fig:main1-equilibrium}
illustrates the related difficulty for numerical recovery in the
SDE with the following drift and diffusion matrix when starting very close to the invariant distribution. 
\begin{equation}
    f_*(x,y)=
    \begin{pmatrix}
        \tfrac15x(1-x^2)+y(1+\sin x)\\
        -y+2x(1-x^2)(1+\sin x)
    \end{pmatrix},
    \qquad H_*=\operatorname{diag}(1/50,1/5).
    \label{eq:main1-constant-sde}
\end{equation}
Starting from a nearly invariant density, the fitted drifts differ
substantially from the reference drift even though their one-step
marginal errors are comparable to those of the reference SDE. Section~\ref{sec:main1-state-independent} gives the details of this experiment.

The theorem allows drift--diffusion pairs of finite-order smoothness
and includes the linear SDEs with constant positive-definite diffusion
matrices studied by Guan et al.~\cite{guan2026linear}. The class in the
theorem is also dense among continuous pairs with positive-semidefinite
diffusion matrices in the topology of uniform convergence on compact
sets.
In contrast, linear drifts form a finite-dimensional closed
subspace, while for the gradient drifts studied by
Guan et al.~\cite{guan2026gradient}, zero circulation is preserved under uniform convergence. Thus, when $d\geq 2$,
a drift that is nonlinear and has nonzero circulation in a compact set cannot be uniformly approximated by
either class.It remains open whether the regularity requirement in Theorem~\ref{thm:main_comeager_identifiability} can be reduced while maintaining the same genericity, yet this finite order smoothness already contains the $C^{\infty}$ class, which is commonly assumed regarding real world problems. The use of higher
derivatives in the present proof is described in
the proof outline above.

Joint identification of drift-diffusion pair can fail for stationary marginals~\cite{liu2026inversions},
and distinct drifts with the same diffusion can produce identical
marginals even as those marginals vary in time~\cite{hashimoto2016population}.
These ambiguities make it natural to expect that recovery will require
further information. Many methods based on marginals take the diffusion
as known~\cite{guan2026gradient}, and linear inverse modeling uses
cross-time covariances~\cite{penland2019nyquist}.
Theorem~\ref{thm:main_comeager_identifiability} shows that even with
nonlinear drift and unknown state-dependent diffusion, the marginals throughout a single evolution can determine both the drift and the diffusion for a comeager set of initial densities, providing a theoretical counterpart to the numerical recoveries.

In practice, the initial density is estimated from finite samples,
so it matters whether small errors in the estimate affect
identifiability. An open set of identifying initial densities ensures
that sufficiently accurate estimates of any density in the set still
identify the same drift--diffusion pair. Establishing such openness
on $\mathbb R^d$ is difficult because the allowable perturbation may
shrink to zero far from the origin. Heat flow on the flat torus
$\mathbb{T}^d$ provides a compact setting in which we can strengthen
the $L^1$ density conclusion of Corollary~\ref{cor:main1-l1-dense}
to an open dense set of identifying initial densities.

\begin{theorem}[Open dense identifiability for the torus heat flow]
\label{thm:main_open_dense_torus}
Let $f=0$ and $H=I_d$ on $\mathbb{T}^d$. There exists a 
$L^1(\mathbb{T}^d)$-open and dense set $\mathcal U\subset\mathcal P_{L^1}(\mathbb{T}^d)$
such that $(0,I_d,\rho_0)$ is identifiable on $[0,T]$ for every
$\rho_0\in\mathcal U$.
\end{theorem}

\paragraph{Proof outline.}
For heat flow, $P(x,t)$ can be written explicitly when the initial
density is a periodized Gaussian mixture.
We first approximate a target density by such a mixture.
Lemma~\ref{lem:ext_on_torus} supplies a second mixture to add with small
weight, making the resulting density
non-degenerate at every point on the torus $\mathbb{T}^d$ while keeping it close to the target.
Compactness gives a uniform positive margin for the rank condition.
At positive times the heat-kernel formula controls the change in
$G(x,t)$ by the $L^1$ change in the initial density, so each
constructed mixture has an $L^1$ neighborhood of non-degenerate
densities. The union of these neighborhoods is open and dense, and
Proposition~\ref{prop:main1-rank} gives identifiability throughout it.

The constructive proof of Theorem~\ref{thm:main_open_dense_torus} is given in Section~\ref{sec:main1-proof-torus}
(Theorem~\ref{thm:open_and_dense_on_torus}). The open and dense conclusion holds in the full space of integrable initial
densities, which includes those without the differentiability required
in $\mathcal P'$. This suggests that unique identification can also
hold for less regular initial densities, and indicates that identifications may show robustness to small errors introduced by measurements.

\section{Numerical experiments}
\label{sec:main1-numerics}

In the numerical recovery of drift-diffusion pair, the setting differs from the theoretical setup as shown in Section~\ref{sec:numerical-notation}. To examine whether joint recovery is feasible in the actual numerical setting, we train FFN drift and diffusion to learn from the snapshots using the fitting procedure in Section~\ref{sec:numerical-notation}, where only finitely many
unpaired snapshots of sample points are provided. 

Motivated by
Theorem~\ref{thm:main_comeager_identifiability}, the first experiment
tests recovery across initial laws to examine whether unique recovery works in practice for a number of initial distributions, and examines how proximity to
the invariant distribution affects this recovery, in light of the stationary ambiguity discussed
in Section~\ref{sec:main1-euclidean}. The second experiment tests
whether joint fitting can recover the magnitude of a state-dependent
diffusion, with comparisons to also examine how the diffusion magnitude and its dependence on the state affect drift recovery and extrapolation.

\paragraph{Data generation.}
Starting from i.i.d.\ samples of the initial laws specified in each experiment below, we
simulate each reference SDE using Euler--Maruyama algorithm
\eqref{eq:main1-snapshot-prediction}. With recording interval $h=0.2$ between neighboring slices,
we use step size $\Delta s=h/10=0.02$ and record $41$ slices, indexed
by $k=0,\ldots,40$ at times $kh$. 

\paragraph{Training.}
We train on selected slices and reserve the rest for validation.
For each successive pair of selected training slices, we use Euler--Maruyama
with the model drift $f_\theta$ and diffusion $\sigma_\theta$ to evolve from the samples of the earlier slice, obtaining the predicted marginal corresponding to the time of the later slice.
The loss function sums the $\mathrm{SW}_2^2$ discrepancies between the predicted
and reference marginals, weighted by elapsed time as in
Section~\ref{sec:numerical-notation}, where the training on parameter $\theta$ aims to minimize this loss function. The state-independent diffusion experiment and
scheduler T1 of the state-dependent diffusion experiment use step size $h/10$ throughout. Schedule T2 of the state-dependent experiment uses steps
$h$, $h/2$, $h/5$, and $h/10$ over successive $10\%$, $20\%$, $20\%$,
and $50\%$ of the training epochs.

\paragraph{Validation.}
We report the unsquared $\mathrm{SW}_2$ discrepancy on held-out validation slices. One-step
predictions start from the preceding reference slice. Beyond the time interval seen in training,
we also simulate reference marginals through slice~$120$ ($T=24$) for one-step
comparisons and rollouts, which start from the initial samples all the way to slice~$120$ to test the extrapolation ability of the learned model.

\subsection{State-independent diffusion}
\label{sec:main1-state-independent}

Writing $Z_t=(X_t,Y_t)^\top$, the reference SDE from
\eqref{eq:main1-constant-sde} is
\begin{equation*}
    dZ_t=
    \begin{pmatrix}
        \tfrac15 X_t(1-X_t^2)+Y_t(1+\sin X_t)\\
        -Y_t+2X_t(1-X_t^2)(1+\sin X_t)
    \end{pmatrix}\,dt
    +\operatorname{diag}\bigl(1/\sqrt{50},1/\sqrt{5}\bigr)\,dB_t .
\end{equation*}

\paragraph{Transient initial laws.}
For each of the eight fits, we draw a new set of weights and take
\begin{equation}
    Z_0\sim \sum_{i=1}^7 a_i\rho_i,\qquad
    a_i=\frac{u_i}{\sum_{j=1}^7 u_j},\qquad
    u_i\overset{\mathrm{iid}}{\sim}\mathrm{Unif}(0,1).
    \label{eq:main1-initial-mixture}
\end{equation}
The first six component laws are
\begin{equation*}
    \begin{aligned}
        \rho_1 &= \mathcal N((-1,0),I_2), & \rho_2 &= \mathcal N((1,0),I_2),\\
        \rho_3 &= U((0,0),1), & \rho_4 &= U((-0.5,0),3),\\
        \rho_5 &= U((0.5,0),3), & \rho_6 &= U((0,0),3),
    \end{aligned}
\end{equation*}
where $U(c,r)$ is the uniform law on the disk of radius $r$ centered
at $c$. We obtain $\rho_7$ by evolving draws from $\rho_1$ for time
$80h=16$ under the reference SDE using the same Euler--Maruyama step.
The resulting law is close to the invariant distribution. At each
recording time, we resample from the seven component pools in the
same mixture proportions. For each mixture we fit the drift $f_\theta$ and
diffusion $\sigma_\theta$ jointly using slice indices
$\{0,1,2,3,4,5,10,15,20,30,40\}$.

\begin{figure}[!htbp]
    \centering
    \includegraphics[width=0.87\linewidth]{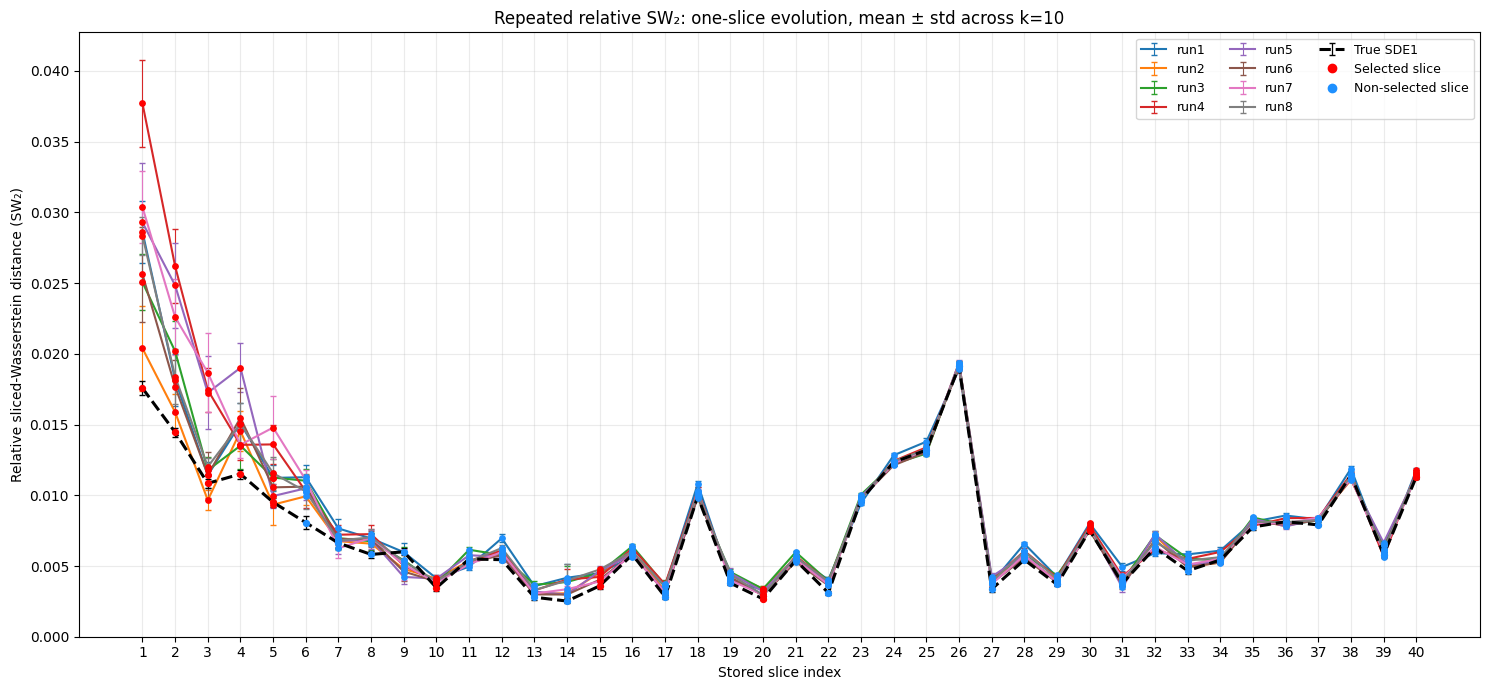}

    \smallskip
    \includegraphics[width=0.81\linewidth]{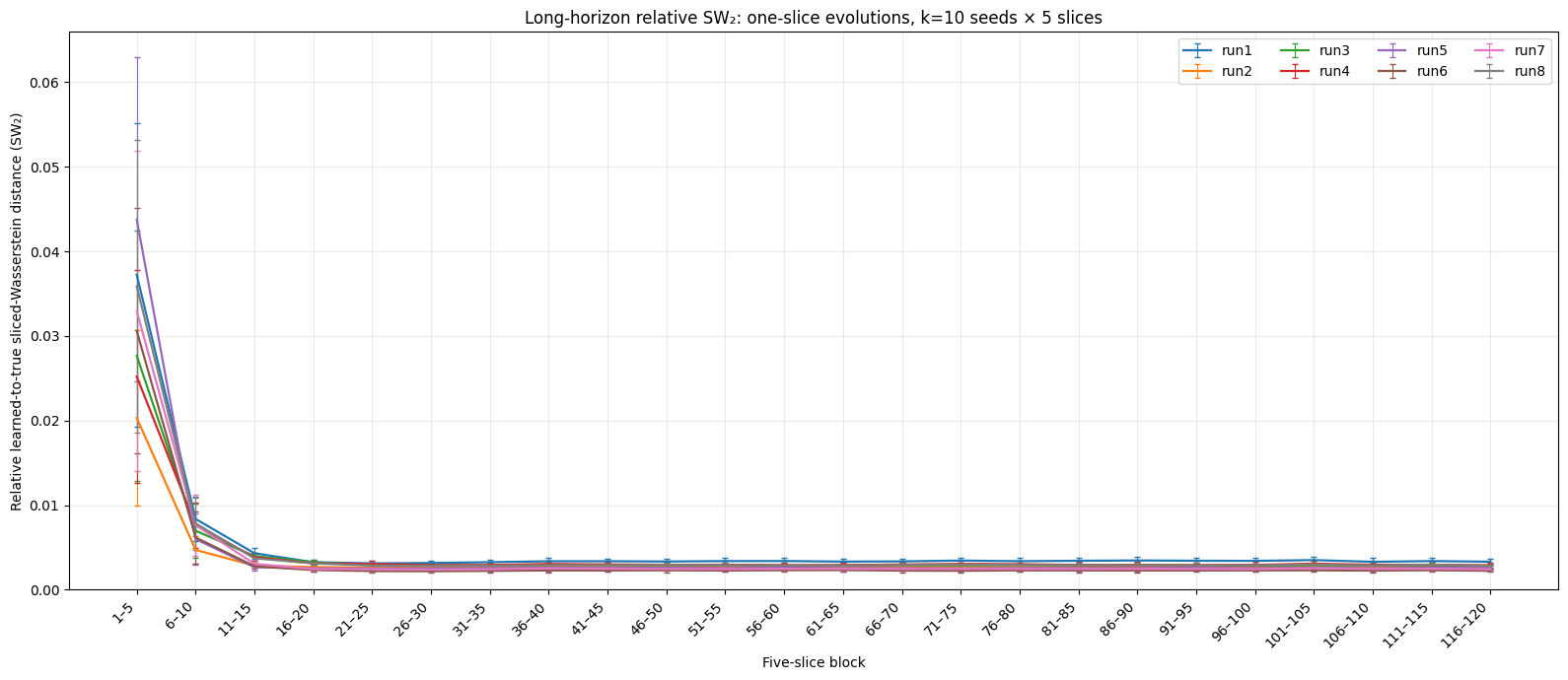}
    \caption{One-step errors for the eight fits of
    \eqref{eq:main1-constant-sde}. Top, $\mathrm{SW}_2$ distances to
    the next empirical marginal through slice~40, evaluated on the
    first mixture. The dashed black curve uses the
    reference SDE. Red markers denote slices used in training and blue markers
    denote held-out times. Bottom, one-step errors against simulated reference
    marginals through slice~120 ($t=24$), grouped in blocks of five
    slices. Curves show means with one-standard-deviation error bars
    over ten trials.}
    \label{fig:main1-mixtures}
\end{figure}

The left panel of Figure~\ref{fig:main1-intro-drift} shows that the
fitted drifts reproduce the main features of the reference field.
On the first mixture, their held-out one-step errors after the early
transient are comparable to those of the reference SDE
(Figure~\ref{fig:main1-mixtures}). The right panel of
Figure~\ref{fig:main1-intro-drift} shows a separate transient comparison
between joint fitting and fixing $H_\theta=I_2$, using training slices
$\{0,1,2,3,4,5,10,15,20,25,30,35,40\}$.

\paragraph{Initialization near the invariant distribution.}
We use $\rho_7$ as the initial law and fit four models on slices
$\{0,1,2,3,4,5,10,15,20,25,30,35,40\}$. The four models differ only in diffusion $\sigma_\theta$, which are set to FFN, trainable constant matrix, $I_2$ and $0$. The fitted drifts differ
substantially from the reference field despite one-step errors on
held-out slices comparable to those of the reference SDE
(Figure~\ref{fig:main1-equilibrium}).

Recovery across the transient mixtures gives a numerical analogue of
the generic identifiability result in
Theorem~\ref{thm:main_comeager_identifiability}. The fits from $\rho_7$
illustrate how the loss of temporal information behind the stationary
ambiguity in Section~\ref{sec:main1-euclidean} can affect recovery in
practice. The fixed-diffusion comparison also shows that an incorrect
diffusion magnitude can distort the recovered drift even when the
reference diffusion is constant.

\clearpage
\subsection{State-dependent diffusion}
\label{sec:main1-state-dependent}
Theorem~\ref{thm:main_comeager_identifiability} shows that the full
marginal evolution can identify the drift and a state-dependent
diffusion matrix jointly. We then examine how well this joint recovery
works in practice in the case of state-dependent reference diffusion. We use the trace of the
diffusion matrix to assess whether the fit captures how diffusion
magnitude varies with the state. We start from the uniform
distribution on $[-1,1]^2$. The reference drift--diffusion pair is
\begin{equation}
    f_*(x,y)=
    \begin{pmatrix}
      -\tfrac12x+\tfrac1{10}y\\
       \tfrac1{10}x-\tfrac12y
    \end{pmatrix},
    \qquad
    H_*(x,y)=\tfrac15\operatorname{diag}\bigl((1-x^2)_+,(1-y^2)_+\bigr).
    \label{eq:main1-variable-sde}
\end{equation}
where $a_+=\max(a,0)$.

We compare a learned state-dependent diffusion (M1) with a learned
constant diffusion (M2), fitting the drift in both cases under
schedules T1 and T2. Both schedules use slices $\{0,1,2,3,4,5,10,15,20,30,40\}$.

\begin{figure}[!htbp]
    \centering
    \begin{minipage}[t]{0.48\linewidth}
        \centering
        \includegraphics[width=\linewidth]{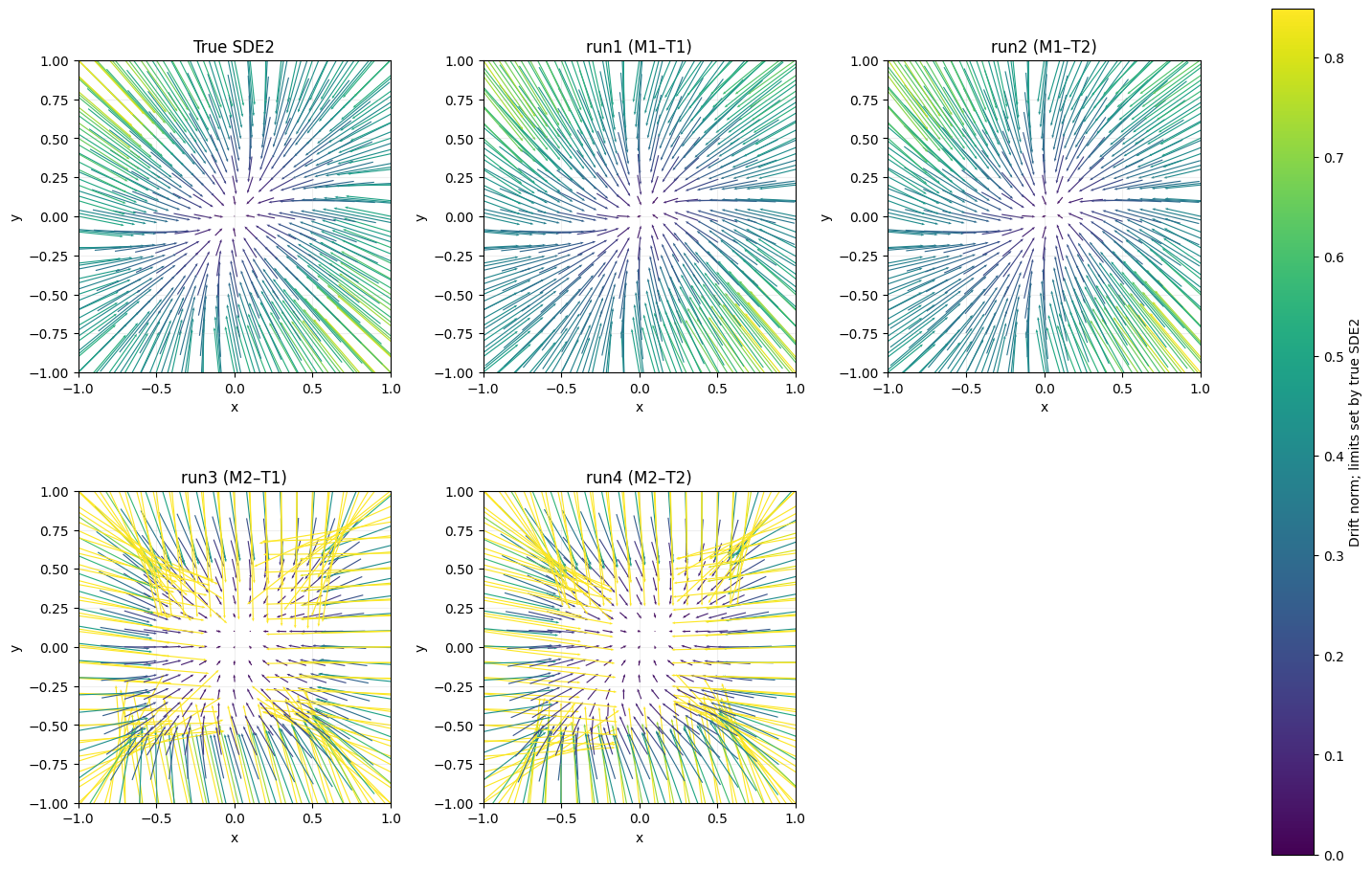}\\[-0.1em]
        \small (a) Drift field
    \end{minipage}\hfill
    \begin{minipage}[t]{0.48\linewidth}
        \centering
        \includegraphics[width=\linewidth]{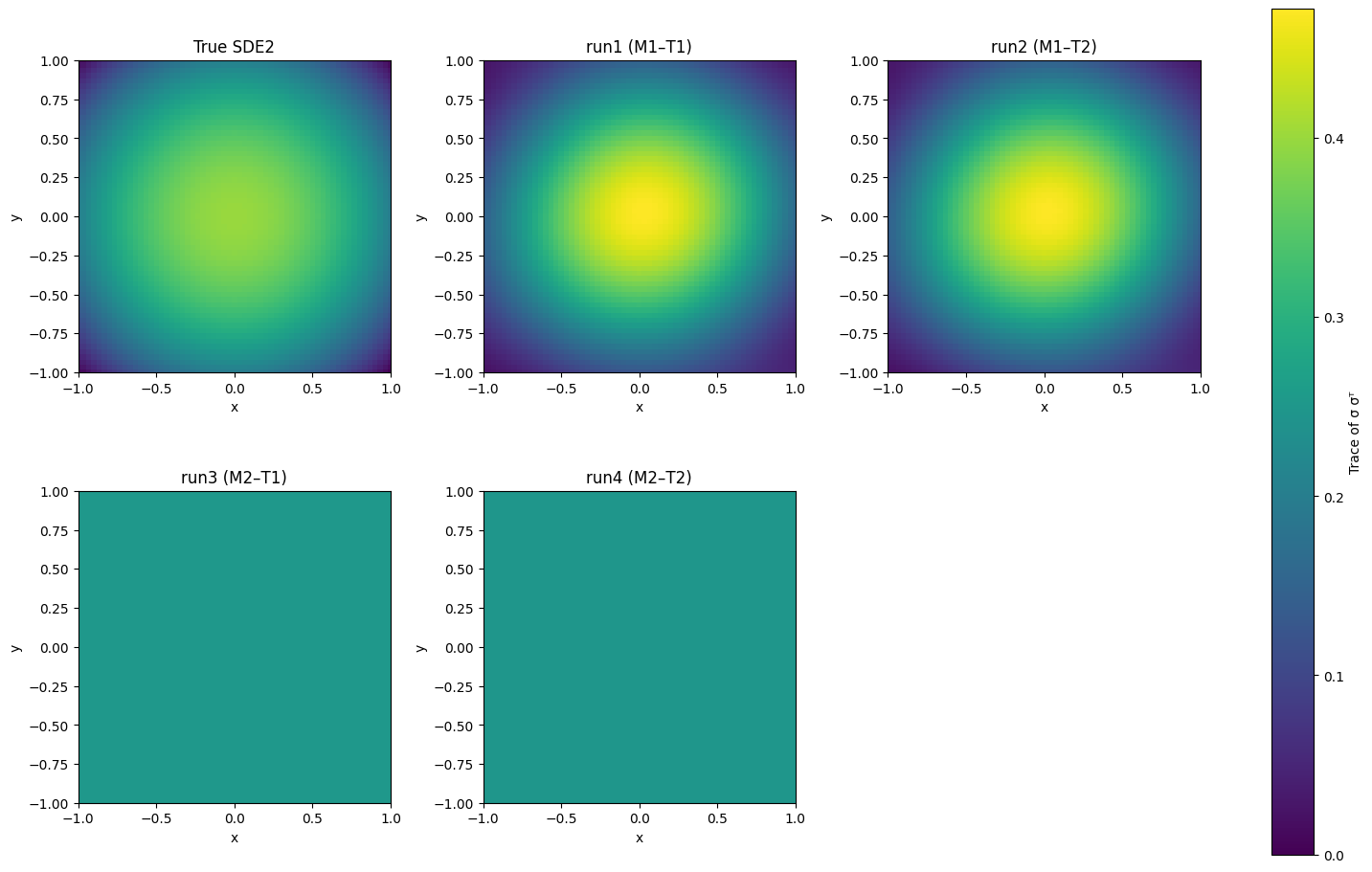}\\[-0.1em]
        \small (b) Trace of the diffusion matrix
    \end{minipage}
    \caption{Reference and fitted drift and diffusion for
    \eqref{eq:main1-variable-sde}. M1 uses an FFN for the diffusion,
    and M2 fits a constant trainable diffusion matrix. T1 and T2 denote the training
    step schedules described in Section~\ref{sec:main1-numerics}.}
    \label{fig:main1-variable-fields}
\end{figure}

\begin{figure}[!htbp]
    \centering
    \includegraphics[width=0.87\linewidth]{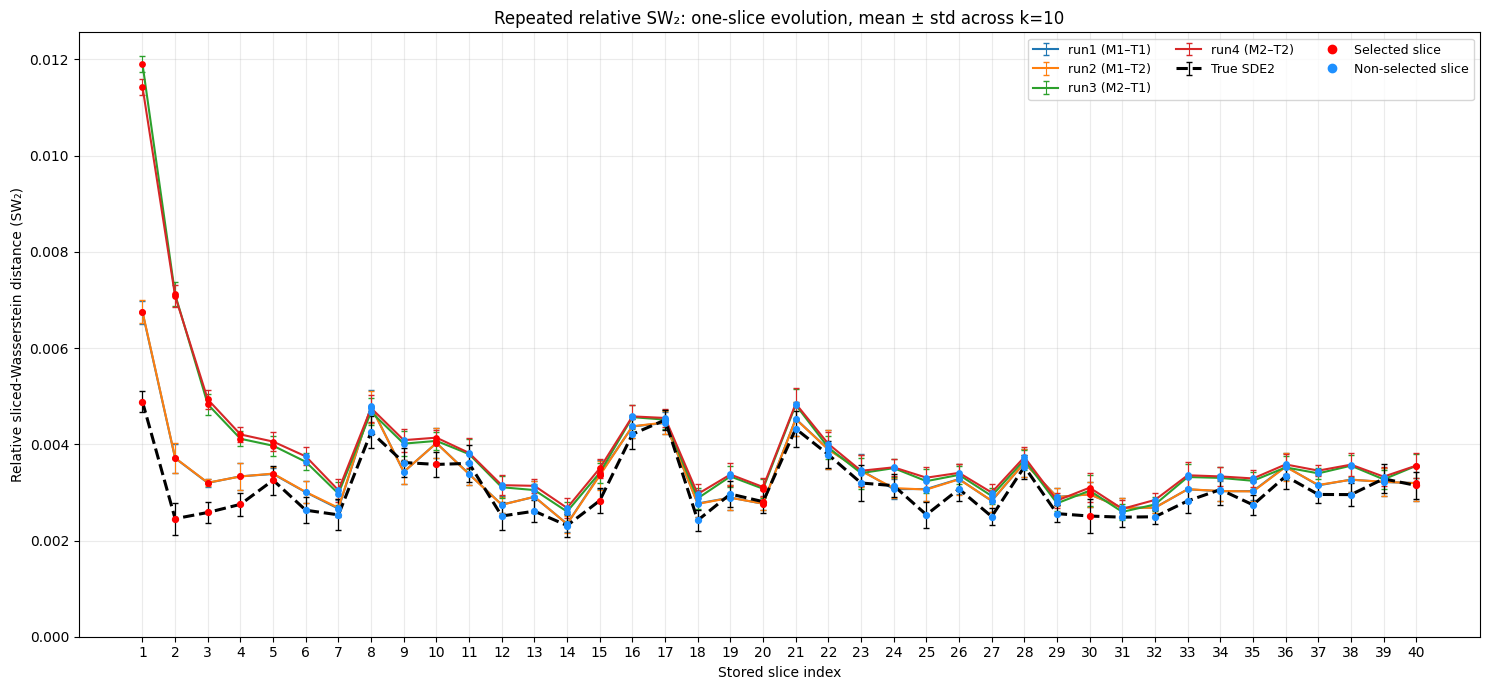}

    \smallskip
    \includegraphics[width=0.91\linewidth]{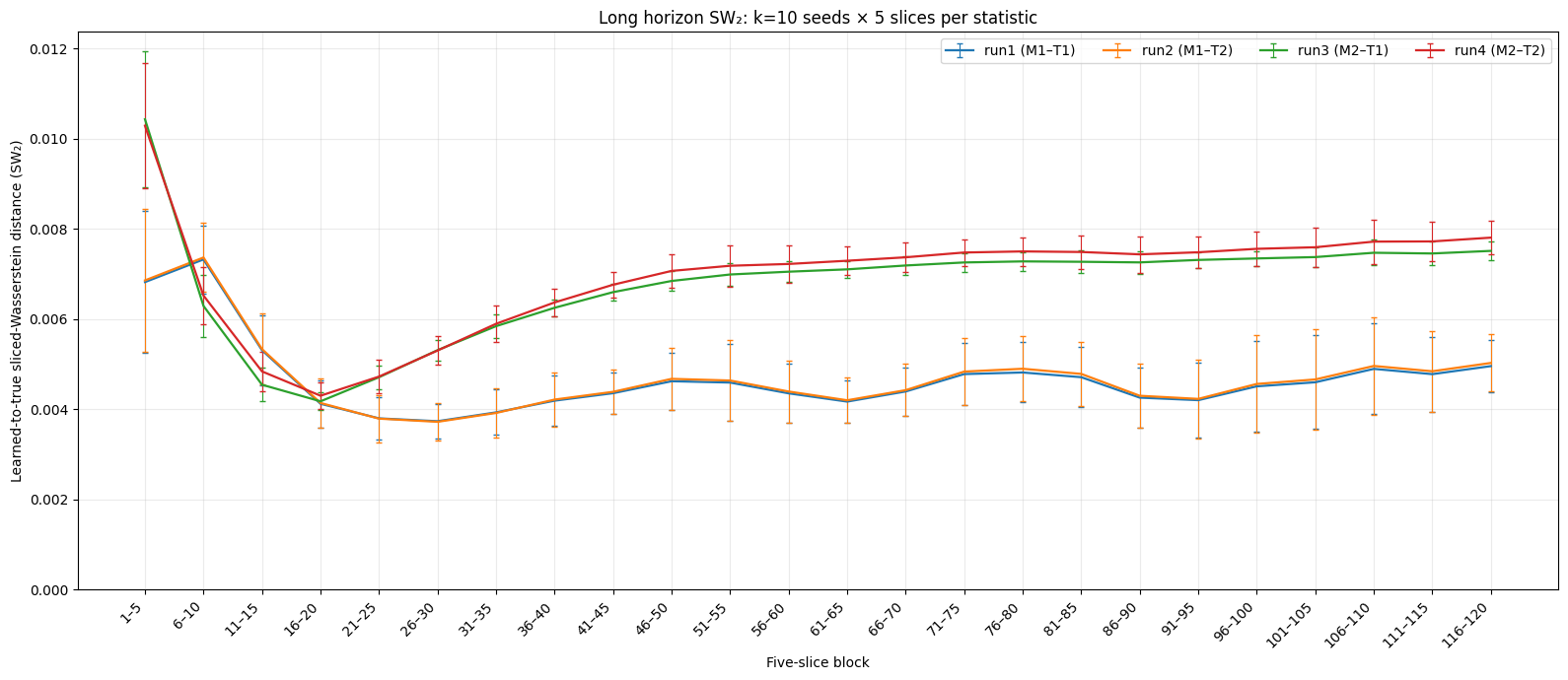}
    \caption{Marginal errors for \eqref{eq:main1-variable-sde}.
    Top, one-step $\mathrm{SW}_2$ errors against the next empirical
    marginal through slice~40. The dashed black curve is the same
    comparison using the reference dynamics, and blue markers indicate
    held-out times.
    Bottom, $\mathrm{SW}_2$ between model and reference rollouts started
    from the same initial samples, through slice~120 ($t=24$). Error bars
    give mean $\pm$ standard deviation, with ten
    trials and five consecutive slices pooled for each rollout
    summary.}
    \label{fig:main1-variable-errors}
\end{figure}

Allowing the diffusion matrix to vary with the state yields a drift
closer to the reference and captures the decrease in the trace of the
diffusion matrix toward the corners
(Figure~\ref{fig:main1-variable-fields}). The sampled marginals thus
carry information about both the drift and diffusion magnitude,
illustrating the joint identification addressed by
Theorem~\ref{thm:main_comeager_identifiability}. The model with state-dependent diffusion performs better in the early stage, and gives smaller rollout errors beyond the training
window, indicating smaller accumulation error in longer term prediction.  (Figure~\ref{fig:main1-variable-errors}).

\clearpage
\section{Outlook}
\label{sec:main1-outlook}

Identifying the drift-diffusion pair, or the generator from temporal marginals determines the
evolution beyond the observation interval and from other initial laws. This means many methods or algorithms which requires trajectory increment information currently can be extended to more cases where only temporal marginals are given. For example, in the UIDD
representation of Zhu et al.~\cite{zhu2026dissipative, zhu2026polymer}, a given
dissipative SDE with a unique invariant density determines the potential up to an additive constant and fixes the reversible and irreversible parts of the drift. For drift-diffusion pairs in the class of
Theorem~\ref{thm:main_comeager_identifiability} with a unique invariant
density, a comeager set of initial laws yields temporal marginals that
determine the drift and diffusion matrix and hence these UIDD quantities, enabling UIDD to be applied to cases where only temporal marginals are given.  

A further direction is evolution with changing total mass. In cell
populations, proliferation and death change the mass in addition to
the distribution of cell states. Zhang, Li, and Zhou~\cite{zhang2025ruot}
use regularized unbalanced optimal transport to learn stochastic
motion and growth from such snapshots. For an autonomous net growth
rate $r(x)$, the density $p$ of the evolving finite measure satisfies
\begin{equation}
    \partial_t p=\mathcal Fp+r(x)p .
\end{equation}
The growth rate enters the scalar term multiplying $p$, which already
appears in the spatial rank condition. With the total masses observed
alongside the normalized marginals, we expect the same strategy to
extend to joint identification of the drift, diffusion, and net
growth rate.

For finitely many observation times, the smallest singular value in
the rank condition suggests a way to study how time selection and
the initial law affect the stability of recovery from samples. It remains open whether this joint recovery of drift-diffusion pair is robust in the more practical setting concerning empirical distributions and minimizing Wasserstein distance. 

\clearpage
\numberwithin{equation}{section}
\numberwithin{theorem}{section}
\numberwithin{lemma}{section}

\section{Proofs of the main results}
\label{sec:main1-proofs}

\subsection{Unique identification of general \texorpdfstring{$(f, H)$}{(f, H)} from distribution marginals}
\label{app:main1-euclidean}

\paragraph{Proof sketch.}
We first write the forward operator as $\mathcal F=\mathcal L_\beta-c$,
where $\mathcal L_\beta$ generates the SDE for the Feynman--Kac
representation, with drift $\beta=\operatorname{div}H-f$ and diffusion
$\sigma$ (Lemma~\ref{lem:mending_coefficients}). The spatial bounds on
$\beta$ and $\sigma$ give global well-posedness of this SDE
(Lemma~\ref{lem:mending_nonexplosion}). For a Schwartz initial density
$\rho_0$, shifting $c$ by a constant $\kappa$ gives a backward problem
with positive killing rate and bounded terminal value
$e^{\kappa T}\rho_0$. Theorem~\ref{thm:mending_palczewski_classical}, the
autonomous, zero-source form of Theorem~\ref{thm:palczewski_classical_solution},
gives the Feynman--Kac solution. Undoing the shift and reversing time gives
the classical forward solution of Lemma~\ref{lem:mending_fk_construction}.
Its decay
(Lemma~\ref{lem:mending_weighted_integrability}) allows the duality
argument in Lemma~\ref{lem:mending_density_identification} to identify
it as the marginal density of the original SDE.

With this representation, the interior estimates when $t \in (0,T)$ in
Theorem~\ref{thm:mending_palczewski_derivatives} give the spatial
regularity of $P$ at positive times.
Lemma~\ref{lem:mending_initial_spatial_trace} uses the regularity of
$\rho_0$ to obtain convergence of the spatial derivatives as
$t\downarrow0$, giving regularity through the initial time in
Lemma~\ref{lem:mending_full_regularity}. Applying the forward equation
to the evolutions of $\mathcal F^j\rho_0$ then gives the time
derivatives of $G(x,t)$ through order $D$, including the right
derivatives at $t=0$ (Lemma~\ref{lem:mending_time_jet}).

The main construction fixes $x$ and uses the expansion
\begin{equation*}
  G(x,t)=\sum_{j=0}^{D-1}\frac{t^j}{j!}\,\partial_t^j G(x,0)+O(t^D).
\end{equation*}
The leading spatial terms of $\mathcal F^j$ let us choose derivatives
of a positive Schwartz density $\rho_x$ at $x$ so that the vectors
$\partial_t^jG(x,0)$, $0\leq j<D$, form a basis of $\mathbb{R}^D$
(Lemma~\ref{lem:existence_of_nondegenerate_time_jet}). By the bound of remainder term in
Lemma~\ref{lem:G_taylor_remainder_bound}, after applying any
nonzero linear functional to $G(x,t)$, the first nonzero Taylor
term dominates the remainder for small $t>0$. This gives full rank
at the prescribed point in Theorem~\ref{thm:existence_of_very_good_point_at_x}.

These pointwise constructions are combined by mixing initial densities.
The determinants for the spanning tests are polynomials in the
mixing weight, so the tests can be imposed simultaneously on a finite
grid and attained by arbitrarily small perturbations of any density
in $\mathcal P'$ (Lemma~\ref{lem:finite_very_good_grid_dense}). The
weighted estimate in Theorem~\ref{thm:forward_weighted_BC_estimate}
controls changes in these vectors under perturbations in the sum
norm, giving openness result on the finite grids.
(Lemma~\ref{lem:finite_very_good_grid_open}). The grids have dense
union, so the intersection of these open dense sets consists of
non-degenerate initial densities. The Baire property of $\mathcal P'$
(Lemma~\ref{lem:P_prime_is_Baire}) then gives the genericity conclusion
in Theorem~\ref{thm:very_good_densities_are_comeager}.
Proposition~\ref{prop:main1-rank} then gives identifiability from non-degeneracy.

\begin{proof}[Proof of Proposition~\ref{prop:main1-rank}]
Write $(f_0,H_0,\rho_0)$ for the triple in the proposition. Let
$(f_1,H_1,\rho_1)$ be an admissible triple with the same time marginals
on $[0,T]$. Equality at $t=0$ gives $\rho_1=\rho_0$ almost everywhere. Write
$\Delta f=f_0-f_1$ and $\Delta H=H_0-H_1$. We use the continuous version
$P=P(\cdot,\cdot;f_0,H_0,\rho_0)$.
Write $P_i=P(\cdot,\cdot;f_i,H_i,\rho_i)$ for $i=0,1$.

For $\varphi\in C_c^\infty(E)$, interpreted as a smooth periodic function
when $E=\mathbb{T}^d$, It\^o's formula for each diffusion gives the weak
forward identity
\begin{equation}
\begin{aligned}
  &\int_E\varphi(x)P_i(x,t)\,dx
    -\int_E\varphi(x)\rho_i(x)\,dx\\
  &\qquad=\int_0^t\!\int_E
      \left(f_i\cdot\nabla\varphi+
      \frac12 H_i:\nabla^2\varphi\right)P_i(x,s)\,dx\,ds,
      \qquad i=0,1.
\end{aligned}
\end{equation}
The initial densities agree almost everywhere, as do the time marginals.
Subtracting these identities therefore yields, for every $t\in[0,T]$,
\begin{equation}
  \int_0^t\!\int_E P(x,s)
    \left(\Delta f(x)\cdot\nabla\varphi(x)
       +\frac12\Delta H(x):\nabla^2\varphi(x)\right)dx\,ds=0.
\end{equation}
For $0<s<T$, the inner integral is continuous in $s$, because $P$ is
continuous and the derivatives of $\varphi$ have compact support.
Differentiating the integral identity in its upper limit and then
integrating by parts in space shows that, in the sense of distributions,
\begin{equation}
  -\nabla\cdot(\Delta f\,P)
  +\frac12\sum_{i,j=1}^d\partial_{ij}(\Delta H_{ij}P)=0
  \qquad (0<s<T).
\end{equation}
The left-hand side is continuous in $(x,s)$: $P$ has two continuous
spatial derivatives, $\Delta f$ has one, and $\Delta H$ has two by
Assumption~\ref{ass:admissible_coefficients}. Hence the identity holds
pointwise on $E\times(0,T)$.

Using the symmetry of $\Delta H$ and the product rule, this identity is
\begin{equation}
  0=a(x)P(x,s)+b(x)\cdot\nabla P(x,s)
       +C(x):\nabla^2P(x,s),
\end{equation}
where, with $(\operatorname{div}\Delta H)_i
:=\sum_j\partial_j\Delta H_{ij}$,
\begin{equation}
  C=\frac12\Delta H,\qquad
  b=-\Delta f+\operatorname{div}\Delta H,\qquad
  a=-\operatorname{div}\Delta f
      +\frac12\sum_{i,j=1}^d\partial_{ij}\Delta H_{ij}.
\end{equation}
At a non-degenerate point $x$, the corresponding linear functional of
$G(x,s;f_0,H_0,\rho_0)$ vanishes for every $s\in I_x$. Here
$I_x=(0,T)$ by the assumed $C^{1,2}$ regularity of $P$. The coefficients
of the functional are $a(x)$, the entries of $b(x)$, $C_{ii}(x)$ on the
diagonal Hessian entries, and $2C_{ij}(x)$ on the off-diagonal entries
$i<j$.
Since these vectors span $\mathbb{R}^D$, all the coefficients vanish.
In particular, $\Delta H(x)=0$ and $b(x)=0$ at every non-degenerate point.
These points are dense in $E$. Continuity of $\Delta H$ and $b$ therefore
gives $\Delta H=0$ and $b=0$ everywhere, whence $\Delta f=0$ everywhere.
Together with $\rho_1=\rho_0$ almost everywhere, this is precisely the
equality of triples in Definition~\ref{def:notation_good_triple}.
\end{proof}

\subsubsection{Feynman--Kac representation of the marginal density}

We refer to \eqref{eq:main1-sde} as the original SDE. In terms of its
drift $f$ and diffusion matrix $H$, the SDE for the Feynman--Kac
representation is
\begin{equation*}
  dY_t^x=\bigl((\operatorname{div}H)(Y_t^x)-f(Y_t^x)\bigr)\,dt
         +H(Y_t^x)^{1/2}\,dB_t,\qquad Y_0^x=x.
\end{equation*}

In the Euclidean application with $\rho_0\in\mathcal{P}'$, the classical
density required by Proposition~\ref{prop:main1-rank} is available even
though $\rho_0$ need not be Schwartz. To see this, choose nonnegative
$\rho_n\in C_c^\infty(\mathbb{R}^d)$ of unit integral converging to
$\rho_0$ both uniformly and in $L^1$; cutoff and mollification give such
an approximation because a uniformly continuous integrable function
vanishes at infinity.
Lemma~\ref{lem:mending_density_identification} identifies $S_t\rho_n$
as the marginal density of the original SDE. Its Markov transition
operator contracts $L^1$ distance between initial densities, while
\begin{equation}
  \|S_t\rho_n-S_t\rho_0\|_\infty
  \leq e^{T\|c\|_\infty}\|\rho_n-\rho_0\|_\infty,
  \qquad 0\leq t\leq T,
\end{equation}
by Equation~\ref{eq:mending_fk_semigroup}. Therefore $S_t\rho_0$ is the
$L^1$ limit of the densities $S_t\rho_n$ and also their uniform limit.
The first limit is the law with initial density $\rho_0$; hence
$S_t\rho_0$ is its continuous density version.
Lemma~\ref{lem:mending_full_regularity}, applied with $k=2$ and
$\phi=\rho_0$, gives $S_t\rho_0\in C^{1,2}((0,T)\times\mathbb{R}^d)$
and continuity of its spatial two-jet on $[0,T]$. In particular,
$I_x=(0,T)$ for every $x$. By continuity, the span over $I_x$ also
contains the endpoint values of the spatial two-jet.

We first record the two results from Palczewski~\cite{palczewski2023} that
will be used below.  The source term in the Kolmogorov equation is denoted by
$g$ in order to distinguish it from the drift $f$ of the original SDE.

\begin{theorem}[Classical Feynman--Kac solution; Theorem 2.4 of
Palczewski~\cite{palczewski2023}]
\label{thm:palczewski_classical_solution}
Let
\begin{equation}
    \mathcal{L}_t\phi
    = \sum_{i,j=1}^d a_{ij}(t,x)\partial_{ij}\phi
      + \sum_{i=1}^d b_i(t,x)\partial_i\phi,
    \qquad
    a=\frac{1}{2}\sigma\sigma^T,
\end{equation}
where $b$ and $\sigma$ are continuous, globally Lipschitz in $x$, and have at
most linear growth, uniformly on $[0,T]$.  Suppose that $\mathcal{L}_t$ is
uniformly elliptic, $h\in BC(\mathbb{R}^d)$, and $c$ and $g$ are continuous
in $(t,x)$ and locally H\"older continuous in $x$, with locally uniform H\"older
bounds.  If $c(t,x)\geq c_0>0$, then the corresponding Feynman--Kac function
belongs to $C^{1,2}((0,T)\times\mathbb{R}^d)$ and is the unique classical
solution of
\begin{equation}
    \partial_t u+\mathcal{L}_t u-cu+g=0,
    \qquad
    u(T,\cdot)=h.
\end{equation}
Moreover, $u(t,\cdot)$ is locally $H^{2+\beta}$ for $t\in(0,T)$.
\end{theorem}

\begin{theorem}[Derivative estimates; Theorem 2.7 of
Palczewski~\cite{palczewski2023}]
\label{thm:palczewski_derivative_estimate}
Fix an integer $m\geq2$.  In addition to uniform ellipticity, assume that the
coefficients $b$ and $\sigma$ above are continuous, have at most linear growth,
possess continuous spatial derivatives through order $m$, and have bounded
spatial derivatives of every order $1\leq |\alpha|\leq m$.  Assume also that
$c\geq c_0>0$, $h\in BC(\mathbb{R}^d)$, and that the spatial derivatives of
$c$, $g$, and $h$ through order $m$ are continuous and satisfy, for some integer
$q\geq1$,
\begin{equation}
    |\partial_x^\alpha c(t,x)|
    +|\partial_x^\alpha g(t,x)|
    +|\partial_x^\alpha h(x)|
    \leq C\bigl(1+|x|^{2q}\bigr),
    \qquad |\alpha|\leq m.
\end{equation}
Then the Feynman--Kac solution is continuously differentiable in $t$ on
$(0,T)$, its spatial derivatives $\partial_x^\alpha u$, $|\alpha|\leq m$,
are $(t,x)$-continuous, and
\begin{equation}
    \sup_{0<t<T}|\partial_x^\alpha u(t,x)|
    \leq C_T\bigl(1+|x|^{2q(1+|\alpha|)}\bigr),
    \qquad |\alpha|\leq m.
    \label{eq:palczewski_growth_estimate}
\end{equation}
\end{theorem}

We now apply these results to the forward equation.  The additional two
derivatives in the assumptions below are needed because expansion of the
Fokker--Planck operator introduces first derivatives of $f$ and second
derivatives of $H$.

\begin{lemma}\label{lem:nonlinear_density_regularity}
Let $m\geq2$ be an integer and let
$p_0\in\mathcal{S}(\mathbb{R}^d)$ be a probability density.  Suppose that
$f:\mathbb{R}^d\to\mathbb{R}^d$ is globally Lipschitz, $f\in C^{m+1}$, and
\begin{equation}
    \sup_{x\in\mathbb{R}^d}|\partial^\alpha f(x)|<\infty,
    \qquad 1\leq|\alpha|\leq m+1.
    \label{eq:drift_regular_assumption}
\end{equation}
Suppose also that $H:\mathbb{R}^d\to\mathrm{Sym}_d$ belongs to $C^{m+2}$,
and that there are constants $0<\lambda\leq\Lambda<\infty$ such that
\begin{equation}
    \lambda I_d\preceq H(x)\preceq\Lambda I_d,
    \qquad x\in\mathbb{R}^d,
    \label{eq:diffusion_ellipticity_assumption}
\end{equation}
and
\begin{equation}
    \sup_{x\in\mathbb{R}^d}|\partial^\alpha H(x)|<\infty,
    \qquad 1\leq|\alpha|\leq m+2.
    \label{eq:diffusion_regular_assumption}
\end{equation}
For the original SDE
\begin{equation}
    dX_t=f(X_t)\,dt+\sigma(X_t)\,dB_t,
    \qquad X_0\sim p_0,
    \label{eq:nonlinear_sde_for_density}
\end{equation}
there is a unique density $P(x,t)=P(x,t;f,H,p_0)$ on every finite interval
$[0,T]$.  Its spatial derivatives $\partial_x^\alpha P$, $|\alpha|\leq m$,
are jointly continuous, and $P$ is continuously differentiable in time on
$(0,T)\times\mathbb{R}^d$.  In particular, with $q=1$ in
Equation~\ref{eq:palczewski_growth_estimate},
\begin{equation}
    \sup_{0<t<T}|\partial_x^\alpha P(x,t)|
    \leq C_T\bigl(1+|x|^{2(1+|\alpha|)}\bigr),
    \qquad |\alpha|\leq m.
    \label{eq:nonlinear_density_growth_estimate}
\end{equation}
The spatial derivatives extend continuously to $t=0$, where
$P(\cdot,0)=p_0$; at the time endpoints, time derivatives are understood as
one-sided derivatives.
\end{lemma}

\begin{proof}
Let $\sigma=H^{1/2}$ be the principal symmetric square root.  The spectral
bounds on $H$ give
$\sqrt{\lambda}\,I_d\preceq\sigma(x)\preceq\sqrt{\Lambda}\,I_d$.
The square-root map is smooth on the positive-definite matrices, so
$\sigma\in C^{m+2}(\mathbb{R}^d)$.  To obtain uniform bounds for its
derivatives, define
\begin{equation}
  \mathcal S_x(M):=\sigma(x)M+M\sigma(x).
\end{equation}
Its inverse is
\begin{equation}
  \mathcal S_x^{-1}(M)
  =\int_0^\infty e^{-s\sigma(x)}M e^{-s\sigma(x)}\,ds,
  \qquad
  \|\mathcal S_x^{-1}\|\leq\frac{1}{2\sqrt{\lambda}}.
\end{equation}
For every nonzero multi-index $\alpha$ with $|\alpha|\leq m+2$,
differentiating $\sigma^2=H$ gives
\begin{equation}
  \mathcal S_x(\partial^\alpha\sigma)
  =\partial^\alpha H
   -\sum_{0<\beta<\alpha}
      \binom{\alpha}{\beta}
      (\partial^\beta\sigma)(\partial^{\alpha-\beta}\sigma),
\end{equation}
where the sum is empty when $|\alpha|=1$.  The assumed bounds on
$\partial^\alpha H$ and induction on $|\alpha|$ therefore show that
every positive-order derivative of $\sigma$ through order $m+2$ is
bounded.  Thus the hypotheses of
Lemma~\ref{lem:mending_density_regularity} hold with $\rho_0=p_0$.
Since $\sigma^2=H$, that lemma gives the claimed density,
regularity, initial trace, and growth estimate for the original SDE.
\end{proof}

We give a self-contained proof of the density statement needed later.

\begin{lemma}[Density and regularity]
\label{lem:mending_density_regularity}
Let $m\geq2$, let $\rho_0\in\mathcal{S}(\mathbb{R}^d)$ be a probability
density, and let $f:\mathbb{R}^d\to\mathbb{R}^d$ be globally Lipschitz and
belong to $C^{m+1}$.  Assume
\begin{equation}
  \sup_{x\in\mathbb{R}^d}|\partial^\alpha f(x)|<\infty,
  \qquad 1\leq|\alpha|\leq m+1.
  \label{eq:mending_f_assumption}
\end{equation}
Let $\sigma:\mathbb{R}^d\to\mathrm{Sym}_d$ belong to $C^{m+2}$ and assume
that, for constants $0<\lambda\leq\Lambda<\infty$,
\begin{equation}
  \sqrt{\lambda}\,I_d\preceq\sigma(x)\preceq
  \sqrt{\Lambda}\,I_d,
  \qquad x\in\mathbb{R}^d,
  \label{eq:mending_sigma_ellipticity}
\end{equation}
and
\begin{equation}
  \sup_{x\in\mathbb{R}^d}|\partial^\alpha\sigma(x)|<\infty,
  \qquad 1\leq|\alpha|\leq m+2.
  \label{eq:mending_sigma_assumption}
\end{equation}
Set $H:=\sigma^2$ and let $X$ solve the original SDE
\begin{equation}
  dX_t=f(X_t)\,dt+\sigma(X_t)\,dB_t,
  \qquad X_0\sim\rho_0.
  \label{eq:mending_main_sde}
\end{equation}
On every finite interval $[0,T]$, the law of $X_t$ has a unique continuous
density $P_t$.  For every multi-index $\alpha$ with $|\alpha|\leq m$,
$\partial_x^\alpha P$ is continuous on
$[0,T]\times\mathbb{R}^d$, while $P$ is continuously differentiable in time
on $(0,T)\times\mathbb{R}^d$.  Moreover,
\begin{align}
  P_0&=\rho_0,
  \label{eq:mending_main_initial_value}\\
  \sup_{0<t<T}|\partial_x^\alpha P_t(x)|
  &\leq C_T\bigl(1+|x|^{2(1+|\alpha|)}\bigr),
  \qquad |\alpha|\leq m.
  \label{eq:mending_main_growth}
\end{align}
\end{lemma}

We use the following two results from
Palczewski~\cite{palczewski2023}.  They are stated here in the autonomous,
zero-source form required below.

\begin{theorem}[Feynman--Kac theorem; Theorem 2.4 of
Palczewski~\cite{palczewski2023}]
\label{thm:mending_palczewski_classical}
Let
\begin{equation}
  \mathcal{B}\phi
  =\frac12(\widetilde\sigma\widetilde\sigma^T):\nabla^2\phi
   +b\cdot\nabla\phi,
\end{equation}
where $b$ and $\widetilde\sigma$ are continuous, globally Lipschitz, and have
at most linear growth, and suppose that $\mathcal{B}$ is uniformly elliptic.
Let $h\in BC(\mathbb{R}^d)$, and let $r$ be continuous, locally H\"older
continuous, and bounded below by a strictly positive constant.  If
\begin{equation}
  dZ_t=b(Z_t)\,dt+\widetilde\sigma(Z_t)\,dB_t,
  \qquad Z_0=x,
\end{equation}
then
\begin{equation}
  u(s,x)=\mathbb{E}_x\!\left[
    h(Z_{T-s})\exp\!\left(-\int_0^{T-s}r(Z_q)\,dq\right)
  \right]
  \label{eq:mending_palczewski_formula}
\end{equation}
belongs to $C^{1,2}((0,T)\times\mathbb{R}^d)$ and is the unique classical
solution of
\begin{equation}
  \partial_su+\mathcal{B}u-ru=0,
  \qquad u(T,\cdot)=h.
\end{equation}
\end{theorem}

\begin{theorem}[Interior derivative theorem; Theorem 2.7 of
Palczewski~\cite{palczewski2023}]
\label{thm:mending_palczewski_derivatives}
In addition to the hypotheses of
Theorem~\ref{thm:mending_palczewski_classical}, fix an integer $k\geq2$.
Assume that $b$ and $\widetilde\sigma$ possess continuous spatial derivatives
through order $k$, all of which are bounded when their order is positive, and
that the spatial derivatives of $r$ and $h$ through order $k$ are continuous
and bounded by $C(1+|x|^{2q})$ for some integer $q\geq1$.  Then $u$ is well
defined on $[0,T]\times\mathbb{R}^d$, is continuously differentiable in
time on $(0,T)\times\mathbb{R}^d$, and its spatial derivatives
$\partial_x^\alpha u$, $|\alpha|\leq k$, exist and are continuous on
$(0,T)\times\mathbb{R}^d$.  Moreover,
\begin{equation}
  \sup_{0<s<T}|\partial_x^\alpha u(s,x)|
  \leq C_T\bigl(1+|x|^{2q(1+|\alpha|)}\bigr),
  \qquad |\alpha|\leq k.
  \label{eq:mending_palczewski_growth}
\end{equation}
\end{theorem}

The proof of Lemma~\ref{lem:mending_density_regularity} begins with the
identity for the forward operator in Lemma~\ref{lem:mending_coefficients}.

\begin{lemma}[The diffusion matrix and the forward operator]
\label{lem:mending_coefficients}
Under the hypotheses of Lemma~\ref{lem:mending_density_regularity}, the matrix
$H=\sigma^2$ belongs to $C^{m+2}(\mathbb{R}^d;\mathrm{Sym}_d)$ and satisfies
\begin{equation}
  \lambda I_d\preceq H(x)\preceq\Lambda I_d,
  \qquad x\in\mathbb{R}^d,
  \label{eq:mending_H_ellipticity}
\end{equation}
and
\begin{equation}
  \sup_{x\in\mathbb{R}^d}|\partial^\alpha H(x)|<\infty,
  \qquad 1\leq|\alpha|\leq m+2.
  \label{eq:mending_H_bounds}
\end{equation}
Define
\begin{equation}
  \beta_i=\sum_{j=1}^d\partial_jH_{ij}-f_i,
  \qquad
  c=\sum_{i=1}^d\partial_if_i
    -\frac12\sum_{i,j=1}^d\partial_{ij}H_{ij},
  \label{eq:mending_beta_c}
\end{equation}
and
\begin{equation}
  \mathcal{L}\phi=f\cdot\nabla\phi+\frac12H:\nabla^2\phi,
  \qquad
  \mathcal{L}_{\beta}\phi=\beta\cdot\nabla\phi+\frac12H:\nabla^2\phi.
  \label{eq:mending_L_A}
\end{equation}
Then $\beta$ is globally Lipschitz and has at most linear growth.  Its
positive-order derivatives through order $m+1$ are bounded, and the
derivatives of $c$ through order $m$ are bounded.  In particular, $c$ is
bounded.  For every $q\in C^2(\mathbb{R}^d)$,
\begin{equation}
  -\sum_{i=1}^d\partial_i(f_iq)
  +\frac12\sum_{i,j=1}^d\partial_{ij}(H_{ij}q)
  =\frac12H:\nabla^2q+\beta\cdot\nabla q-cq
  =\mathcal{L}_{\beta}q-cq.
  \label{eq:mending_operator_expansion}
\end{equation}
Thus the forward operator is
\begin{equation}
  \mathcal{F}q:=\mathcal{L}^*q=\mathcal{L}_{\beta}q-cq.
  \label{eq:mending_forward_operator}
\end{equation}
\end{lemma}

\begin{proof}
Because $\sigma(x)$ is symmetric, $H(x)=\sigma(x)^2$ is symmetric.  If
$s_1(x),\ldots,s_d(x)$ are the eigenvalues of $\sigma(x)$, then the
eigenvalues of $H(x)$ are $s_1(x)^2,\ldots,s_d(x)^2$.  Therefore
Equation~\ref{eq:mending_sigma_ellipticity} gives
Equation~\ref{eq:mending_H_ellipticity}.

For every multi-index $\alpha$ with $|\alpha|\leq m+2$, the Leibniz rule gives
\begin{equation}
  \partial^\alpha H
  =\sum_{\gamma\leq\alpha}\binom{\alpha}{\gamma}
    (\partial^\gamma\sigma)
    (\partial^{\alpha-\gamma}\sigma).
  \label{eq:mending_H_Leibniz}
\end{equation}
The zeroth-order factor $\sigma$ is bounded by
Equation~\ref{eq:mending_sigma_ellipticity}, and every positive-order factor
on the right-hand side is bounded by
Equation~\ref{eq:mending_sigma_assumption}.  Each term in the finite sum is
therefore bounded uniformly in $x$, proving
Equation~\ref{eq:mending_H_bounds}.

For $1\leq|\alpha|\leq m+1$, differentiating the first identity in
Equation~\ref{eq:mending_beta_c} expresses $\partial^\alpha\beta$ in terms of
derivatives of $H$ of order at most $m+2$ and derivatives of $f$ of order at
most $m+1$.  These are bounded by
Equations~\ref{eq:mending_f_assumption} and
\ref{eq:mending_H_bounds}.  In particular, $D\beta$ is bounded, so the mean
value theorem implies that $\beta$ is globally Lipschitz.  Moreover,
$|f(x)|\leq |f(0)|+\operatorname{Lip}(f)|x|$, while $DH$ is bounded.  Hence
\begin{equation}
  |\beta(x)|\leq C(1+|x|).
  \label{eq:mending_beta_growth}
\end{equation}
For $|\alpha|\leq m$, direct differentiation of the second identity in
Equation~\ref{eq:mending_beta_c} gives
\begin{equation}
  \partial^\alpha c
  =\sum_{i=1}^d\partial^{\alpha+e_i}f_i
   -\frac12\sum_{i,j=1}^d
      \partial^{\alpha+e_i+e_j}H_{ij}.
\end{equation}
The two derivative orders are at most $m+1$ and $m+2$, respectively, so
Equations~\ref{eq:mending_f_assumption} and
\ref{eq:mending_H_bounds} show that every such derivative of $c$ is bounded.

For completeness, we now expand the forward operator.  The product rule gives
\begin{align}
  -\sum_i\partial_i(f_iq)
  &=-f\cdot\nabla q-\left(\sum_i\partial_if_i\right)q,\\
  \frac12\sum_{i,j}\partial_{ij}(H_{ij}q)
  &=\frac12H:\nabla^2q
    +\frac12\sum_{i,j}(\partial_iH_{ij})\partial_jq
    +\frac12\sum_{i,j}(\partial_jH_{ij})\partial_iq
    +\frac12\left(\sum_{i,j}\partial_{ij}H_{ij}\right)q.
\end{align}
Because $H_{ij}=H_{ji}$, interchanging $i$ and $j$ in the first first-order
sum shows that the two first-order sums are equal.  Their sum is
$\sum_i(\sum_j\partial_jH_{ij})\partial_iq$.  Substitution of
Equation~\ref{eq:mending_beta_c} now gives
Equation~\ref{eq:mending_operator_expansion}.
\end{proof}

Let $Y^x$ solve the SDE for the Feynman--Kac representation, written as
\begin{equation}
  dY_t^x=\beta(Y_t^x)\,dt+\sigma(Y_t^x)\,dB_t,
  \qquad Y_0^x=x,
  \label{eq:mending_auxiliary_sde}
\end{equation}
and, whenever the expectation is finite, write
\begin{equation}
  S_t\phi(x):=\mathbb{E}_x\!\left[
    e^{-\int_0^t c(Y_s)\,ds}\phi(Y_t)
  \right].
  \label{eq:mending_fk_semigroup}
\end{equation}

\begin{lemma}[Global well-posedness of the two SDEs]
\label{lem:mending_nonexplosion}
Let $g=f$ for the original SDE and $g=\beta$ for the SDE for the
Feynman--Kac representation. In either case, the equation
\begin{equation}
  dZ_t=g(Z_t)\,dt+\sigma(Z_t)\,dB_t,
  \qquad Z_0=x,
  \label{eq:mending_general_sde}
\end{equation}
has a pathwise unique global strong solution.  If
$\tau_R:=\inf\{t\geq0:|Z_t|\geq R\}$ for $R>|x|$, then, for every $T>0$,
\begin{equation}
  \sup_{R>|x|}\sup_{0\leq t\leq T}
  \mathbb{E}|Z_{t\wedge\tau_R}|^2
  \leq C_T(1+|x|^2),
  \qquad
  \tau_R\uparrow\infty\quad\text{almost surely}.
  \label{eq:mending_nonexplosion_conclusion}
\end{equation}
\end{lemma}

\begin{proof}
Both $f$ and $\beta$ are globally Lipschitz and have at most linear growth;
$\sigma$ has the same properties by
Equations~\ref{eq:mending_sigma_ellipticity} and
\ref{eq:mending_sigma_assumption}.  The standard local
existence-and-pathwise-uniqueness theorem therefore gives a unique maximal
strong solution of Equation~\ref{eq:mending_general_sde}.

We prove that its lifetime is infinite.  It\^o's formula applied to
$z\mapsto|z|^2$ up to $t\wedge\tau_R$ gives the full identity
\begin{align}
  |Z_{t\wedge\tau_R}|^2
  &=|x|^2
    +\int_0^{t\wedge\tau_R}
       \bigl(2Z_s\cdot g(Z_s)+\|\sigma(Z_s)\|_{\mathrm F}^2\bigr)\,ds
  \notag\\
  &\quad
    +2\int_0^{t\wedge\tau_R}Z_s^T\sigma(Z_s)\,dB_s.
  \label{eq:mending_stopped_second_moment_identity}
\end{align}
For fixed $R$, the integrand of the stochastic integral is bounded on
$[0,t\wedge\tau_R]$.  The stopped stochastic integral is therefore a
square-integrable martingale with expectation zero.  Since
$|g(z)|+\|\sigma(z)\|_{\mathrm F}\leq C(1+|z|)$, the inequality
$2a\cdot b\leq|a|^2+|b|^2$ yields
\begin{align}
  \mathbb{E}|Z_{t\wedge\tau_R}|^2
  &\leq |x|^2
    +C\,\mathbb{E}\!\int_0^{t\wedge\tau_R}(1+|Z_s|^2)\,ds
  \notag\\
  &\leq |x|^2+C\int_0^t
    \left(1+\mathbb{E}|Z_{s\wedge\tau_R}|^2\right)ds.
  \label{eq:mending_stopped_second_moment_bound}
\end{align}
Gronwall's inequality proves the first bound in
Equation~\ref{eq:mending_nonexplosion_conclusion}.  By continuity of the
sample paths, $|Z_{t\wedge\tau_R}|=R$ on $\{\tau_R\leq t\}$.  Consequently,
\begin{equation}
  \mathbb{P}(\tau_R\leq t)
  \leq R^{-2}\mathbb{E}|Z_{t\wedge\tau_R}|^2
  \leq R^{-2}C_T(1+|x|^2).
  \label{eq:mending_exit_probability}
\end{equation}
The stopping times increase with $R$.  Letting $R\to\infty$ in
Equation~\ref{eq:mending_exit_probability} shows, for every integer $N\geq1$,
that $\mathbb{P}(\lim_{R\to\infty}\tau_R\leq N)=0$.  The countable union of
these null events contains the event
$\{\lim_{R\to\infty}\tau_R<\infty\}$.  Hence
$\tau_R\uparrow\infty$ almost surely, and the maximal solution is global.
\end{proof}

\begin{lemma}[Construction of the Feynman--Kac solution]
\label{lem:mending_fk_construction}
For $0\leq t\leq T$, set $P_t:=S_t\rho_0$ using
Equation~\ref{eq:mending_fk_semigroup}.  Then $P$ is nonnegative, satisfies
$P_0=\rho_0$, belongs to
$C^{1,2}((0,T)\times\mathbb{R}^d)$, and solves
\begin{equation}
  \partial_tP_t=\mathcal{F}P_t
  =-\sum_i\partial_i(f_iP_t)
   +\frac12\sum_{i,j}\partial_{ij}(H_{ij}P_t)
  \label{eq:mending_forward_equation}
\end{equation}
on $(0,T)\times\mathbb{R}^d$.
\end{lemma}

\begin{proof}
By Lemma~\ref{lem:mending_coefficients}, $c$ is bounded.  Choose
$\kappa>\lVert c\rVert_\infty+1$ and write $c_\kappa=c+\kappa$, so that
$c_\kappa\geq1$.  Since $\rho_0$ is bounded,
\begin{equation}
  |S_t\rho_0(x)|
  \leq e^{t\lVert c\rVert_\infty}\lVert\rho_0\rVert_\infty,
  \qquad 0\leq t\leq T,
\end{equation}
so the expectation defining $P_t$ is finite.  On the backward interval
$[0,T]$, consider
\begin{equation}
  \partial_sv+\mathcal{L}_{\beta}v-c_\kappa v=0,
  \qquad v(T,x)=e^{\kappa T}\rho_0(x).
  \label{eq:mending_shifted_backward_problem}
\end{equation}
We check the hypotheses of
Theorem~\ref{thm:mending_palczewski_classical} directly. The drift $\beta$
and diffusion $\sigma$ of the SDE for the Feynman--Kac representation
are globally Lipschitz and have at most linear growth by
Lemma~\ref{lem:mending_coefficients} and the assumptions of
Lemma~\ref{lem:mending_density_regularity}.  Furthermore,
\begin{equation}
  \frac12\xi^T\sigma(x)\sigma(x)^T\xi
  =\frac12\xi^TH(x)\xi
  \geq\frac{\lambda}{2}|\xi|^2,
  \qquad x,\xi\in\mathbb{R}^d,
\end{equation}
so $\mathcal{L}_{\beta}$ is uniformly elliptic.  The function
$h=e^{\kappa T}\rho_0$ is bounded and continuous.  The function $c_\kappa$
is continuously differentiable, hence locally H\"older continuous, and
$c_\kappa\geq1$.  The theorem, with
$(\mathcal{B},b,\widetilde\sigma,r,h)
=(\mathcal{L}_{\beta},\beta,\sigma,c_\kappa,e^{\kappa T}\rho_0)$, therefore gives the
unique classical solution
\begin{equation}
  v(s,x)=\mathbb{E}_x\!\left[
    e^{\kappa T}\rho_0(Y_{T-s})
    \exp\!\left(-\int_0^{T-s}c_\kappa(Y_r)\,dr\right)
  \right].
  \label{eq:mending_shifted_fk}
\end{equation}
Define
\begin{equation}
  \widehat P_t(x):=e^{-\kappa(T-t)}v(T-t,x),
  \qquad 0\leq t\leq T.
  \label{eq:mending_unshift}
\end{equation}
We first identify this function with the expression in
Equation~\ref{eq:mending_fk_semigroup}.  Substituting $s=T-t$ into
Equation~\ref{eq:mending_shifted_fk} gives
\begin{align}
  \widehat P_t(x)
  &=e^{-\kappa(T-t)}e^{\kappa T}
    \mathbb{E}_x\!\left[
      \rho_0(Y_t)e^{-\int_0^t(c(Y_r)+\kappa)\,dr}
    \right]\notag\\
  &=e^{-\kappa(T-t)+\kappa T-\kappa t}
    \mathbb{E}_x\!\left[
      \rho_0(Y_t)e^{-\int_0^t c(Y_r)\,dr}
    \right]\notag\\
  &=\mathbb{E}_x\!\left[
      e^{-\int_0^t c(Y_r)\,dr}\rho_0(Y_t)
    \right]=S_t\rho_0(x).
  \label{eq:mending_unshift_calculation}
\end{align}
The scalar factor in the second line equals one because
$-\kappa(T-t)+\kappa T-\kappa t=0$.  Hence $\widehat P=P$.

We next derive the forward equation, including the time-reversal calculation.
Put $s=T-t$.  Since the exponential factor in
Equation~\ref{eq:mending_unshift} is independent of $x$, the chain rule gives
\begin{align}
  \partial_tP_t
  &=\kappa e^{-\kappa(T-t)}v(s,\cdot)
    -e^{-\kappa(T-t)}\partial_sv(s,\cdot),
  \label{eq:mending_time_reversal_first}\\
  \mathcal{L}_{\beta}P_t
  &=e^{-\kappa(T-t)}\mathcal{L}_{\beta}v(s,\cdot).
  \label{eq:mending_time_reversal_second}
\end{align}
Equation~\ref{eq:mending_shifted_backward_problem} is equivalent to
$-\partial_sv=\mathcal{L}_{\beta}v-c_\kappa v$.  Substitution into
Equation~\ref{eq:mending_time_reversal_first}, followed by
Equation~\ref{eq:mending_time_reversal_second} and
$c_\kappa=c+\kappa$, yields
\begin{align}
  \partial_tP_t
  &=\kappa P_t+\mathcal{L}_{\beta}P_t-c_\kappa P_t
    =\mathcal{L}_{\beta}P_t-cP_t
    =\mathcal{F}P_t.
  \label{eq:mending_time_reversal_result}
\end{align}
Since the exponential and $\rho_0$ are nonnegative,
$P_t\geq0$.  Equation~\ref{eq:mending_fk_semigroup} at $t=0$ gives
$P_0=\rho_0$.  The regularity of $v$ supplied by
Theorem~\ref{thm:mending_palczewski_classical} gives
$P\in C^{1,2}((0,T)\times\mathbb{R}^d)$.  Finally,
Equation~\ref{eq:mending_operator_expansion} converts this equation into
Equation~\ref{eq:mending_forward_equation}.
\end{proof}

\begin{lemma}[Polynomial decay and integrability]
\label{lem:mending_weighted_integrability}
For every integer $n\geq1$, there is a constant $C_{n,T}$ such that
\begin{equation}
  0\leq P_t(x)\leq C_{n,T}(1+|x|^2)^{-n},
  \qquad (t,x)\in[0,T]\times\mathbb{R}^d.
  \label{eq:mending_polynomial_decay}
\end{equation}
Consequently, for every real $M\geq0$,
\begin{equation}
  \sup_{0\leq t\leq T}
  \int_{\mathbb{R}^d}(1+|x|)^MP_t(x)\,dx<\infty.
  \label{eq:mending_weighted_integrability}
\end{equation}
\end{lemma}

\begin{proof}
Fix $n\geq1$ and define
\begin{equation}
  w_n(x):=(1+|x|^2)^{-n}.
\end{equation}
Factoring out $w_n$ from its first and second derivatives gives
\begin{align}
  \nabla w_n(x)
  &=-\frac{2nx}{1+|x|^2}w_n(x),
  \label{eq:mending_weight_first_derivative}\\
  \nabla^2w_n(x)
  &=\left(-\frac{2nI_d}{1+|x|^2}
    +\frac{4n(n+1)xx^T}{(1+|x|^2)^2}\right)w_n(x).
  \label{eq:mending_weight_second_derivative}
\end{align}
Substitution into the definition of $\mathcal{L}_{\beta}$ yields the exact identity
\begin{equation}
  \frac{\mathcal{L}_{\beta}w_n(x)}{w_n(x)}
  =-\frac{2n\beta(x)\cdot x}{1+|x|^2}
   -\frac{n\operatorname{Tr}H(x)}{1+|x|^2}
   +\frac{2n(n+1)x^TH(x)x}{(1+|x|^2)^2}.
  \label{eq:mending_weight_generator_identity}
\end{equation}
By Equation~\ref{eq:mending_beta_growth},
$|\beta(x)|\leq C(1+|x|)$, while
Equation~\ref{eq:mending_H_ellipticity} gives
$|\operatorname{Tr}H(x)|\leq d\Lambda$ and
$|x^TH(x)x|\leq\Lambda|x|^2$.  Since
\begin{equation}
  \frac{(1+|x|)|x|}{1+|x|^2}\leq2,
  \qquad
  \frac{|x|^2}{(1+|x|^2)^2}\leq1,
\end{equation}
each term on the right-hand side of
Equation~\ref{eq:mending_weight_generator_identity} is bounded uniformly in
$x$.  Thus there is a constant $K_n<\infty$ such that
\begin{equation}
  |\mathcal{L}_{\beta}w_n(x)|
  \leq K_nw_n(x),
  \qquad x\in\mathbb{R}^d.
  \label{eq:mending_lyapunov_bound}
\end{equation}

We now prove the expectation estimate used below.  Let
$\tau_R=\inf\{s\geq0:|Y_s|\geq R\}$, where $R>|x|$.  Apply It\^o's formula
to the function $(s,y)\mapsto e^{-K_ns}w_n(y)$ and stop at
$t\wedge\tau_R$. This gives
\begin{align}
  e^{-K_n(t\wedge\tau_R)}w_n(Y_{t\wedge\tau_R})
  &=w_n(x)
    +\int_0^{t\wedge\tau_R}e^{-K_ns}
       (\mathcal{L}_{\beta}w_n-K_nw_n)(Y_s)\,ds
  \notag\\
  &\quad
    +\int_0^{t\wedge\tau_R}e^{-K_ns}
       \nabla w_n(Y_s)^T\sigma(Y_s)\,dB_s.
  \label{eq:mending_stopped_lyapunov}
\end{align}
On $[0,t\wedge\tau_R]$, the integrand of the stochastic integral is bounded
because $\nabla w_n$ and $\sigma$ are continuous and
$Y_s$ remains in the closed ball $\overline B_R$.  Hence this stochastic
integral is a square-integrable martingale with expectation zero.  Moreover,
Equation~\ref{eq:mending_lyapunov_bound} implies
$\mathcal{L}_{\beta}w_n-K_nw_n\leq0$.  Taking expectations in
Equation~\ref{eq:mending_stopped_lyapunov} therefore gives
\begin{equation}
  \mathbb{E}_x\!\left[
    e^{-K_n(t\wedge\tau_R)}w_n(Y_{t\wedge\tau_R})
  \right]\leq w_n(x).
  \label{eq:mending_stopped_lyapunov_expectation}
\end{equation}
Lemma~\ref{lem:mending_nonexplosion} gives
$\tau_R\uparrow\infty$ almost surely.  Thus
$t\wedge\tau_R\to t$ and $Y_{t\wedge\tau_R}\to Y_t$ almost surely.  The
random variables on the left-hand side of
Equation~\ref{eq:mending_stopped_lyapunov_expectation} are bounded by one,
because $K_n\geq0$ and $0<w_n\leq1$.  Dominated convergence gives
\begin{equation}
  e^{-K_nt}\mathbb{E}_x[w_n(Y_t)]\leq w_n(x),
  \qquad\text{hence}\qquad
  \mathbb{E}_x[w_n(Y_t)]\leq e^{K_nt}w_n(x).
  \label{eq:mending_weight_expectation}
\end{equation}

Because $\rho_0$ is a nonnegative Schwartz function, for every $n$ there is
$A_n<\infty$ such that $\rho_0(x)\leq A_nw_n(x)$.  Hence
Equation~\ref{eq:mending_fk_semigroup}, the bound
$e^{-\int_0^tc(Y_s)ds}\leq e^{t\lVert c\rVert_\infty}$, and
Equation~\ref{eq:mending_weight_expectation} yield
\begin{equation}
  P_t(x)
  \leq A_ne^{t\lVert c\rVert_\infty}
      \mathbb{E}_x[w_n(Y_t)]
  \leq A_ne^{(\lVert c\rVert_\infty+K_n)T}w_n(x).
\end{equation}
This proves Equation~\ref{eq:mending_polynomial_decay}.

Given $M\geq0$, choose an integer $n$ such that $2n>M+d$.  Then
\begin{equation}
  \int_{\mathbb{R}^d}(1+|x|)^M(1+|x|^2)^{-n}\,dx<\infty.
\end{equation}
Multiplication of Equation~\ref{eq:mending_polynomial_decay} by
$(1+|x|)^M$ and integration over $\mathbb{R}^d$ proves
Equation~\ref{eq:mending_weighted_integrability}.
\end{proof}

\begin{lemma}[Identification with the law of the original SDE]
\label{lem:mending_density_identification}
Let $X^x$ be the unique strong solution of the original SDE with
initial point $x$,
\begin{equation}
  dX_t^x=f(X_t^x)\,dt+\sigma(X_t^x)\,dB_t,
  \qquad X_0^x=x.
  \label{eq:mending_original_sde}
\end{equation}
For every $t\in[0,T]$ and every
$\varphi\in C_c^\infty(\mathbb{R}^d)$,
\begin{equation}
  \int_{\mathbb{R}^d}\varphi(x)P_t(x)\,dx
  =\int_{\mathbb{R}^d}\rho_0(x)
     \mathbb{E}[\varphi(X_t^x)]\,dx.
  \label{eq:mending_density_duality}
\end{equation}
Consequently, $P_t(x)\,dx$ is the law of $X_t$ when
$X_0$ has density $\rho_0$ and is independent of the Brownian motion.
\end{lemma}

\begin{proof}
Equations~\ref{eq:mending_sigma_ellipticity} and
\ref{eq:mending_sigma_assumption}, together with the assumptions on $f$, show
that $f$ and $\sigma$ are globally Lipschitz and have at most linear growth.
Thus Equation~\ref{eq:mending_original_sde} has the pathwise unique global
strong solution established in Lemma~\ref{lem:mending_nonexplosion}.

Fix $t>0$ and $\varphi\in C_c^\infty(\mathbb{R}^d)$, and define
\begin{equation}
  u(s,x):=\mathbb{E}[\varphi(X_{t-s}^x)],
  \qquad 0\leq s\leq t.
  \label{eq:mending_backward_solution}
\end{equation}
To place this function exactly within
Theorems~\ref{thm:mending_palczewski_classical} and
\ref{thm:mending_palczewski_derivatives}, fix $\eta>0$ and set
$z(s,x)=e^{\eta s}u(s,x)$.  The function $z$ has terminal function
$e^{\eta t}\varphi$ and satisfies
\begin{equation}
  \partial_sz+\mathcal{L}z-\eta z=0.
\end{equation}
All hypotheses of the two cited theorems hold with the drift $f$ and
diffusion $\sigma$ of the original SDE, killing coefficient $\eta$,
and zero source. It follows that
$u\in C^{1,2}((0,t)\times\mathbb{R}^d)$,
\begin{equation}
  \partial_su+\mathcal{L}u=0,
  \qquad u(t,\cdot)=\varphi,
  \label{eq:mending_backward_equation}
\end{equation}
and there are constants $C$ and $M$ such that
\begin{equation}
  |u(s,x)|+|\nabla u(s,x)|
  \leq C(1+|x|)^M,
  \qquad 0\leq s\leq t,\quad x\in\mathbb{R}^d.
  \label{eq:mending_backward_growth}
\end{equation}
In fact $|u|\leq\lVert\varphi\rVert_\infty$ directly from
Equation~\ref{eq:mending_backward_solution}; the polynomial estimate is only
needed for $\nabla u$.

Choose $\chi\in C_c^\infty(\mathbb{R}^d)$ such that
$0\leq\chi\leq1$, $\chi=1$ on $B_1$, and $\chi=0$ outside $B_2$, and put
$\chi_R(x)=\chi(x/R)$ for $R\geq1$.  Then
\begin{equation}
  |\nabla\chi_R|\leq C_\chi R^{-1},
  \qquad
  |\nabla^2\chi_R|\leq C_\chi R^{-2},
  \label{eq:mending_cutoff_derivatives}
\end{equation}
and both derivatives vanish outside
$A_R:=\{x:R\leq|x|\leq2R\}$.

For $0<\varepsilon<t/2$, the functions involved are classical on
$[\varepsilon,t-\varepsilon]$.  Define
\begin{equation}
  I_R(s):=\int_{\mathbb{R}^d}\chi_R(x)P_s(x)u(s,x)\,dx.
\end{equation}
The cutoff makes every spatial integration compactly supported.  Using
$\partial_sP_s=\mathcal{L}^*P_s$ and
$\partial_su=-\mathcal{L}u$, we obtain
\begin{align}
  I_R'(s)
  &=\int_{\mathbb{R}^d}\chi_Ru\,\mathcal{L}^*P_s\,dx
    -\int_{\mathbb{R}^d}\chi_RP_s\,\mathcal{L}u\,dx\\
  &=\int_{\mathbb{R}^d}P_s
       \bigl(\mathcal{L}(\chi_Ru)-\chi_R\mathcal{L}u\bigr)\,dx.
  \label{eq:mending_derivative_of_pairing}
\end{align}
The second equality follows from two integrations by parts; no boundary term
appears because $\chi_Ru$ is compactly supported.  Expanding the generator
and using the symmetry of $H$ gives the exact product identity
\begin{equation}
  \mathcal{L}(\chi_Ru)-\chi_R\mathcal{L}u
  =u\mathcal{L}\chi_R
   +\langle H\nabla\chi_R,\nabla u\rangle.
  \label{eq:mending_generator_product_rule}
\end{equation}
Indeed, the two mixed second-order terms in
$\frac12H:\nabla^2(\chi_Ru)$ add to
$\langle H\nabla\chi_R,\nabla u\rangle$.

On $A_R$, global Lipschitz continuity gives
$|f(x)|\leq C_f(1+2R)$.  Hence
Equations~\ref{eq:mending_cutoff_derivatives} and
\ref{eq:mending_backward_growth}, together with the boundedness of $H$,
give
\begin{equation}
  \left|u\mathcal{L}\chi_R
   +\langle H\nabla\chi_R,\nabla u\rangle\right|
  \leq C(1+|x|)^M\mathbf{1}_{A_R}(x),
  \label{eq:mending_cutoff_error_bound}
\end{equation}
where $C$ is independent of $R$ and $s\in[0,t]$.  Integrating
Equation~\ref{eq:mending_derivative_of_pairing} from $\varepsilon$ to
$t-\varepsilon$ and using
Equation~\ref{eq:mending_cutoff_error_bound} yields
\begin{align}
  |I_R(t-\varepsilon)-I_R(\varepsilon)|
  &\leq C\int_0^t\!\int_{A_R}(1+|x|)^MP_s(x)\,dx\,ds\\
  &\leq \frac{Ct}{1+R}
    \sup_{0\leq s\leq t}
       \int_{\mathbb{R}^d}(1+|x|)^{M+1}P_s(x)\,dx.
  \label{eq:mending_cutoff_error_limit}
\end{align}
The last quantity is finite by
Lemma~\ref{lem:mending_weighted_integrability}, and therefore the right-hand
side tends to zero as $R\to\infty$.

For fixed $R$, continuity of $P$ and $u$ at the time endpoints permits
$\varepsilon\downarrow0$.  This continuity follows directly from
Equations~\ref{eq:mending_fk_semigroup} and
\ref{eq:mending_backward_solution}: the sample paths are continuous, and the
integrands are bounded for $x$ in the compact support selected by $\chi_R$, so
dominated convergence applies. Equations
\ref{eq:mending_backward_equation} and
\ref{eq:mending_backward_solution} then give
\begin{align}
  &\int_{\mathbb{R}^d}\chi_R(x)P_t(x)\varphi(x)\,dx
   -\int_{\mathbb{R}^d}\chi_R(x)\rho_0(x)
        \mathbb{E}[\varphi(X_t^x)]\,dx\\
  &\quad=\int_0^t\!\int_{\mathbb{R}^d}P_s(x)
     \left\{u(s,x)\mathcal{L}\chi_R(x)
       +\langle H(x)\nabla\chi_R(x),\nabla u(s,x)\rangle\right\}
     \,dx\,ds.
  \label{eq:mending_cutoff_identity}
\end{align}
The right-hand side tends to zero by
Equation~\ref{eq:mending_cutoff_error_limit}.  On the left, the first
integral converges to $\int P_t\varphi$ because $\varphi$ is compactly
supported, and the second converges by dominated convergence because
$|\mathbb{E}[\varphi(X_t^x)]|\leq\lVert\varphi\rVert_\infty$ and
$\rho_0\in L^1$.  This proves Equation~\ref{eq:mending_density_duality}.

Let $X_0$ be independent of $B$ and have density $\rho_0$.  Conditioning on
$X_0=x$ gives
\begin{equation}
  \mathbb{E}[\varphi(X_t)]
  =\int_{\mathbb{R}^d}\rho_0(x)
      \mathbb{E}[\varphi(X_t^x)]\,dx.
\end{equation}
Thus the finite Borel measures $P_t(x)\,dx$ and
$\operatorname{Law}(X_t)$ agree on $C_c^\infty(\mathbb{R}^d)$.  This class
determines finite Borel measures: first approximate a function in
$C_c(\mathbb{R}^d)$ uniformly by smooth compactly supported functions, and
then use the Riesz representation theorem.  Hence
$P_t(x)\,dx=\operatorname{Law}(X_t)$.  In particular,
\begin{equation}
  \int_{\mathbb{R}^d}P_t(x)\,dx=1.
\end{equation}
\end{proof}

\subsubsection{Spatial and temporal regularity}

\begin{lemma}[Initial trace of the Feynman--Kac semigroup]
\label{lem:mending_initial_spatial_trace}
Let $S_t$ be defined by Equation~\ref{eq:mending_fk_semigroup}.  Fix an
integer $r$ with $0\leq r\leq m$.  If $\phi\in C^r(\mathbb{R}^d)$ and
all derivatives of $\phi$ through order $r$ are bounded, then, for every
multi-index $\alpha$ with $|\alpha|\leq r$,
\begin{equation}
  \partial_x^\alpha S_t\phi(x)\longrightarrow
  \partial_x^\alpha\phi(x)
  \qquad\text{as }t\downarrow0,
  \label{eq:mending_initial_spatial_trace}
\end{equation}
locally uniformly in $x$.  In particular, it holds with $r=m$ and
$\phi=\rho_0$.
\end{lemma}

\begin{proof}
We use the differentiation-of-the-stochastic-flow method employed in the proof
of Theorem~2.7 of Palczewski~\cite{palczewski2023}, but we also take the
limit at the time endpoint.  The flow and weight estimates below use all orders through $m$; derivatives of $\phi$ are taken only through the prescribed order $r$.  Write $\sigma_\ell$ for the $\ell$th column of
$\sigma$, and let $\Pi_k$ be the set of partitions of
$\{1,\ldots,k\}$.  For $1\leq k\leq m$, set
\begin{equation}
  J_t^{(k)}(x):=D_x^kY_t^x.
\end{equation}
These derivatives exist as continuous $k$-linear maps.  Indeed, taking
successive spatial difference quotients in the integral form of
Equation~\ref{eq:mending_auxiliary_sde} gives, for vectors
$v_1,\ldots,v_k\in\mathbb{R}^d$,
\begin{align}
  J_t^{(k)}(x)[v_1,\ldots,v_k]
  &=\mathbf{1}_{\{k=1\}}v_1
    +\int_0^t\sum_{\pi\in\Pi_k}
       D^{|\pi|}\beta(Y_s^x)
       \bigl[J_s^{(|B|)}(x)[v_i:i\in B]:B\in\pi\bigr],ds
  \notag\\
  &\quad+\sum_{\ell=1}^d\int_0^t\sum_{\pi\in\Pi_k}
       D^{|\pi|}\sigma_\ell(Y_s^x)
       \bigl[J_s^{(|B|)}(x)[v_i:i\in B]:B\in\pi\bigr],dB_s^\ell.
  \label{eq:mending_flow_derivative_equation}
\end{align}
Here the blocks $B$ of a partition are taken in increasing order of their
least elements; because the derivatives of $\beta$ and $\sigma_\ell$ are
symmetric multilinear maps, the value does not depend on this ordering.
For $k=1$, Equation~\ref{eq:mending_flow_derivative_equation} is the linear
matrix equation
\begin{equation}
  J_t^{(1)}=I_d+\int_0^tD\beta(Y_s^x)J_s^{(1)}\,ds
  +\sum_{\ell=1}^d\int_0^tD\sigma_\ell(Y_s^x)J_s^{(1)}\,dB_s^\ell.
  \label{eq:mending_first_variation_equation}
\end{equation}
For $k\geq2$, the one-block partition in
Equation~\ref{eq:mending_flow_derivative_equation} contains the terms linear
in $J^{(k)}$; every other partition contains only derivatives
$J^{(j)}$ with $j<k$.  Thus the equations determine the derivatives
inductively.

We record the estimates needed below.  For every $p\geq2$, every $T>0$, and
$1\leq k\leq m$,
\begin{equation}
  \sup_{x\in\mathbb{R}^d}
  \mathbb{E}\!\left[\sup_{0\leq s\leq T}
    \|J_s^{(k)}(x)\|^p\right]<\infty.
  \label{eq:mending_flow_derivative_moments}
\end{equation}
Moreover, for $0<t\leq T$,
\begin{align}
  \sup_{x\in\mathbb{R}^d}
  \mathbb{E}\!\left[\sup_{0\leq s\leq t}
    \|J_s^{(1)}(x)-I_d\|^p\right]
  &\leq C_{p,T}(t^{p/2}+t^p),
  \label{eq:mending_first_variation_short_time}\\
  \sup_{x\in\mathbb{R}^d}
  \mathbb{E}\!\left[\sup_{0\leq s\leq t}
    \|J_s^{(k)}(x)\|^p\right]
  &\leq C_{p,T,k}(t^{p/2}+t^p),
  \qquad 2\leq k\leq m.
  \label{eq:mending_higher_variation_short_time}
\end{align}
To verify these bounds, apply the Burkholder--Davis--Gundy inequality to the
stochastic integrals in
Equation~\ref{eq:mending_flow_derivative_equation}, H\"older's inequality to
the finite products indexed by $\Pi_k$, and then Gronwall's inequality.  For
$k=1$, all coefficients in Equation~\ref{eq:mending_first_variation_equation}
are bounded, which gives Equations
\ref{eq:mending_flow_derivative_moments} and
\ref{eq:mending_first_variation_short_time}.  Suppose the moment bounds have
been obtained through order $k-1$.  After separating the one-block partition,
the remaining drift and diffusion integrands in the equation for $J^{(k)}$
are finite sums of products of lower-order derivatives.  Applying H\"older's
inequality with moments of order at least $pk$ bounds these integrands in
$L^p$, uniformly in $x$ and $s\leq T$.  The linear terms containing
$J^{(k)}$ are absorbed by Gronwall's inequality.  Since $J_0^{(k)}=0$ for
$k\geq2$, the time integral contributes $Ct^p$ and the stochastic integral
contributes $Ct^{p/2}$, proving
Equations~\ref{eq:mending_flow_derivative_moments} and
\ref{eq:mending_higher_variation_short_time} by induction.

The same calculation applied to $Y_s^x-x$, using the linear growth of
$\beta$ and the boundedness of $\sigma$, shows that for each compact
$K\subset\mathbb{R}^d$,
\begin{equation}
  \sup_{x\in K}\mathbb{E}\!\left[
    \sup_{0\leq s\leq t}|Y_s^x-x|^p\right]
  \leq C_{p,T,K}(t^{p/2}+t^p).
  \label{eq:mending_flow_position_short_time}
\end{equation}
For later use, let $g$ be a bounded continuous function with values in a finite-dimensional normed space, and let $K$ be compact.
Given $\varepsilon>0$, continuity is uniform on a compact neighbourhood
of $K$, so one may choose $0<\delta<1$ such that
$|g(y)-g(x)|\leq\varepsilon$ for $x\in K$ and $|y-x|\leq\delta$.
Markov's inequality then gives
\begin{equation}
  \sup_{x\in K}\mathbb{E}|g(Y_t^x)-g(x)|
  \leq \varepsilon
    +2\|g\|_\infty\delta^{-p}
      \sup_{x\in K}\mathbb{E}|Y_t^x-x|^p.
  \label{eq:mending_bounded_composition_trace}
\end{equation}
The second term tends to zero by
Equation~\ref{eq:mending_flow_position_short_time}; letting
$\varepsilon\downarrow0$ gives convergence locally uniformly in $L^1$.
This applies to $g=D^a\phi$ for every $0\leq a\leq r$.

Define
\begin{equation}
  A_t(x):=\int_0^tc(Y_s^x)\,ds,
  \qquad R_t(x):=e^{-A_t(x)}.
\end{equation}
For $1\leq k\leq m$, the multivariate chain rule gives
\begin{equation}
  D^kA_t(x)[v_1,\ldots,v_k]
  =\int_0^t\sum_{\pi\in\Pi_k}
    D^{|\pi|}c(Y_s^x)
    \bigl[J_s^{(|B|)}(x)[v_i:i\in B]:B\in\pi\bigr],ds.
  \label{eq:mending_killing_integral_derivative}
\end{equation}
The bounded derivatives of $c$, Equation~\ref{eq:mending_flow_derivative_moments},
and H\"older's inequality imply
\begin{equation}
  \sup_{x\in\mathbb{R}^d}
  \mathbb{E}\|D^kA_t(x)\|^p\leq C_{p,T,k}t^p.
  \label{eq:mending_killing_derivative_short_time}
\end{equation}
Also $|A_t(x)|\leq t\|c\|_\infty$.  A second application of the chain rule
gives, for $k\geq1$,
\begin{equation}
  D^kR_t(x)
  =e^{-A_t(x)}\sum_{\pi\in\Pi_k}(-1)^{|\pi|}
    \prod_{B\in\pi}D^{|B|}A_t(x),
  \label{eq:mending_exponential_weight_derivative}
\end{equation}
where the product denotes the corresponding symmetric multilinear product.
Consequently, locally uniformly in $x$ and in every finite $L^p$,
\begin{equation}
  R_t(x)\longrightarrow1,
  \qquad D^kR_t(x)\longrightarrow0,
  \quad 1\leq k\leq m.
  \label{eq:mending_weight_trace}
\end{equation}

For $1\leq k\leq r$, the partition formula for the composition with $\phi$ reads
\begin{equation}
  D^k(\phi\circ Y_t^x)[v_1,\ldots,v_k]
  =\sum_{\pi\in\Pi_k}D^{|\pi|}\phi(Y_t^x)
    \bigl[J_t^{(|B|)}(x)[v_i:i\in B]:B\in\pi\bigr].
  \label{eq:mending_phi_flow_derivative}
\end{equation}
Equation~\ref{eq:mending_bounded_composition_trace}, applied to
$g=D^k\phi$, gives convergence of $D^k\phi(Y_t^x)$ to $D^k\phi(x)$
locally uniformly in $L^1$.  Since $D^k\phi$ is bounded, this convergence
also holds in every finite $L^p$.  Combining it with the convergence
of $J_t^{(1)}$ to $I_d$ in
Equation~\ref{eq:mending_first_variation_short_time} and the uniform moment
bounds in Equation~\ref{eq:mending_flow_derivative_moments}, H\"older's inequality
shows that the term corresponding to the partition into $k$ singletons
converges locally uniformly in $L^1$ to
$D^k\phi(x)[v_1,\ldots,v_k]$.  Every other partition contains a block with at
least two elements.  Its corresponding factor tends to zero by
Equation~\ref{eq:mending_higher_variation_short_time}, while all remaining
factors are bounded in sufficiently high moments by
Equation~\ref{eq:mending_flow_derivative_moments}.  H\"older's inequality
therefore shows that every such term converges locally uniformly to zero.
Thus
\begin{equation}
  D^k(\phi\circ Y_t^x)\longrightarrow D^k\phi(x)
  \quad\text{locally uniformly in }L^1.
  \label{eq:mending_phi_flow_trace}
\end{equation}
For $k=0$, Equation~\ref{eq:mending_bounded_composition_trace} with
$g=\phi$ gives the conclusion.

Finally, fix $0\leq k\leq r$ and apply the Leibniz rule to
$R_t(x)\phi(Y_t^x)$.  The term in which no derivative falls on $R_t$
converges to $D^k\phi(x)$ by Equations
\ref{eq:mending_weight_trace} and
\ref{eq:mending_phi_flow_trace}; every term containing a positive-order
derivative of $R_t$ converges to zero by
Equation~\ref{eq:mending_weight_trace} and the moment bounds above.  Hence
\begin{equation}
  D_x^k\bigl(R_t(x)\phi(Y_t^x)\bigr)\longrightarrow D^k\phi(x)
  \quad\text{locally uniformly in }L^1.
  \label{eq:mending_integrand_trace}
\end{equation}
For fixed $t>0$, the same moment bounds justify differentiation under the
expectation.  Explicitly, for a coordinate vector $e_i$ and small $h$,
\begin{equation}
  \frac{\mathbb{E}[G_t(x+he_i)]-\mathbb{E}[G_t(x)]}{h}
  =\mathbb{E}\!\int_0^1\partial_iG_t(x+\theta he_i)\,d\theta,
  \qquad G_t(x):=R_t(x)\phi(Y_t^x),
\end{equation}
and the locally uniform $L^p$ bounds permit dominated convergence as
$h\to0$.  Iterating this identity through order $r$ gives
$D^kS_t\phi(x)=\mathbb{E}[D^kG_t(x)]$.  Taking expectations in
Equation~\ref{eq:mending_integrand_trace} proves
Equation~\ref{eq:mending_initial_spatial_trace}.
\end{proof}

\begin{lemma}[Regularity through the initial time]
\label{lem:mending_full_regularity}
Fix an integer $k$ with $2\leq k\leq m$, and let
$\phi\in C^k(\mathbb{R}^d)$ have bounded derivatives through order $k$.
Set $U_t:=S_t\phi$.  Then $U$ is a classical solution of
$\partial_tU=\mathcal{F}U$ on $(0,T)\times\mathbb{R}^d$.
For every multi-index $\alpha$ with $|\alpha|\leq k$,
$\partial_x^\alpha U$ is continuous on $[0,T]\times\mathbb{R}^d$, and
\begin{equation}
  \partial_x^\alpha U(t,x)\longrightarrow
  \partial_x^\alpha\phi(x)\quad(t\downarrow0)
  \qquad\text{locally uniformly in }x.
  \label{eq:mending_initial_trace_application}
\end{equation}
In particular,
\begin{equation}
  \partial_x^\alpha U(0,x)=\partial_x^\alpha\phi(x).
  \label{eq:mending_initial_derivative_value}
\end{equation}
For a constant depending on $T$, $k$, and $\phi$,
\begin{equation}
  \sup_{0<t<T}|\partial_x^\alpha U(t,x)|
  \leq C_{T,k,\phi}(1+|x|^{2(1+|\alpha|)}).
  \label{eq:mending_full_derivative_bound}
\end{equation}
Taking $k=m$ and $\phi=\rho_0$ gives these conclusions for $P$.
\end{lemma}

\begin{proof}
Choose $T'>T$ and $\kappa>\|c\|_\infty+1$, and put
$c_\kappa=c+\kappa$.  For $0\leq s\leq T'$, define
\begin{equation}
  v(s,x)=\mathbb{E}_x\!\left[
    e^{\kappa T'}\phi(Y_{T'-s})
    \exp\!\left(-\int_0^{T'-s}c_\kappa(Y_q)\,dq\right)
  \right].
  \label{eq:mending_general_backward_solution}
\end{equation}
We verify the hypotheses of
Theorem~\ref{thm:mending_palczewski_classical}.  By
Lemma~\ref{lem:mending_coefficients}, $\beta$ is globally Lipschitz and
has at most linear growth.  The same Lipschitz and growth properties
hold for $\sigma$ by Equations~\ref{eq:mending_sigma_ellipticity} and
\ref{eq:mending_sigma_assumption}.  The operator $\mathcal{L}_{\beta}$ is
uniformly elliptic because
\begin{equation}
  \frac12\xi^TH(x)\xi\geq\frac{\lambda}{2}|\xi|^2.
\end{equation}
The terminal function $e^{\kappa T'}\phi$ is bounded and continuous,
whether or not $\phi$ changes sign.  Finally, $c_\kappa\geq1$ and
$c_\kappa$ is locally H\"older continuous because $c$ is continuously
differentiable.  The cited theorem therefore gives
$v\in C^{1,2}((0,T')\times\mathbb{R}^d)$ and
\begin{equation}
  \partial_sv+\mathcal{L}_{\beta}v-c_\kappa v=0,
  \qquad v(T',x)=e^{\kappa T'}\phi(x).
\end{equation}
For $0\leq t\leq T'$, the exponential factors cancel:
\begin{align}
  e^{-\kappa(T'-t)}v(T'-t,x)
  &=e^{-\kappa(T'-t)+\kappa T'-\kappa t}
    \mathbb{E}_x\!\left[
      e^{-\int_0^t c(Y_q)\,dq}\phi(Y_t)\right]\notag\\
  &=S_t\phi(x)=U_t(x).
  \label{eq:mending_general_unshift}
\end{align}
Differentiating this identity on $0<t\leq T$ and using the backward
equation yields
\begin{align}
  \partial_tU
  &=\kappa U-e^{-\kappa(T'-t)}
       \partial_sv(T'-t,\cdot)\notag\\
  &=\kappa U+\mathcal{L}_{\beta}U-c_\kappa U
    =\mathcal{L}_{\beta}U-cU=\mathcal FU.
  \label{eq:mending_general_forward_equation}
\end{align}

We next check the hypotheses of
Theorem~\ref{thm:mending_palczewski_derivatives} with derivative order
$k$.  Lemma~\ref{lem:mending_coefficients} supplies bounded
positive-order derivatives of $\beta$ through order $k$ and bounded
derivatives of $c_\kappa$ through order $k$.  Equation
\ref{eq:mending_sigma_assumption} supplies the corresponding bounds for
$\sigma$.  Uniform ellipticity was verified above.
Every derivative of the terminal function $e^{\kappa T'}\phi$ through
order $k$ is bounded; therefore its polynomial-growth condition holds
with $q=1$.  The theorem gives joint continuity of
$\partial_x^\alpha v$ for $|\alpha|\leq k$ at interior times and the
stated polynomial estimate.  Equation~\ref{eq:mending_general_unshift}
transfers these properties to $\partial_x^\alpha U$ on
$(0,T]\times\mathbb{R}^d$.  The exponential factor is bounded on
$[0,T']$, so it gives
Equation~\ref{eq:mending_full_derivative_bound}.

At $t=0$, Lemma~\ref{lem:mending_initial_spatial_trace} applies with
$r=k$, because $\phi$ and its derivatives through order $k$ are
bounded.  It gives Equation~\ref{eq:mending_initial_trace_application},
hence Equation~\ref{eq:mending_initial_derivative_value}.  To verify
joint continuity there, let $(t_n,x_n)\to(0,x)$ and choose a compact
set $K$ containing $x$ and all sufficiently large $x_n$.  Then
\begin{align}
  |\partial_x^\alpha U(t_n,x_n)-\partial_x^\alpha\phi(x)|
  &\leq\sup_{y\in K}
      |\partial_x^\alpha U(t_n,y)-\partial_x^\alpha\phi(y)|
       \notag\\
  &\quad+|\partial_x^\alpha\phi(x_n)
                -\partial_x^\alpha\phi(x)|\longrightarrow0.
\end{align}
The first term tends to zero by the locally uniform trace, and the
second by continuity of $\partial_x^\alpha\phi$.  Together with the
interior regularity, this proves the claims for $U$.  Since
$P_t=S_t\rho_0$ by Lemma~\ref{lem:mending_fk_construction}, taking
$k=m$ and $\phi=\rho_0$ proves the conclusions for $P$.
\end{proof}
\begin{proof}[Proof of Lemma~\ref{lem:mending_density_regularity}]
Lemma~\ref{lem:mending_fk_construction} constructs a nonnegative classical
solution of the forward equation.  Lemma~\ref{lem:mending_density_identification}
shows that this solution is the density of the unique strong solution of the
original SDE.  Its total mass is one.  If two continuous functions are
density versions of this law, they will agree Lebesgue-almost everywhere;
their continuity will then make them equal everywhere.  Therefore the
density version is unique.  Lemma~\ref{lem:mending_full_regularity} proves all
spatial and temporal regularity conclusions and the stated growth estimate.
These statements are precisely the conclusions of
Lemma~\ref{lem:mending_density_regularity}.
\end{proof}

Fix $x\in\mathbb{R}^d$ and set
\begin{equation}
    D=1+d+\frac{d(d+1)}{2}.
    \label{eq:dimension_of_G}
\end{equation}
For a density $\rho_0$ satisfying
Lemma~\ref{lem:nonlinear_density_regularity}, recall the notation
\begin{equation}
    G(x,t;f,H,\rho_0)
    =\left(
        P(x,t;f,H,\rho_0),
        \nabla_xP(x,t;f,H,\rho_0),
        \mathrm{upper}(\mathcal{H}P(x,t;f,H,\rho_0))
      \right)\in\mathbb{R}^D.
    \label{eq:G_fixed_x_definition}
\end{equation}
Since $x$, $f$, $H$, and $\rho_0$ will be fixed, write this vector simply as
$G(t)$. At $t=0$ we use its continuous extension from positive times.
If the hypotheses of Lemma~\ref{lem:nonlinear_density_regularity}
hold with $m=2D+2$, repeated use of the Fokker--Planck equation shows that
$G$ has continuous time derivatives through order $D$.  Taylor's formula with
integral remainder therefore gives
\begin{equation}
    G(t)
    =\sum_{i=0}^{D-1}\frac{t^i}{i!}G^{(i)}(0)
      +\frac{1}{(D-1)!}\int_0^t(t-s)^{D-1}G^{(D)}(s)\,ds.
    \label{eq:G_time_taylor_expansion}
\end{equation}

\begin{lemma}[Time regularity of the spatial two-jet]
\label{lem:mending_time_jet}
Let $D=1+d+d(d+1)/2$, and assume the hypotheses of
Lemma~\ref{lem:nonlinear_density_regularity} with $m=2D+2$ and initial
density $\rho_0$.  Here $P(t,x):=P_t(x)$ is the density denoted by
$P(x,t;f,H,\rho_0)$ in Equation~\ref{eq:G_fixed_x_definition}.
Let $Y^x$ solve the SDE for the Feynman--Kac representation in
Equation~\ref{eq:mending_auxiliary_sde}.  For $0\leq j\leq D$, define
\begin{equation}
  \phi_j:=\mathcal{F}^j\rho_0,
  \qquad
  Q_j(t,x):=\mathbb{E}_x\!\left[
    e^{-\int_0^t c(Y_s)\,ds}\phi_j(Y_t)
  \right].
  \label{eq:mending_time_jet_auxiliary_functions}
\end{equation}
Then $Q_0(t,x)=P(t,x)$.  For $0\leq j\leq D$, every spatial derivative
$\partial_x^\alpha Q_j$ with $|\alpha|\leq m-2j$ is continuous on
$[0,T]\times\mathbb{R}^d$.  For every multi-index $\alpha$ with
$|\alpha|\leq2$, the function $t\mapsto\partial_x^\alpha P(t,x)$ has
continuous derivatives through order $D$ on $[0,T]$, with derivatives at
$t=0$ understood from the right.  More precisely, for $0\leq j\leq D$,
\begin{equation}
  \partial_t^j\partial_x^\alpha P(t,x)
  =\partial_x^\alpha\partial_t^jP(t,x)
  =\partial_x^\alpha Q_j(t,x),
  \qquad 0\leq t\leq T,
  \label{eq:mending_mixed_time_space_identity}
\end{equation}
and
\begin{equation}
  \partial_t^jP(t,x)=\mathcal{F}^jP(t,x),
  \qquad 0<t\leq T,
  \label{eq:mending_time_derivative_identity}
\end{equation}
while
\begin{equation}
  \partial_t^jP(0,x)=\phi_j(x)=\mathcal{F}^j\rho_0(x).
  \label{eq:mending_time_derivative_trace}
\end{equation}
For $0\leq j\leq D$ and $|\alpha|\leq m-2j$,
\begin{equation}
  \partial_x^\alpha Q_j(t,x)
  \longrightarrow\partial_x^\alpha\mathcal{F}^j\rho_0(x)
  \qquad(t\downarrow0)
  \label{eq:mending_mixed_trace}
\end{equation}
locally uniformly in $x$.  In particular, if $G(t)$ is the vector in
Equation~\ref{eq:G_fixed_x_definition} at a fixed $x$, then
\begin{equation}
  G^{(j)}(t)
  =\left(Q_j(t,x),\nabla_xQ_j(t,x),
          \mathrm{upper}(\mathcal{H}Q_j(t,x))\right),
  \qquad 0\leq j\leq D,
  \label{eq:mending_G_time_derivatives}
\end{equation}
and, for $0\leq t\leq T$,
\begin{equation}
  G(t)=\sum_{j=0}^{D-1}\frac{t^j}{j!}G^{(j)}(0)
    +\frac{1}{(D-1)!}\int_0^t(t-s)^{D-1}G^{(D)}(s)\,ds.
  \label{eq:mending_G_taylor_formula}
\end{equation}
Thus Equation~\ref{eq:G_time_taylor_expansion} holds, with
$G^{(j)}(0)$ obtained by applying the spatial two-jet to
$\mathcal{F}^j\rho_0$.
\end{lemma}

\begin{proof}
We first count the available spatial derivatives.  By
Lemma~\ref{lem:mending_coefficients}, $H$ and $c$ have bounded derivatives
through order $m$, $\beta$ has at most linear growth, and its positive-order
derivatives through order $m$ are bounded.  For $0\leq j\leq D$, put
$k_j=m-2j$.  We claim that, for every $N\geq0$ and $|\alpha|\leq k_j$,
\begin{equation}
  \sup_{x\in\mathbb{R}^d}(1+|x|)^N
       |\partial_x^\alpha\phi_j(x)|<\infty.
  \label{eq:mending_time_jet_weighted_derivatives}
\end{equation}
For $j=0$ this is the defining decay property of $\rho_0$.  Suppose it
holds for $j<D$.  The nondivergence form of the forward operator gives
\begin{equation}
  \phi_{j+1}
  =\frac12\sum_{a,b=1}^dH_{ab}\partial_{ab}\phi_j
    +\sum_{a=1}^d\beta_a\partial_a\phi_j-c\phi_j.
  \label{eq:mending_time_jet_recursion}
\end{equation}
If $|\alpha|\leq k_{j+1}$, differentiating this identity uses
derivatives of $\phi_j$ of order at most
$|\alpha|+2\leq k_j$.  In each product-rule term, derivatives of $H$
and $c$ and positive-order derivatives of $\beta$ are bounded.  An
undifferentiated factor $\beta_a$ grows at most like $1+|x|$; the
inductive estimate with exponent $N+1$ absorbs this factor.  This
proves Equation~\ref{eq:mending_time_jet_weighted_derivatives} for
$j+1$.  In particular, $k_j\geq k_D=2$, and all derivatives of
$\phi_j$ through order $k_j$ are bounded.  Since $\phi_0=\rho_0$,
Equation~\ref{eq:mending_fk_semigroup} and
Lemma~\ref{lem:mending_fk_construction} give $Q_0=P$.

Apply Lemma~\ref{lem:mending_full_regularity} with derivative order
$k=k_j$ and initial function $\phi=\phi_j$.  Its hypotheses hold by
Equation~\ref{eq:mending_time_jet_weighted_derivatives}.  It follows
that $Q_j$ is a classical solution of
\begin{equation}
  \partial_tQ_j=\mathcal{F}Q_j,\qquad 0<t\leq T,
  \label{eq:mending_time_jet_classical_equation}
\end{equation}
and, for $|\alpha|\leq k_j$, its spatial derivative is continuous on
$[0,T]\times\mathbb{R}^d$ with
$\partial_x^\alpha Q_j(0,x)=\partial_x^\alpha\phi_j(x)$.  The same
lemma gives the locally uniform convergence in
Equation~\ref{eq:mending_mixed_trace}.

For $j<D$, the coefficients in
$\mathcal{F}q=\frac12H:\nabla^2q+\beta\cdot\nabla q-cq$
are bounded on each compact set.  Since the derivatives of $Q_j$ of
orders zero, one, and two converge locally uniformly at $t=0$,
\begin{equation}
  \mathcal{F}Q_j(t,x)\longrightarrow
  \mathcal{F}\phi_j(x)=\phi_{j+1}(x)
  \qquad(t\downarrow0)
  \label{eq:mending_time_jet_forward_trace}
\end{equation}
locally uniformly in $x$.  Thus $\mathcal{F}Q_j$ extends continuously
to $t=0$.  Integrating
Equation~\ref{eq:mending_time_jet_classical_equation} from
$\varepsilon$ to $t$ and letting $\varepsilon\downarrow0$ gives
\begin{equation}
  Q_j(t,x)-\phi_j(x)
  =\int_0^t\mathcal{F}Q_j(s,x)\,ds.
  \label{eq:mending_time_jet_integrated_pde}
\end{equation}
The limit follows from $Q_j(\varepsilon,x)\to\phi_j(x)$ and the
continuity of the integrand on $[0,t]$.

We identify the integrand in this formula without differentiating the
forward equation in time.  Put
$R_s=\exp(-\int_0^s c(Y_q^x)\,dq)$.  It\^o's formula and
$dR_s=-c(Y_s^x)R_s\,ds$ give, for $j<D$,
\begin{equation}
  d\bigl(R_s\phi_j(Y_s^x)\bigr)
  =R_s\phi_{j+1}(Y_s^x)\,ds
   +R_sD\phi_j(Y_s^x)\sigma(Y_s^x)\,dB_s.
  \label{eq:mending_time_jet_ito_identity}
\end{equation}
The stochastic integral is a square-integrable martingale, since
$|R_s|\leq e^{T\|c\|_\infty}$ and $D\phi_j$ and $\sigma$ are bounded;
its quadratic variation has expectation at most
$t e^{2T\|c\|_\infty}\|D\phi_j\|_\infty^2
 \|\sigma\|_\infty^2$ for $t\leq T$.
Equation~\ref{eq:mending_time_jet_weighted_derivatives} also makes
$\phi_{j+1}$ bounded, so
$\mathbb{E}\int_0^t|R_s\phi_{j+1}(Y_s^x)|\,ds
\leq t e^{T\|c\|_\infty}\|\phi_{j+1}\|_\infty$.
Taking expectations and applying Fubini's theorem therefore yields
\begin{equation}
  Q_j(t,x)-\phi_j(x)
   =\int_0^t Q_{j+1}(s,x)\,ds,
  \qquad 0\leq j<D.
  \label{eq:mending_dynkin_identity}
\end{equation}
Both $\mathcal{F}Q_j(s,x)$ and $Q_{j+1}(s,x)$ are continuous for
$0\leq s\leq T$, by
Equation~\ref{eq:mending_time_jet_forward_trace} and
Lemma~\ref{lem:mending_full_regularity}.  Comparing Equations
\ref{eq:mending_time_jet_integrated_pde} and
\ref{eq:mending_dynkin_identity}, then applying the fundamental
theorem of calculus, gives
\begin{equation}
  \mathcal{F}Q_j(t,x)=Q_{j+1}(t,x),
  \qquad 0\leq t\leq T,\quad 0\leq j<D,
  \label{eq:mending_time_jet_operator_step}
\end{equation}
where the equality at $t=0$ reads
$\mathcal{F}\phi_j=\phi_{j+1}$.

For $|\alpha|\leq2$, the spatial derivatives of $Q_{j+1}$ are
continuous on $[0,T]\times\mathbb{R}^d$.  On a compact neighbourhood
of any fixed $x$, they are bounded uniformly in time.  The
spatial mean-value formula therefore permits differentiation of
Equation~\ref{eq:mending_dynkin_identity} under its finite integral:
\begin{equation}
  \partial_x^\alpha Q_j(t,x)-\partial_x^\alpha\phi_j(x)
  =\int_0^t\partial_x^\alpha Q_{j+1}(s,x)\,ds,
  \qquad |\alpha|\leq2,\quad 0\leq j<D.
  \label{eq:mending_time_jet_integrated_spatial_identity}
\end{equation}
Starting with $Q_0=P$ and applying the fundamental theorem of
calculus successively proves
$\partial_t^j\partial_x^\alpha P
 =\partial_x^\alpha Q_j$ for $0\leq j\leq D$,
including right derivatives at zero.  Taking $\alpha=0$ gives
$\partial_t^jP=Q_j$ and
$\partial_t^jP(0,x)=\phi_j(x)$.  Equation
\ref{eq:mending_time_jet_operator_step}, applied inductively on
$t>0$, gives $Q_j=\mathcal{F}^jP$.  These are Equations
\ref{eq:mending_mixed_time_space_identity}--%
\ref{eq:mending_time_derivative_trace}.

At fixed $x$, let $V_j(t)$ be the vector on the right of
Equation~\ref{eq:mending_G_time_derivatives}.  The preceding integral
identity for spatial derivatives of orders zero, one, and two gives
$V_j(t)=V_j(0)+\int_0^tV_{j+1}(s)\,ds$ for $j<D$.
Thus $G=V_0$ is $C^D$ in time, with $G^{(j)}=V_j$.
Repeated substitution and Fubini's theorem on the time simplex give
Equation~\ref{eq:mending_G_taylor_formula}.  Its integral remainder
is well defined at $s=0$ by
Equation~\ref{eq:mending_mixed_trace}, proving the Taylor expansion
used in Section~\ref{app:main1-time-jet}.
\end{proof}

\subsubsection{A non-degenerate time jet at a fixed spatial point}
\label{app:main1-time-jet}

\begin{lemma}\label{lem:existence_of_nondegenerate_time_jet}
Assume that $f$ and $H$ satisfy the hypotheses of
Lemma~\ref{lem:nonlinear_density_regularity} with $m=2D+2$, where $D$ is
defined by Equation~\ref{eq:dimension_of_G}.  For every fixed
$x\in\mathbb{R}^d$, there exists a Schwartz probability density $\rho_0$ such
that
\begin{equation}
    \left\{G^{(i)}(0)\right\}_{i=0}^{D-1}
\end{equation}
is a basis of $\mathbb{R}^D$.
\end{lemma}

\begin{proof}
Let $\mathcal{F}$ denote the forward Fokker--Planck operator.  In the notation
of Equations~\ref{eq:mending_beta_c} and
\ref{eq:mending_L_A},
\begin{align}
    \mathcal{F}q
    &:=-\sum_{a=1}^d\partial_a(f_aq)
      +\frac12\sum_{a,b=1}^d\partial_{ab}(H_{ab}q)\\
    &=\mathcal{L}_{\beta}q-cq.
    \label{eq:forward_operator_F}
\end{align}
The coefficients are independent of time.  Hence, for every integer $i\geq0$
for which the derivatives exist,
\begin{equation}
    \partial_t^iP(\cdot,t;f,H,\rho_0)
    =\mathcal{F}^iP(\cdot,t;f,H,\rho_0),
    \qquad
    \partial_t^iP(\cdot,0;f,H,\rho_0)=\mathcal{F}^i\rho_0.
    \label{eq:time_derivatives_as_F_powers}
\end{equation}
For $i\leq D$, the right-hand side involves spatial derivatives of $P$ of
order at most $2i$.  After taking the gradient and Hessian, the maximal orders
are $2i+1$ and $2i+2$, respectively.  Thus $m=2D+2$ is sufficient
both for Equation~\ref{eq:time_derivatives_as_F_powers} through $i=D$ and for
the Taylor remainder in Equation~\ref{eq:G_time_taylor_expansion}.

We next identify the dependence on the highest-order part of the jet of
$\rho_0$ at $x$.  For $r\in\{0,1,2\}$ and $i\geq0$, define the contraction
\begin{equation}
    \mathsf{C}_{i,r}:\operatorname{Sym}^{2i+r}(\mathbb{R}^d)
    \longrightarrow \operatorname{Sym}^{r}(\mathbb{R}^d)
    \label{eq:principal_contraction_map}
\end{equation}
by
\begin{equation}
    \bigl(\mathsf{C}_{i,r}T\bigr)_{a_1\dots a_r}
    =\sum_{j_1,k_1,\dots,j_i,k_i=1}^d
      H_{j_1k_1}(x)\cdots H_{j_ik_i}(x)
      T_{j_1k_1\dots j_ik_i a_1\dots a_r},
    \label{eq:principal_contraction_coordinates}
\end{equation}
with the convention that $\mathsf{C}_{0,r}$ is the identity.  Since the
principal part of $\mathcal{F}$ is
$\frac12\sum_{a,b}H_{ab}\partial_{ab}$, induction on $i$, followed by at most
two spatial differentiations, gives
\begin{equation}
    \nabla^r\mathcal{F}^iq(x)
    =2^{-i}\mathsf{C}_{i,r}\bigl(\nabla^{2i+r}q(x)\bigr)
      +\mathsf{R}_{i,r}\bigl(J_x^{2i+r-1}q\bigr),
    \qquad r=0,1,2.
    \label{eq:F_power_principal_jet}
\end{equation}
Here $J_x^kq$ denotes the spatial jet of $q$ at $x$ through order $k$, and
$\mathsf{R}_{i,r}$ is a linear expression depending only on that lower-order
jet and on the derivatives of $f$ and $H$ at $x$.  In particular, the scalar,
gradient, and Hessian blocks of $G^{(i)}(0)$ depend on derivatives of $\rho_0$
of order at most $2i$, $2i+1$, and $2i+2$, respectively, and their
highest-order terms have exactly the contractions displayed in
Equation~\ref{eq:F_power_principal_jet}.

The maps $\mathsf{C}_{i,1}$ and $\mathsf{C}_{i,2}$ are surjective.  Indeed,
under the standard inner products on symmetric tensors, the adjoint of
$\mathsf{C}_{i,r}$ sends $S\in\operatorname{Sym}^r(\mathbb{R}^d)$ to the
symmetrization of $S\otimes H(x)^{\otimes i}$.  Under the identification of a
symmetric tensor with its homogeneous polynomial, this adjoint is multiplication
by
\begin{equation}
    \bigl(z^TH(x)z\bigr)^i.
\end{equation}
Because $H(x)$ is positive definite, this polynomial is nonzero.  Multiplication
by it is injective, so the adjoint of $\mathsf{C}_{i,r}$ is injective and
$\mathsf{C}_{i,r}$ is surjective for $r=1,2$.

We now prescribe a finite jet of $\rho_0$ at $x$.  Identify
\begin{equation}
    \mathbb{R}^D
    \simeq \mathbb{R}\oplus\mathbb{R}^d\oplus\operatorname{Sym}_d
\end{equation}
through the $\mathrm{upper}$ operation, and set
\begin{equation}
    W:=\{0\}\oplus\mathbb{R}^d\oplus\operatorname{Sym}_d,
    \qquad \dim W=D-1.
\end{equation}
First choose $\rho_0(x)>0$.  Suppose inductively that its derivatives through
order $2i$ have been chosen.  The scalar component
$s_i:=\mathcal{F}^i\rho_0(x)$ of $G^{(i)}(0)$ is then fixed.  By the
surjectivity of $\mathsf{C}_{i,1}$, the derivative tensor
$\nabla^{2i+1}\rho_0(x)$ can be chosen so that the gradient component of
$G^{(i)}(0)$ is arbitrary.  Once this choice has been made, the surjectivity of
$\mathsf{C}_{i,2}$ allows $\nabla^{2i+2}\rho_0(x)$ to be chosen so that the
Hessian component is arbitrary.  Consequently, while preserving every
previously constructed vector, $G^{(i)}(0)$ may be chosen arbitrarily in the
affine hyperplane
\begin{equation}
    \{s_i\}\oplus\mathbb{R}^d\oplus\operatorname{Sym}_d.
    \label{eq:available_affine_hyperplane}
\end{equation}

This freedom permits an induction on $i$.  The vector $G^{(0)}(0)$ is nonzero
because its scalar component is $\rho_0(x)>0$.  Suppose that
$G^{(0)}(0),\dots,G^{(i-1)}(0)$ are linearly independent and let $V_i$ be their
span.  If $i\leq D-2$, then $\dim V_i=i<D-1=\dim W$, so the affine hyperplane
in Equation~\ref{eq:available_affine_hyperplane} cannot be contained in $V_i$.
If $i=D-1$, containment will imply $W\subseteq V_i$; since both spaces have
dimension $D-1$, this will give $V_i=W$.  This is impossible because
$G^{(0)}(0)\in V_i$ has a nonzero scalar component.  Thus in every step we can
choose $G^{(i)}(0)\notin V_i$.  Proceeding from $i=0$ to $i=D-1$ prescribes a
jet of $\rho_0$ through order $2D$ for which the desired vectors are linearly
independent.

It remains to realize this prescribed jet by a probability density.  Write the
prescribed derivatives as
\begin{equation}
    a_\alpha:=\partial^\alpha\rho_0(x),
    \qquad |\alpha|\leq 2D,
    \qquad a_0>0,
\end{equation}
and form the associated formal Taylor polynomial
\begin{equation}
    J(z)=\sum_{|\alpha|\leq 2D}\frac{a_\alpha}{\alpha!}z^\alpha.
\end{equation}
Because the constant term of $J$ is positive, its logarithm is well defined in
the ring of formal power series truncated after degree $2D$.  More explicitly,
if $R(z)=(J(z)-a_0)/a_0$, then $R(0)=0$, and we may set
\begin{equation}
    L(z)=\log a_0
      +\sum_{k=1}^{2D}\frac{(-1)^{k+1}}{k}R(z)^k,
    \label{eq:formal_logarithmic_jet}
\end{equation}
where all monomials of degree greater than $2D$ are discarded.  The formal
identity
\begin{equation}
    e^{L(z)}=J(z)+O(|z|^{2D+1})
    \label{eq:formal_exponential_recovers_jet}
\end{equation}
shows that the derivatives through order $2D$ of $e^L$ at the origin are
exactly the prescribed numbers $a_\alpha$.

Choose a polynomial $Q$ whose Taylor polynomial at $x$ through order $2D$ is
\begin{equation}
    L(y-x)+|y-x|^2,
\end{equation}
and choose $\chi\in C_c^\infty(\mathbb{R}^d)$ such that $\chi=1$ on a
neighborhood of $x$.  Define
\begin{equation}
    \widetilde{\rho}_0(y)
    :=\exp\bigl(\chi(y)Q(y)-|y-x|^2\bigr)
    \label{eq:positive_schwartz_jet_realization}
\end{equation}
This function is strictly positive.  On a neighborhood of $x$, its logarithm
has the same jet through order $2D$ as $L(y-x)$, so
Equations~\ref{eq:formal_logarithmic_jet} and
\ref{eq:formal_exponential_recovers_jet} imply
\begin{equation}
    \partial^\alpha\widetilde{\rho}_0(x)=a_\alpha,
    \qquad |\alpha|\leq2D.
\end{equation}
Outside the compact support of $\chi$, one has
$\widetilde{\rho}_0(y)=e^{-|y-x|^2}$.  On the support of $\chi$, the function
and all its derivatives are smooth and bounded.  It follows that
$\widetilde{\rho}_0\in\mathcal{S}(\mathbb{R}^d)$ and that its integral is
finite and strictly positive.  Finally set
\begin{equation}
    \rho_0
    =\frac{\widetilde{\rho}_0}
      {\int_{\mathbb{R}^d}\widetilde{\rho}_0(y)\,dy}.
\end{equation}
Normalization multiplies every $G^{(i)}(0)$ by the same positive constant,
because the Fokker--Planck evolution is linear in the initial density.  It
therefore preserves linear independence, and the normalized $\rho_0$ has all
the required properties.
\end{proof}

\begin{lemma}[Taylor remainder bound]\label{lem:G_taylor_remainder_bound}
Let $D$ be defined by Equation~\ref{eq:dimension_of_G}, and assume the
hypotheses of Lemma~\ref{lem:nonlinear_density_regularity} with $m=2D+2$.
For fixed $x\in\mathbb{R}^d$, $T>0$, and fixed $(f,H,\rho_0)$, define
\begin{equation}
    \mathcal{R}_D(t)
    :=G(t)-\sum_{i=0}^{D-1}\frac{t^i}{i!}G^{(i)}(0)
    =\frac{1}{(D-1)!}\int_0^t(t-s)^{D-1}G^{(D)}(s)\,ds.
    \label{eq:G_remainder_definition}
\end{equation}
Then there is a finite constant $C(x,T,d)>0$ such that
\begin{equation}
    \|\mathcal{R}_D(t)\|
    \leq C(x,T,d)t^D,
    \qquad 0\leq t\leq T.
    \label{eq:G_remainder_bound}
\end{equation}
Here, as $f$, $H$, and $\rho_0$ are fixed, their finitely many coefficient and
derivative bounds are absorbed into $C(x,T,d)$.
\end{lemma}

\begin{proof}
We first record an elementary consequence of the differential-operator
structure of $\mathcal{F}$.  Write
\begin{equation}
    \mathcal{F}
    =\sum_{|\gamma|\leq2}a_\gamma(x)\partial^\gamma,
    \label{eq:F_multiindex_form}
\end{equation}
where the coefficients $a_\gamma$ are formed from $f$, $H$, and their
derivatives as in Equation~\ref{eq:forward_operator_F}.  We claim that for
every $k\geq0$ and $r\in\{0,1,2\}$ there are tensor-valued coefficient
functions $A_{k,r,\alpha}$ such that
\begin{equation}
    \nabla^r\mathcal{F}^kq(x)
    =\sum_{|\alpha|\leq2k+r}
      A_{k,r,\alpha}(x)\partial^\alpha q(x).
    \label{eq:F_power_full_expansion}
\end{equation}
For $k=0$, this is simply the identity and its first two spatial derivatives.
Assume the claim holds for $k$.  Apply $\mathcal{F}$ using
Equation~\ref{eq:F_multiindex_form}, and then take $r$ additional spatial
derivatives.  The Leibniz rule distributes at most two derivatives from
$\mathcal{F}$ and at most $r$ further derivatives among
$A_{k,0,\alpha}$ and $\partial^\alpha q$.  Hence no derivative of $q$ of order
greater than $2k+2+r$ occurs, and all remaining factors can be collected into
new coefficient functions $A_{k+1,r,\alpha}$.  This proves
Equation~\ref{eq:F_power_full_expansion} by induction.  The same induction
shows that each $A_{k,r,\alpha}(x)$ is a finite sum of products of derivatives
of $f$ and $H$ at $x$.

By Equation~\ref{eq:time_derivatives_as_F_powers},
\begin{equation}
    G^{(D)}(s)
    =\left(
       \mathcal{F}^DP(x,s),
       \nabla_x\mathcal{F}^DP(x,s),
       \mathrm{upper}(\mathcal{H}\mathcal{F}^DP(x,s))
      \right).
    \label{eq:G_D_as_F_D}
\end{equation}
Taking $k=D$ and $r=0,1,2$ in
Equation~\ref{eq:F_power_full_expansion}, every term on the right-hand side of
Equation~\ref{eq:G_D_as_F_D} contains a spatial derivative of $P$ of order at
most $2D+2$. Therefore the estimate in
Lemma~\ref{lem:nonlinear_density_regularity}, together with the continuity at
the time endpoints, gives
\begin{equation}
    \sup_{0\leq s\leq T}\|G^{(D)}(s)\|
    \leq C_0(x,T,d)<\infty.
    \label{eq:G_D_uniform_bound}
\end{equation}
More explicitly, the finite expansion above bounds this norm by a constant
multiple of
\begin{equation}
    \sum_{|\alpha|\leq2D+2}
       \sup_{0\leq s\leq T}|\partial_x^\alpha P(x,s)|,
\end{equation}
and each summand is finite by
Equation~\ref{eq:nonlinear_density_growth_estimate} and the smooth initial
density.

Finally, Equations~\ref{eq:G_remainder_definition} and
\ref{eq:G_D_uniform_bound} imply
\begin{align}
    \|\mathcal{R}_D(t)\|
    &\leq\frac{C_0(x,T,d)}{(D-1)!}
       \int_0^t(t-s)^{D-1}\,ds\\
    &=\frac{C_0(x,T,d)}{D!}t^D.
\end{align}
Absorbing $1/D!$ into the constant proves
Equation~\ref{eq:G_remainder_bound}.
\end{proof}

\begin{theorem}\label{thm:existence_of_very_good_point_at_x}
Let $D=1+d+d(d+1)/2$, set $m=2D+2$, and fix $T>0$.  Suppose that
$f:\mathbb{R}^d\to\mathbb{R}^d$ is globally Lipschitz, belongs to $C^{m+1}$,
and has bounded derivatives of every order $1\leq|\alpha|\leq m+1$.
Suppose that $H:\mathbb{R}^d\to\mathrm{Sym}_d$ belongs to $C^{m+2}$, has
bounded derivatives of every order $1\leq|\alpha|\leq m+2$, and satisfies
\begin{equation}
    \lambda I_d\preceq H(x)\preceq\Lambda I_d,
    \qquad x\in\mathbb{R}^d,
\end{equation}
for constants $0<\lambda\leq\Lambda<\infty$.  Then, for every fixed
$x\in\mathbb{R}^d$, there exists a Schwartz probability density $\rho_0$ such
that $x$ is a non-degenerate point with respect to $(f,H,\rho_0)$; equivalently,
\begin{equation}
    \operatorname{span}\left\{
       G(x,t;f,H,\rho_0):0<t<T
    \right\}=\mathbb{R}^D.
    \label{eq:very_good_fixed_point_span}
\end{equation}
\end{theorem}

\begin{proof}
Fix $x$.  By Lemma~\ref{lem:existence_of_nondegenerate_time_jet}, choose a
Schwartz probability density $\rho_0$ such that
$G^{(0)}(0),\dots,G^{(D-1)}(0)$ form a basis of $\mathbb{R}^D$.  For this
choice, Lemma~\ref{lem:G_taylor_remainder_bound} applies.

Assume for contradiction that Equation~\ref{eq:very_good_fixed_point_span}
fails.  Since the span is a proper subspace of the finite-dimensional space
$\mathbb{R}^D$, there exists a nonzero vector $v\in\mathbb{R}^D$ such that
\begin{equation}
    v^TG(t)=0,
    \qquad 0<t<T.
    \label{eq:v_orthogonal_to_G_t}
\end{equation}
Taking the inner product of the Taylor expansion with $v$ gives
\begin{equation}
    0
    =\sum_{i=0}^{D-1}\frac{t^i}{i!}v^TG^{(i)}(0)
      +v^T\mathcal{R}_D(t),
    \qquad
    |v^T\mathcal{R}_D(t)|
      \leq C(x,T,d)\|v\|t^D.
    \label{eq:scalar_Taylor_contradiction}
\end{equation}
Since $G^{(0)}(0),\dots,G^{(D-1)}(0)$ form a basis and $v\neq0$, there is at
least one index $i$ such that $v^TG^{(i)}(0)\neq0$.  Let
\begin{equation}
    i_*:=\min\bigl\{0\leq i\leq D-1:v^TG^{(i)}(0)\neq0\bigr\}.
\end{equation}
Divide Equation~\ref{eq:scalar_Taylor_contradiction} by $t^{i_*}$ and let
$t\downarrow0$.  By the minimality of $i_*$, every term with $i<i_*$ is zero;
every term with $i>i_*$ tends to zero; and the remainder satisfies
\begin{equation}
    \frac{|v^T\mathcal{R}_D(t)|}{t^{i_*}}
    \leq C(x,T,d)\|v\|t^{D-i_*}\longrightarrow0,
\end{equation}
because $i_*\leq D-1$.  Consequently,
\begin{equation}
    \frac{1}{i_*!}v^TG^{(i_*)}(0)=0,
\end{equation}
contradicting the definition of $i_*$.  Thus
Equation~\ref{eq:very_good_fixed_point_span} holds, and $x$ is a non-degenerate
point.
\end{proof}

\subsubsection{Non-degeneracy on finite grids and genericity}

For a positive integer $M$, define the finite grid
\begin{equation}
    A_M
    :=\left\{
       \left(\frac{k_1}{M},\dots,\frac{k_d}{M}\right):
       k_1,\dots,k_d\in\mathbb{Z},\ 
       \left|\left(\frac{k_1}{M},\dots,\frac{k_d}{M}\right)\right|\leq M
    \right\}.
    \label{eq:finite_grid_A_M}
\end{equation}
Let
\begin{equation}
    \mathcal{P}'
    :=\left\{
       p\in BC^2(\mathbb{R}^d)\cap L^1(\mathbb{R}^d):
       p\geq0,\ \int_{\mathbb{R}^d}p(x)\,dx=1
    \right\},
    \label{eq:P_prime_definition}
\end{equation}
equipped with the norm
\begin{equation}
    \|p\|_{BC^2+L^1}:=\|p\|_{BC^2}+\|p\|_{L^1}.
    \label{eq:BC2_L1_norm}
\end{equation}
Denote by $\mathcal{P}'_M$ the subset of $\mathcal{P}'$ consisting of those
$p_0$ for which every point of $A_M$ is non-degenerate with respect to
$(f,H,p_0)$.

\begin{lemma}\label{lem:finite_very_good_grid_dense}
Let $D=1+d+d(d+1)/2$, set $m=2D+2$, and fix $T>0$.  Suppose that $f$ and $H$
satisfy the hypotheses of
Theorem~\ref{thm:existence_of_very_good_point_at_x}.  Then, for every positive
integer $M$, the set $\mathcal{P}'_M$ is dense in $\mathcal{P}'$ with respect
to the norm $\|\cdot\|_{BC^2+L^1}$.
\end{lemma}

\begin{proof}
The set $A_M$ is finite: if
$x=(k_1/M,\dots,k_d/M)\in A_M$, then $|k_j|\leq M^2$ for every $j$.
Enumerate it as $A_M=\{x_1,\dots,x_N\}$.  By
Theorem~\ref{thm:existence_of_very_good_point_at_x}, for each $1\leq j\leq N$
there is a Schwartz probability density $p^{(j)}$ such that $x_j$ is non-degenerate
 with respect to $(f,H,p^{(j)})$.

We first combine these densities into one Schwartz probability density that
is non-degenerate at every point of $A_M$.  Set $q_1=p^{(1)}$.  Suppose that, for
some $2\leq k\leq N$, a Schwartz probability density $q_{k-1}$ has already
been chosen so that $x_1,\dots,x_{k-1}$ are non-degenerate with respect to
$(f,H,q_{k-1})$.  For $0\leq\theta\leq1$, put
\begin{equation}
    q_{k,\theta}:=(1-\theta)q_{k-1}+\theta p^{(k)}.
    \label{eq:finite_grid_inductive_mixture}
\end{equation}
For each $y\in\{x_1,\dots,x_{k-1}\}$, choose times
$t_{y,1},\dots,t_{y,D}\in[0,T]$ such that
\begin{equation}
    \det\left[
       G(y,t_{y,1};f,H,q_{k-1})\ \cdots\
       G(y,t_{y,D};f,H,q_{k-1})
    \right]\neq0.
    \label{eq:old_point_witness_times}
\end{equation}
For $y=x_k$, choose such times with $p^{(k)}$ in place of $q_{k-1}$.
For each of these finitely many points, define
\begin{equation}
    F_y(\theta)
    :=\det\left[
       G(y,t_{y,1};f,H,q_{k,\theta})\ \cdots\
       G(y,t_{y,D};f,H,q_{k,\theta})
    \right].
    \label{eq:finite_grid_determinant_polynomial}
\end{equation}
The Fokker--Planck equation is linear in its initial density.  Uniqueness of
its solution therefore gives
\begin{equation}
    G(y,t;f,H,q_{k,\theta})
    =(1-\theta)G(y,t;f,H,q_{k-1})
      +\theta G(y,t;f,H,p^{(k)}).
    \label{eq:G_linear_in_initial_density}
\end{equation}
Consequently, $F_y$ is a polynomial in $\theta$ of degree at most $D$.  It is
not the zero polynomial: by Equation~\ref{eq:old_point_witness_times},
$F_y(0)\neq0$ for $y=x_1,\dots,x_{k-1}$, whereas $F_{x_k}(1)\neq0$ by the
choice of the witness times for $x_k$.  Hence each $F_y$ has only finitely
many zeros.  We may choose $\theta_k\in(0,1)$ outside the finite union of
these zero sets and set $q_k=q_{k,\theta_k}$.  Then
$x_1,\dots,x_k$ are all non-degenerate with respect to $(f,H,q_k)$.  Moreover,
$q_k$ remains a Schwartz probability density, since it is a convex
combination of two such densities.  Repeating this finite construction gives
a Schwartz probability density
\begin{equation}
    p_M:=q_N
    \label{eq:p_M_finite_grid_density}
\end{equation}
for which every point of $A_M$ is non-degenerate.

Now fix $p\in\mathcal{P}'$ and $\varepsilon>0$.  For $0<\lambda<1$, define
\begin{equation}
    p_\lambda:=(1-\lambda)p+\lambda p_M.
    \label{eq:density_approximation_mixture}
\end{equation}
Because $p_M$ is Schwartz, $p_M$ and all its derivatives of order at most two
are bounded, and $p_M\in L^1(\mathbb{R}^d)$.  Thus
$p_M\in BC^2(\mathbb{R}^d)\cap L^1(\mathbb{R}^d)$, and
$p_\lambda\in\mathcal{P}'$.

For each $y\in A_M$, choose times $s_{y,1},\dots,s_{y,D}\in[0,T]$ witnessing
that $y$ is non-degenerate for $p_M$, and let
\begin{equation}
    h_y(\lambda)
    :=\det\left[
       G(y,s_{y,1};f,H,p_\lambda)\ \cdots\
       G(y,s_{y,D};f,H,p_\lambda)
    \right].
    \label{eq:approximation_determinant_polynomial}
\end{equation}
As above, $h_y$ is a polynomial of degree at most $D$.  Since
$h_y(1)\neq0$, it is not identically zero and has only finitely many roots.
The exceptional set
\begin{equation}
    E_M:=\bigcup_{y\in A_M}\{\lambda\in(0,1):h_y(\lambda)=0\}
    \label{eq:finite_exceptional_lambda_set}
\end{equation}
is therefore finite.  We can consequently choose
$\lambda\in(0,1)\setminus E_M$ arbitrarily small, and in particular so that
\begin{equation}
    \lambda\|p_M-p\|_{BC^2+L^1}<\varepsilon.
\end{equation}
For this choice, every determinant in
Equation~\ref{eq:approximation_determinant_polynomial} is nonzero.  Hence
every $y\in A_M$ is non-degenerate with respect to $(f,H,p_\lambda)$, so
$p_\lambda\in\mathcal{P}'_M$.  Finally,
\begin{equation}
    \|p_\lambda-p\|_{BC^2+L^1}
    =\lambda\|p_M-p\|_{BC^2+L^1}
    <\varepsilon.
\end{equation}
Since $p$ and $\varepsilon$ were arbitrary, $\mathcal{P}'_M$ is dense in
$\mathcal{P}'$.
\end{proof}

For an integer $q\geq1$, write
\begin{equation}
    P_q(x):=1+|x|^{2q}.
    \label{eq:polynomial_weight_P_q}
\end{equation}
Following Palczewski~\cite{palczewski2023}, for an integer $\ell\geq0$ set
\begin{equation}
    \|h\|_{BC_{P_q}^{\ell}}
    :=\sum_{|\alpha|\leq\ell}
       \sup_{x\in\mathbb{R}^d}
       \left|\partial^\alpha\left(\frac{h(x)}{P_q(x)}\right)\right|.
    \label{eq:paper_weighted_BC_norm}
\end{equation}
We also introduce the derivative-by-derivative weighted norm
\begin{equation}
    |||h|||_{BC_{P_q}^{\ell}}
    :=\sum_{|\alpha|\leq\ell}
       \sup_{x\in\mathbb{R}^d}
       \frac{|\partial^\alpha h(x)|}{P_q(x)}.
    \label{eq:derivative_weighted_BC_norm}
\end{equation}

\begin{lemma}\label{lem:equivalent_weighted_BC_norms}
For every pair of integers $\ell\geq0$ and $q\geq1$, there is a constant
$C_{\ell,q,d}\geq1$ such that
\begin{equation}
    C_{\ell,q,d}^{-1}|||h|||_{BC_{P_q}^{\ell}}
    \leq \|h\|_{BC_{P_q}^{\ell}}
    \leq C_{\ell,q,d}|||h|||_{BC_{P_q}^{\ell}}
    \label{eq:weighted_BC_norm_equivalence}
\end{equation}
whenever either side is finite.  In particular, the two norms define the same
weighted space.
\end{lemma}

\begin{proof}
For every multi-index $\gamma$, the polynomial weight satisfies
\begin{equation}
    \sup_{x\in\mathbb{R}^d}
       \frac{|\partial^\gamma P_q(x)|}{P_q(x)}<\infty,
    \qquad
    \sup_{x\in\mathbb{R}^d}
       P_q(x)|\partial^\gamma(P_q^{-1})(x)|<\infty.
    \label{eq:polynomial_weight_derivative_ratios}
\end{equation}
The first bound follows directly because $P_q$ is a positive polynomial
of degree $2q$.  The second follows by differentiating
$P_qP_q^{-1}=1$ inductively; every derivative of $P_q^{-1}$ is a finite sum
of products of derivatives of $P_q$ divided by a power of $P_q$, and the
resulting functions are bounded both on compact sets and as $|x|\to\infty$.

Put $g=h/P_q$.  Since $h=P_qg$, the Leibniz rule and the first estimate in
Equation~\ref{eq:polynomial_weight_derivative_ratios} give, for
$|\alpha|\leq\ell$,
\begin{equation}
    \sup_x\frac{|\partial^\alpha h(x)|}{P_q(x)} = \sup_x\frac{|\partial^\alpha (g(x) P_q(x))|}{P_q(x)}
    \leq C_{\ell,q,d}
       \sum_{|\beta|\leq|\alpha|}\sup_x|\partial^\beta g(x)|.
\end{equation}
Summing over $\alpha$ proves the left-hand inequality in
Equation~\ref{eq:weighted_BC_norm_equivalence}.  Conversely, applying the
Leibniz rule to $g=hP_q^{-1}$ and using the second estimate in
Equation~\ref{eq:polynomial_weight_derivative_ratios} gives
\begin{equation}
    \sup_x|\partial^\alpha g(x)| = \sup_x|\frac{P_q(x) \partial^\alpha (h(x) P^{-1}_q(x))}{P_q(x)}|
    \leq C_{\ell,q,d}
       \sum_{|\beta|\leq|\alpha|}
       \sup_x\frac{|\partial^\beta h(x)|}{P_q(x)}.
\end{equation}
Summing again proves the other inequality.
\end{proof}

\begin{theorem}[Forward weighted estimate; Corollary 2.8 of
Palczewski~\cite{palczewski2023}]
\label{thm:forward_weighted_BC_estimate}
Fix integers $\ell\geq2$ and $q\geq1$, and fix $T>0$.  Suppose that
$f:\mathbb{R}^d\to\mathbb{R}^d$ is globally Lipschitz, belongs to
$C^{\ell+1}$, and has bounded derivatives of every order
$1\leq|\alpha|\leq\ell+1$.  Suppose that
$H:\mathbb{R}^d\to\mathrm{Sym}_d$ belongs to $C^{\ell+2}$, has bounded
derivatives of every order $1\leq|\alpha|\leq\ell+2$, and satisfies
\begin{equation}
    \lambda I_d\preceq H(x)\preceq\Lambda I_d,
    \qquad x\in\mathbb{R}^d,
\end{equation}
for constants $0<\lambda\leq\Lambda<\infty$.  If
$h\in BC(\mathbb{R}^d)\cap BC_{P_q}^{\ell}(\mathbb{R}^d)$ and $W$ is the
solution of
\begin{equation}
    \partial_tW
    =-\sum_{i=1}^d\partial_i(f_iW)
      +\frac12\sum_{i,j=1}^d\partial_{ij}(H_{ij}W),
    \qquad W(\cdot,0)=h,
    \label{eq:forward_signed_initial_value_problem}
\end{equation}
then
\begin{equation}
    \sup_{0\leq t\leq T}\|W(\cdot,t)\|_{BC_{P_q}^{\ell}}
    \leq C_{T,f,H,\ell,q}\|h\|_{BC_{P_q}^{\ell}}.
    \label{eq:forward_weighted_BC_estimate}
\end{equation}
The initial function $h$ may be signed.
\end{theorem}

\begin{proof}
Use the coefficients $\beta$ and $c$ from
Equation~\ref{eq:mending_beta_c}, put $a=H/2$, and choose
$\kappa>\|c\|_\infty+1$, so that $c_\kappa=c+\kappa\geq1$.  Set
\begin{equation}
    u(s,x):=W(x,T-s),
    \qquad
    v(s,x):=e^{\kappa s}u(s,x).
\end{equation}
Since $\mathcal{F}=\mathcal{L}_{\beta}-c$ by
Equation~\ref{eq:mending_forward_operator} and the coefficients are
time independent, differentiation gives
\begin{equation}
    \partial_s v
    =\kappa v-e^{\kappa s}\mathcal{F}W(\cdot,T-s)
    =-\mathcal{L}_{\beta}v+c_\kappa v.
\end{equation}
Thus $v$ solves
\begin{equation}
    \partial_sv+\mathcal{L}_{\beta}v-c_\kappa v=0,
    \qquad v(T,x)=e^{\kappa T}h(x).
    \label{eq:shifted_backward_problem_for_weighted_estimate}
\end{equation}

We check the hypotheses of Corollary~2.8 of
Palczewski~\cite{palczewski2023}. The SDE for the Feynman--Kac
representation has drift $\beta=\nabla\!\cdot H-f$ and diffusion
$\sigma=H^{1/2}$.  Both are continuous, have at most linear growth, and have
continuous bounded spatial derivatives through order $\ell$; the required regularity
for $\sigma$ follows from the smooth matrix square-root map on
$\{H:\lambda I_d\preceq H\preceq\Lambda I_d\}$.  Moreover,
$a=H/2$ is uniformly elliptic.  The killing coefficient
\begin{equation}
    c_\kappa
    =\nabla\!\cdot f
      -\frac12\sum_{i,j=1}^d\partial_{ij}H_{ij}+\kappa
\end{equation}
is strictly positive and has continuous bounded derivatives through order
$\ell$; this is where derivatives of $f$ through order $\ell+1$ and of $H$
through order $\ell+2$ are used.  The source term is zero, while the terminal
function $e^{\kappa T}h$ belongs to
$BC(\mathbb{R}^d)\cap BC_{P_q}^{\ell}(\mathbb{R}^d)$.  By
Lemma~\ref{lem:equivalent_weighted_BC_norms}, its derivatives through order
$\ell$ are continuous and bounded in absolute value by a constant multiple of
$P_q$.  Thus the regularity, ellipticity, positivity, and polynomial-growth
assumptions of Corollary~2.8 all hold.  That corollary yields
\begin{equation}
    \sup_{0<s<T}\|v(s,\cdot)\|_{BC_{P_q}^{\ell}}
    \leq C_{T,f,H,\ell,q}e^{\kappa T}
       \|h\|_{BC_{P_q}^{\ell}}.
\end{equation}
Since
\begin{equation}
    W(x,t)=e^{-\kappa(T-t)}v(T-t,x),
\end{equation}
the same estimate, after changing the constant, gives
Equation~\ref{eq:forward_weighted_BC_estimate} for $0<t<T$.  Continuity up to
the endpoints gives the stated estimate on $[0,T]$.
\end{proof}

\begin{lemma}\label{lem:finite_very_good_grid_open}
Under the hypotheses of
Lemma~\ref{lem:finite_very_good_grid_dense}, the set $\mathcal{P}'_M$ is open
in $\mathcal{P}'$ with respect to the norm $\|\cdot\|_{BC^2+L^1}$.
\end{lemma}

\begin{proof}
Fix $p_0\in\mathcal{P}'_M$.  For each $x\in A_M$, choose times
$t_{x,1},\dots,t_{x,D}\in[0,T]$ such that
\begin{equation}
    \left\{G(x,t_{x,i};f,H,p_0)\right\}_{i=1}^D
    \quad\text{spans }\mathbb{R}^D.
    \label{eq:open_witness_times}
\end{equation}
For arbitrary $t_1,\dots,t_D\in[0,T]$, define
\begin{align}
    R_{p_0}(x,t_1,\dots,t_D)
    :=\min\bigl\{r\geq0:;&\text{there exist }v_1,\dots,v_D\in\mathbb{R}^D
       \text{ with }\|v_i\|\leq r,\\
    &\left\{G(x,t_i;f,H,p_0)+v_i\right\}_{i=1}^D
       \text{ does not span }\mathbb{R}^D\bigr\}.
    \label{eq:robust_spanning_radius}
\end{align}
The set of singular $D$-tuples is closed in $(\mathbb{R}^D)^D$.  Hence, if
the unperturbed tuple spans $\mathbb{R}^D$, its distance from that closed set
is positive; the minimum in
Equation~\ref{eq:robust_spanning_radius} is attained because the problem is
finite-dimensional.  Therefore
\begin{equation}
    r_x:=R_{p_0}(x,t_{x,1},\dots,t_{x,D})>0.
\end{equation}
Since $A_M$ is finite,
\begin{equation}
    r_M:=\min_{x\in A_M}r_x>0.
    \label{eq:uniform_grid_spanning_radius}
\end{equation}

We next establish the perturbation estimate needed to preserve these witness
tuples.  Let $p\in\mathcal{P}'$ and set
\begin{equation}
    h:=p_0-p\in BC^2(\mathbb{R}^d)\cap L^1(\mathbb{R}^d),
    \qquad
    w(x,t):=P(x,t;f,H,p_0)-P(x,t;f,H,p).
    \label{eq:difference_initial_data_and_solution}
\end{equation}
By linearity and uniqueness of the Fokker--Planck evolution, $w$ solves
Equation~\ref{eq:mending_forward_equation} with initial function $h$.
Apply Theorem~\ref{thm:forward_weighted_BC_estimate} with derivative order
$\ell=2$ and polynomial-growth parameter $q=1$.  Its coefficient hypotheses
are satisfied because the standing assumptions with $m=2D+2$ provide, in
particular, derivatives of $f$ through order three and of $H$ through order
four.  Furthermore, $h\in BC^2(\mathbb{R}^d)$, and hence
\begin{equation}
    |||h|||_{BC_{P_1}^2}
    \lesssim \|h\|_{BC^2}
    \leq\|h\|_{BC^2+L^1}.
    \label{eq:weighted_initial_difference_bound}
\end{equation}
Lemma~\ref{lem:equivalent_weighted_BC_norms} shows that
$h\in BC_{P_1}^2(\mathbb{R}^d)$ and permits us to pass from the
derivative-by-derivative norm to the paper's norm, apply
Theorem~\ref{thm:forward_weighted_BC_estimate}, and then pass back.  We obtain
\begin{align}
    \sup_{0\leq t\leq T}|||w(\cdot,t)|||_{BC_{P_1}^2}
    &\leq C_d\sup_{0\leq t\leq T}
       \|w(\cdot,t)\|_{BC_{P_1}^2}\\
    &\leq C_{T,f,H,d}\|h\|_{BC_{P_1}^2}\\
    &\leq C_{T,f,H,d}|||h|||_{BC_{P_1}^2}\\
    &\leq C_{T,f,H,d}\|p-p_0\|_{BC^2+L^1}.
    \label{eq:weighted_difference_schauder_estimate}
\end{align}

Every $x\in A_M$ satisfies $|x|\leq M$, thus $|P_q(x)|$ is bounded.  Therefore
Equations~\ref{eq:derivative_weighted_BC_norm} and
\ref{eq:weighted_difference_schauder_estimate} imply, uniformly for
$x\in A_M$ and $0\leq t\leq T$,
\begin{equation}
    \sum_{|\alpha|\leq2}|\partial_x^\alpha w(x,t)|
    \leq C_{M,T,f,H}\|p-p_0\|_{BC^2+L^1}.
    \label{eq:local_unweighted_difference_bound}
\end{equation}
Since $G$ consists of the value, gradient, and upper-triangular Hessian entries
of the density, there is a dimensional constant $C_d$ such that
\begin{align}
    &\|G(x,t;f,H,p)-G(x,t;f,H,p_0)\|\\
    &\qquad\leq C_d
       \sum_{|\alpha|\leq2}|\partial_x^\alpha w(x,t)|
     \leq C_*\|p-p_0\|_{BC^2+L^1},
    \label{eq:G_initial_density_continuity}
\end{align}
where $C_*=C_dC_{M,T,f,H}$ is independent of $p$.

Choose
\begin{equation}
    \delta:=\frac{r_M}{2C_*}>0.
    \label{eq:open_neighborhood_delta}
\end{equation}
If $p\in\mathcal{P}'$ and
$\|p-p_0\|_{BC^2+L^1}<\delta$, then for every $x\in A_M$ and
$1\leq i\leq D$,
\begin{equation}
    \|G(x,t_{x,i};f,H,p)-G(x,t_{x,i};f,H,p_0)\|<r_M\leq r_x.
\end{equation}
The definition of $r_x$ now shows that
$\{G(x,t_{x,i};f,H,p)\}_{i=1}^D$ still spans $\mathbb{R}^D$.  Hence every
$x\in A_M$ remains a non-degenerate point with respect to $(f,H,p)$, and therefore
$p\in\mathcal{P}'_M$.  We have exhibited a relative
$\|\cdot\|_{BC^2+L^1}$-neighborhood of $p_0$ contained in
$\mathcal{P}'_M$, proving openness.
\end{proof}

\begin{lemma}\label{lem:P_prime_is_Baire}
The space $\mathcal{P}'$, equipped with the metric induced by
$\|\cdot\|_{BC^2+L^1}$, is a Baire space.
\end{lemma}

\begin{proof}
We prove that $\mathcal{P}'$ is complete.  Let $(p_n)_{n\geq1}$ be a Cauchy
sequence in $\mathcal{P}'$ with respect to
$\|\cdot\|_{BC^2+L^1}$.  It is Cauchy both in
$BC^2(\mathbb{R}^d)$ and in $L^1(\mathbb{R}^d)$.  Since these are Banach
spaces, there exist $p\in BC^2(\mathbb{R}^d)$ and
$q\in L^1(\mathbb{R}^d)$ such that
\begin{equation}
    \|p_n-p\|_{BC^2}\longrightarrow0,
    \qquad
    \|p_n-q\|_{L^1}\longrightarrow0.
    \label{eq:P_prime_two_limits}
\end{equation}
Here the completeness of $BC^2$ follows from the usual uniform-limit
argument: the functions and all their derivatives of order at most two have
uniform limits, and the limits of the derivative sequences are the
corresponding derivatives of $p$.

The $BC^2$ convergence implies pointwise convergence $p_n(x)\to p(x)$ for
every $x$.  On the other hand, from the $L^1$ convergence we may extract a
subsequence converging to $q$ almost everywhere.  Hence $p=q$ almost
everywhere.  In particular, $p\in L^1(\mathbb{R}^d)$ and
\begin{equation}
    \|p_n-p\|_{BC^2+L^1}\longrightarrow0.
\end{equation}
Since every $p_n$ is nonnegative, its pointwise limit $p$ is nonnegative.
Moreover, $L^1$ convergence gives
\begin{equation}
    \int_{\mathbb{R}^d}p(x)\,dx
    =\lim_{n\to\infty}\int_{\mathbb{R}^d}p_n(x)\,dx
    =1.
\end{equation}
Thus $p\in\mathcal{P}'$, so $\mathcal{P}'$ is complete.  The Baire category
theorem now implies that $\mathcal{P}'$ is a Baire space.
\end{proof}

Let
\begin{equation}
    \mathcal{P}_{L^1}
    :=\left\{
       p\in L^1(\mathbb{R}^d):p\geq0,\
       \int_{\mathbb{R}^d}p(x)\,dx=1
    \right\}
    \label{eq:L1_probability_densities}
\end{equation}
be the space of probability distributions possessing an $L^1$ density, and
define
\begin{equation}
    \mathcal{P}_0
    :=\left\{
       p\in\mathcal{P}_{L^1}:(f,H,p)\text{ is a non-degenerate triple}
    \right\}.
    \label{eq:P_zero_very_good_densities}
\end{equation}

\begin{theorem}\label{thm:very_good_densities_are_comeager}
Let $D=1+d+d(d+1)/2$, set $m=2D+2$, and fix $T>0$.  Suppose that $f$ and $H$
satisfy the hypotheses of
Theorem~\ref{thm:existence_of_very_good_point_at_x}.  Then
$\mathcal{P}_0\cap\mathcal{P}'$ is comeager in $\mathcal{P}'$ under the norm
$\|\cdot\|_{BC^2+L^1}$.  In particular,
$\mathcal{P}_0\cap\mathcal{P}'$ is dense in $\mathcal{P}'$ in that norm, and
it is also dense in $\mathcal{P}_{L^1}$ under the $L^1$ norm.
\end{theorem}

\begin{proof}
Consider the residual set
\begin{equation}
    \mathcal{R}:=\bigcap_{M=1}^{\infty}\mathcal{P}'_M.
    \label{eq:residual_finite_grid_intersection}
\end{equation}
For every $M$, Lemmas~\ref{lem:finite_very_good_grid_dense} and
\ref{lem:finite_very_good_grid_open} show that $\mathcal{P}'_M$ is open and
dense in $\mathcal{P}'$.  Thus $\mathcal{R}$ is a countable intersection of
open dense subsets of $\mathcal{P}'$.  By
Lemma~\ref{lem:P_prime_is_Baire}, $\mathcal{R}$ is dense in
$\mathcal{P}'$; its complement is a countable union of closed nowhere dense
sets, so $\mathcal{R}$ is comeager.

The set
\begin{equation}
    A_\infty:=\bigcup_{M=1}^{\infty}A_M
    \label{eq:dense_union_of_grids}
\end{equation}
is dense in $\mathbb{R}^d$.  Indeed, given $x\in\mathbb{R}^d$, choose $M$
large and round each coordinate of $Mx$ to an integer $k_i$.  Then
\begin{equation}
    y_M:=\left(\frac{k_1}{M},\dots,\frac{k_d}{M}\right)
    \quad\text{satisfies}\quad
    |y_M-x|\leq\frac{\sqrt d}{2M},
\end{equation}
and, for all sufficiently large $M$, $|y_M|\leq M$, so $y_M\in A_M$.

If $p\in\mathcal{R}$, then $p\in\mathcal{P}'_M$ for every $M$.  Hence every
point in $A_\infty$ is non-degenerate with respect to $(f,H,p)$.  Since
$A_\infty$ is dense, $(f,H,p)$ is a non-degenerate triple, and therefore
\begin{equation}
    \mathcal{R}\subseteq\mathcal{P}_0\cap\mathcal{P}'.
    \label{eq:residual_set_contained_in_P_zero}
\end{equation}
A superset of a comeager set is comeager, so
$\mathcal{P}_0\cap\mathcal{P}'$ is comeager in $\mathcal{P}'$.  It is also
dense there because it contains the dense set $\mathcal{R}$.

It remains to pass to the $L^1$ topology on all probability densities.
The set $\mathcal{P}'$ is dense in $\mathcal{P}_{L^1}$ under the $L^1$ norm.
Indeed, nonnegative smooth compactly supported functions are dense in the
nonnegative cone of $L^1(\mathbb{R}^d)$ by truncation and mollification; after
dividing such an approximation by its integral, it is a smooth compactly
supported probability density and hence belongs to $\mathcal{P}'$.

Now fix $p\in\mathcal{P}_{L^1}$ and $\varepsilon>0$.  Choose
$q\in\mathcal{P}'$ such that
\begin{equation}
    \|p-q\|_{L^1}<\frac{\varepsilon}{2}.
\end{equation}
By the density of $\mathcal{P}_0\cap\mathcal{P}'$ in $\mathcal{P}'$ under
$\|\cdot\|_{BC^2+L^1}$, there exists
$r\in\mathcal{P}_0\cap\mathcal{P}'$ such that
\begin{equation}
    \|q-r\|_{BC^2+L^1}<\frac{\varepsilon}{2}.
\end{equation}
Consequently,
\begin{equation}
    \|p-r\|_{L^1}
    \leq\|p-q\|_{L^1}+\|q-r\|_{L^1}
    <\varepsilon.
\end{equation}
This proves that $\mathcal{P}_0\cap\mathcal{P}'$ is dense in
$\mathcal{P}_{L^1}$ in the $L^1$ norm.
\end{proof}

\subsection{Open and dense identifiability on the torus \texorpdfstring{$\mathbb{T}^d$}{T\string^d}}
\label{sec:main1-proof-torus}

\paragraph{Proof sketch.}
We approximate a continuous target density by a periodized Gaussian
mixture $\rho_L$. Lemma~\ref{lem:ext_on_torus} constructs a second
periodized mixture $\rho_{(S,s_0)}$ such that
$\rho_0=(1-\delta)\rho_L+\delta\rho_{(S,s_0)}$ is non-degenerate at
every point of $\mathbb{T}^d$. By choosing the first approximation
and then taking $\delta$ small, we can make $\rho_0$ arbitrarily
close to the target in $L^1$.

To preserve non-degeneracy under perturbations, we take the spanning
times at each point in a common compact subinterval of $(0,T)$.
Maximizing the distance to rank deficiency over the corresponding
$D$-tuples of vectors gives a positive continuous function of $x$.
Its minimum is positive by compactness of the torus. On the chosen
time interval, convolution with
the periodic heat kernel and its spatial derivatives controls
changes in $G(x,t)$ by the $L^1$ size of the perturbation of the
initial density. A sufficiently small $L^1$ ball about $\rho_0$
therefore preserves non-degeneracy everywhere and consists of
identifying densities by Proposition~\ref{prop:main1-rank}.
Since continuous probability densities are dense in $L^1$, the
centers of these balls are dense as well, and their union is the
required open dense set.

Fix $T>0$. We regard $\mathbb{T}^d=\mathbb{R}^d/\mathbb{Z}^d$ as the unit cube with periodic boundary conditions and consider
\begin{equation}\label{eq:SDE_nonlinear_torus}
  dX_t=f(X_t)\,dt+\sigma(X_t)\,dB_t,\qquad X_0\sim\rho_0.
\end{equation}
The coefficient pairs used for comparison belong to $\mathcal{A}(\mathbb{T}^d)$,
and initial densities may belong to $\mathcal{P}_{L^1}(\mathbb{T}^d)$.
Identifiable triples and non-degenerate points are as in
Definitions~\ref{def:notation_good_triple} and \ref{def:notation_very_good_triple}.
In the construction below $f=0$ and $H=I_d$. The heat-kernel representation
makes the density of every $L^1$ initial law smooth for $t>0$, so
$I_x=(0,T)$ at every $x$ for the reference heat flow.

\begin{theorem}\label{thm:open_and_dense_on_torus}
For $f=0$ and $H=I_d$, every continuous probability density $\rho$ on $\mathbb{T}^d$ and every $\varepsilon>0$ admit a probability density $\rho_0$ and a radius $r>0$ such that
\begin{equation}
  \|\rho-\rho_0\|_{L^1(\mathbb{T}^d)}<\varepsilon
\end{equation}
and $(f,H,\rho_1)$ is identifiable on $[0,T]$ whenever $\rho_1\in\mathcal{P}_{L^1}(\mathbb{T}^d)$ and $\|\rho_1-\rho_0\|_{L^1(\mathbb{T}^d)}<r$. Consequently, the identifiable initial densities contain an $L^1$-open dense subset of $\mathcal{P}_{L^1}(\mathbb{T}^d)$.
\end{theorem}

\begin{proof}
We construct the centre $\rho_0$. Let $\bar\rho$ be the zero extension to $\mathbb{R}^d$ of the density $\rho$ on $[0,1)^d$. Choose a common variance $s_0^2>0$ and a finite Gaussian mixture
\begin{equation}
  \rho_M=\sum_{k=1}^N a_k\mathcal N(\nu_k,s_0^2I_d),
  \qquad a_k>0,\quad \sum_{k=1}^N a_k=1,
\end{equation}
such that $\|\rho_M-\bar\rho\|_{L^1(\mathbb{R}^d)}<\varepsilon/8$. Indeed, convolution of $\bar\rho$ with the centred Gaussian of variance $s_0^2I_d$ converges to $\bar\rho$ in $L^1$ as $s_0\downarrow0$. For fixed $s_0$, truncate the convolution integral to a large compact set and partition that set into sufficiently small cells. Replacing each cell by its $\bar\rho$-mass at a representative point changes the convolution by an arbitrarily small amount in $L^1$, by continuity of Gaussian translation in $L^1$. After normalizing the finite weights, this gives the required mixture.

Periodize $\rho_M$:
\begin{equation}\label{eq:rhoL}
  \rho_L(x)=\sum_{k=1}^N\sum_{z\in\mathbb Z^d}
    \frac{a_k}{(2\pi s_0^2)^{d/2}}
    \exp\!\left(-\frac{|x+z-\nu_k|^2}{2s_0^2}\right),
    \qquad x\in\mathbb{T}^d.
\end{equation}
The periodization operator is an $L^1$ contraction, and the periodization of $\bar\rho$ equals $\rho$ almost everywhere. Therefore
\begin{equation}
  \|\rho_L-\rho\|_{L^1(\mathbb{T}^d)}
  \leq\|\rho_M-\bar\rho\|_{L^1(\mathbb R^d)}
  <\varepsilon/8.
\end{equation}
Shifting any $\nu_k$ by a vector of $\mathbb Z^d$ does not change $\rho_L$. We henceforth take every $\nu_k\in[0,1)^d$, before choosing any of the parameters below.

Set
\begin{equation}
  D=1+d+\frac{d(d+1)}2,\qquad
  Z_1=\{-d-1,\ldots,d+1\}^d,\qquad
  Z_0=Z_1\setminus\{0\}.
\end{equation}
Choose unit vectors $\mu_1,\ldots,\mu_D$ in the strictly positive orthant so that their vectors span $\mathbb R^d$, their matrices $\mu_j\mu_j^T$ span $\mathrm{Sym}_d$, and $z\cdot\mu_j\neq0$ for every $z\in Z_0$. Such a choice exists: if a symmetric matrix $C$ satisfies $u^TCu=0$ for every vector $u$ in the positive orthant, its quadratic polynomial vanishes on an open set and hence $C=0$. Thus the rank-one matrices from that orthant span $\mathrm{Sym}_d$. We may select finitely many that span and avoid the finitely many hyperplanes $z\cdot u=0$; the spanning conditions persist under sufficiently small perturbations. The chosen rank-one matrices spanning $\mathrm{Sym}_d$ also force the vectors to span $\mathbb R^d$.

For a finite set $S\subset\mathbb R^d$, let $\rho'_{(S,s_0)}$ be the equally weighted mixture of the Gaussians $\mathcal N(v,s_0^2I_d)$, $v\in S$, and let $\rho_{(S,s_0)}$ be its periodization on $\mathbb{T}^d$.

\begin{lemma}\label{lem:ext_on_torus}
For every $0<\delta<1$, there is a finite set $S\subset(0,1)^d$ such that every point of $\mathbb{T}^d$ is non-degenerate for
\begin{equation}
  \bigl(0,I_d,(1-\delta)\rho_L+\delta\rho_{(S,s_0)}\bigr).
\end{equation}
One may take $\#S=DK$, where $K=(2d+3)^d(4D+2N)+4$.
\end{lemma}

To prove Lemma~\ref{lem:ext_on_torus}, set
\begin{equation}
  K=(2d+3)^d(4D+2N)+4,\qquad
  v(n,j)=2^nc_j\mu_j,\qquad
  d(n,j;x,z)=|x-v(n,j)-z|^2,
\end{equation}
where $1\leq n\leq K$, $1\leq j\leq D$, $z\in Z_1$, and $0<c_j<2^{-K}$.

\begin{lemma}\label{lem:ext_c_i_torus}
The parameters $c_1,\ldots,c_D$ can be chosen so that, for every $x\in[0,1]^d$ and each target direction $j$, at least four distinct indices $n_i\in\{1,\ldots,K\}$ satisfy both conditions:
\begin{enumerate}
\item If $(n,j',z)\neq(n_i,j,0)$, then
$d(n,j';x,z)\neq d(n_i,j;x,0)$ for every $n,j',z$.
\item $ |x-\nu_k-z|^2\neq d(n_i,j;x,0)$ for every $1\leq k\leq N$ and $z\in Z_1$.
\end{enumerate}
\end{lemma}

\begin{proof}
Fix a target direction, initially $j=1$. Condition 2 excludes a collision with one of the original Gaussian centres; Claim~\ref{claim:lem5_1} counts these indices. Condition 1 splits into three disjoint cases: a centre on another ray $j'\neq1$, counted by Claim~\ref{claim:lem5_2}; a centre on the same ray with a nonzero lattice shift, namely $j' =1$ and $z \ne 0$, counted by Claim~\ref{claim:lem5_3}; and a different centre on the same ray with zero shift, namely $(j',z) = (1,0)$ and $n \ne n_i$, counted by Claim~\ref{claim:lem5_4}. We first establish the four bounds and then count the excluded target indices.

\begin{claim}\label{claim:lem5_1}
For fixed $x\in[0,1]^d$, $k\in\{1,\ldots,N\}$, and $z\in Z_1$, at most two indices $m\in\{1,\ldots,K\}$ satisfy
\begin{equation}
  |x-\nu_k-z|^2=d(m,1;x,0).
\end{equation}
\end{claim}
\begin{proof}
Put $r=2^mc_1$. The equation is
\begin{equation}
  |x-\nu_k-z|^2=|x-r\mu_1|^2
  =|x|^2-2r\,x\cdot\mu_1+r^2.
\end{equation}
It is a quadratic equation in $r$, with leading coefficient one, and therefore has at most two real roots. The numbers $2^mc_1$ are distinct.
\end{proof}

\begin{claim}\label{claim:lem5_2}
If $j\neq1$ and $c_1^2/c_j^2\notin\mathbb Q$, then, for fixed $x\in[0,1]^d$ and $z\in Z_1$, the equation
\begin{equation}
  d(n,j;x,z)=d(m,1;x,0)
\end{equation}
has at most four pairs $(n,m)\in\{1,\ldots,K\}^2$.
\end{claim}
\begin{proof}
We prove the stronger statement with $2^m$ and $2^n$ replaced by arbitrary positive integers $p$ and $q$. Expanding
$
 |x-pc_1\mu_1|^2=|x-z-qc_j\mu_j|^2
$
and dividing by $c_j^2$ gives
\begin{equation}\label{eq55}
  w+\ell p+\tau p^2+h q-q^2=0,
  \qquad \tau=\frac{c_1^2}{c_j^2},
\end{equation}
where
\begin{equation}
  w=\frac{|x|^2-|x-z|^2}{c_j^2},\qquad
  \ell=-\frac{2c_1x\cdot\mu_1}{c_j^2},\qquad
  h=\frac{2(x-z)\cdot\mu_j}{c_j}.
\end{equation}
Suppose five distinct integer pairs $(p_i,q_i)$ solve Equation~\ref{eq55}. Then
\begin{equation}\label{eq56}
  \begin{pmatrix}
  1&p_1&p_1^2&q_1\\
  \vdots&\vdots&\vdots&\vdots\\
  1&p_5&p_5^2&q_5
  \end{pmatrix}
  \begin{pmatrix}w\\ \ell\\ \tau\\ h\end{pmatrix}
  =
  \begin{pmatrix}q_1^2\\ \vdots\\ q_5^2\end{pmatrix}.
\end{equation}
The matrix has rank four. Otherwise its integer entries give a nonzero rational null vector $(\alpha_1,\alpha_2,\alpha_3,\alpha_4)$, so
$\alpha_1+\alpha_2p_i+\alpha_3p_i^2+\alpha_4q_i=0$ for all $i$. If $\alpha_4=0$, there are at most two possible $p_i$, and Equation~\ref{eq55} allows at most two $q_i$ for each, giving at most four pairs. If $\alpha_4\neq0$ and $\alpha_3\neq0$, then $q_i$ is a quadratic polynomial in $p_i$; substitution into Equation~\ref{eq55} gives a polynomial of degree four with leading coefficient $-(\alpha_3/\alpha_4)^2\neq0$, hence at most four pairs. If $\alpha_4\neq0$ and $\alpha_3=0$, then $q_i=-(\alpha_1+\alpha_2p_i)/\alpha_4$. Substitution gives a quadratic polynomial in $p_i$ whose leading coefficient is $\tau-(\alpha_2/\alpha_4)^2\neq0$, since $\tau$ is irrational. This again allows at most two pairs. All cases contradict five solutions, proving the rank claim. A nonsingular four-row submatrix of Equation~\ref{eq56} has integer entries and integer right-hand side, so its unique solution is rational. In particular $\tau\in\mathbb Q$, another contradiction.
\end{proof}

\begin{claim}\label{claim:lem5_3}
For each $z\in Z_0$, outside a countable exceptional set of values $c_1\in(0,2^{-K})$, the equation
\begin{equation}
  d(n,1;x,z)=d(m,1;x,0)
\end{equation}
has at most four pairs $(n,m)\in\{1,\ldots,K\}^2$, simultaneously for every $x\in[0,1]^d$.
\end{claim}
\begin{proof}
Write $u=2^n$, $v=2^m$, $r=v-u$, $s=\mu_1\cdot z\neq0$, and $c=c_1$. Direct expansion of
$|x-cu\mu_1-z|^2=|x-cv\mu_1|^2$
gives
\begin{equation}\label{eq59}
  A-Br+c\,r(u+v)=2su,\qquad
  A=\frac{2x\cdot z-|z|^2}{c},\quad B=2x\cdot\mu_1.
\end{equation}
For fixed $A,B,c$, distinct solutions have distinct signed differences $r$. Indeed, a nonzero difference of two powers of two uniquely determines the ordered pair: its sign determines the order, its $2$-adic valuation determines the smaller exponent, and its odd factor determines the exponent gap. If $r=0$, Equation~\ref{eq59} becomes $A=2su$, which permits at most one diagonal pair because $s\neq0$.

Fix five distinct pairs $(u_i,v_i)$ of powers of two. We show that at most one value of $c$ can make Equation~\ref{eq59} hold for those pairs with some real $A,B$. If both $c$ and $c'\neq c$ do so, subtracting the two systems will give constants $\alpha,\beta$ with
\begin{equation}
  r_i(u_i+v_i)=\alpha+\beta r_i,\qquad 1\leq i\leq5.
\end{equation}
Substitution into either system in Equation~\ref{eq59}, using $s\neq0$, will then give $u_i=\gamma+\lambda r_i$ for constants $\gamma,\lambda$, and hence $u_i+v_i=2\gamma+(2\lambda+1)r_i$. The five differences $r_i$ are distinct, so the quadratic polynomial
\begin{equation}\label{eq61}
  (2\lambda+1)r^2+(2\gamma-\beta)r-\alpha
\end{equation}
will have five roots. It must be identically zero, implying $u_i+v_i=2\gamma$ for all $i$. A fixed positive integer has at most one expression as a sum of two powers of two up to permutation, so there can be at most two ordered pairs, a contradiction. There are only finitely many five-tuples of indices $1\leq n,m\leq K$; excluding their possible exceptional values of $c_1$ proves the claim.
\end{proof}

\begin{claim}\label{claim:lem5_4}
For $c_1>0$ and fixed $x\in[0,1]^d$, the equation
\begin{equation}
  d(n,1;x,0)=d(m,1;x,0),\qquad n\neq m,
\end{equation}
has at most one unordered pair $\{n,m\}$. Hence at most two target indices are involved in such collisions.
\end{claim}
\begin{proof}
After cancellation of the identical norms, the equation becomes
\begin{equation}
  x\cdot\mu_1=\frac{c_1}{2}(2^n+2^m).
\end{equation}
The right-hand sum of two powers of two has a unique unordered representation, as follows from its binary expansion. The case $n=m$ is excluded because it is the identical pair, not a collision with another centre.
\end{proof}

Choose $c_1,\ldots,c_D$ successively. For each ray, Claim~\ref{claim:lem5_3} excludes a countable set depending only on that ray's direction and $Z_0$. Once $c_1,\ldots,c_{j-1}$ have been chosen, also exclude the countable set of $c_j$ for which $c_j^2/c_i^2\in\mathbb Q$ for some $i<j$. Every remaining interval $(0,2^{-K})$ contains an admissible choice. Thus the same-ray shifted bound holds on every ray, and all distinct-ray ratios are irrational. The bound in Claim~\ref{claim:lem5_2} depends only on that irrationality and remains valid after subsequent choices.

Fix $x$ and a target ray $j$. Let $S_{j',z}(x)$ be the target indices $m$ for which a nonidentical competitor $(n,j',z)$ has $d(n,j';x,z)=d(m,j;x,0)$. Let $S'_{k,z}(x)$ be those $m$ for which $|x-\nu_k-z|^2=d(m,j;x,0)$. Claims~\ref{claim:lem5_2}--\ref{claim:lem5_4}, with the ray labels interchanged where necessary, give $\#S_{j',z}(x)\leq4$; Claim~\ref{claim:lem5_1} gives $\#S'_{k,z}(x)\leq2$. Therefore the number of excluded target indices is at most
\begin{equation}
  \sum_{j'=1}^D\sum_{z\in Z_1}\#S_{j',z}(x)
  +\sum_{k=1}^N\sum_{z\in Z_1}\#S'_{k,z}(x)
  \leq (4D+2N)|Z_1|=K-4.
\end{equation}
At least four indices remain, and they satisfy both conditions of Lemma~\ref{lem:ext_c_i_torus}. Since $x$ and $j$ were arbitrary, the lemma follows.
\end{proof}

We now prove Lemma~\ref{lem:ext_on_torus}. Use the parameters of Lemma~\ref{lem:ext_c_i_torus} and set
\begin{equation}
  S=\{v(n,j):1\leq n\leq K,\ 1\leq j\leq D\}.
\end{equation}
The irrational pairwise squared ratios make these $DK$ centres distinct: equality of two centres from different rays, together with $|\mu_j|=1$, will make the corresponding squared ratio a power of four. Because each $\mu_j$ has strictly positive coordinates and $2^nc_j<1$, every $v(n,j)$ lies in $(0,1)^d$. The original representatives $\nu_k$ lie in $[0,1)^d$. Let $W=\{\nu_1,\ldots,\nu_N\}\cup S=\{w_1,\ldots,w_G\}\subset[0,1]^d$, combining coincident centres if necessary. For $0<\delta<1$, all combined weights $b_k$ are strictly positive, and the mixture has density
\begin{equation}
  P_0(x)=\frac1{(2\pi s_0^2)^{d/2}}
  \sum_{k=1}^G\sum_{z\in\mathbb Z^d}
  b_k\exp\!\left(-\frac{|x+z-w_k|^2}{2s_0^2}\right).
\end{equation}
For $f=0$, $H=I_d$, the forward equation is the heat equation with diffusivity $1/2$, so
\begin{equation}
  P(x,t)=\frac1{(2\pi(s_0^2+t))^{d/2}}
  \sum_{k=1}^G\sum_{z\in\mathbb Z^d}
  b_k\exp\!\left(-\frac{|x+z-w_k|^2}{2(s_0^2+t)}\right),
  \qquad 0\leq t\leq T.
\end{equation}
The Gaussian series and all its spatial derivatives converge normally on compact positive-time strips. In particular $P\in C^{1,2}((0,T)\times\mathbb{T}^d)$, and its spatial two-jet is continuous at each $t>0$.

Put $u_{z,k}=x+z-w_k$ and $v=s_0^2+t$. Direct differentiation gives
\begin{equation}
  \nabla P(x,t)=\frac1{(2\pi v)^{d/2}}
    \sum_{k,z}b_ke^{-|u_{z,k}|^2/(2v)}
    \left(-\frac{u_{z,k}}v\right),
\end{equation}
and
\begin{equation}
  \nabla^2P(x,t)=\frac1{(2\pi v)^{d/2}}
    \sum_{k,z}b_ke^{-|u_{z,k}|^2/(2v)}
    \left(\frac{u_{z,k}u_{z,k}^T}{v^2}-\frac{I_d}{v}\right).
\end{equation}
Fix $x\in[0,1]^d$. If it is not non-degenerate, a nonzero scalar $a$, vector $b$, and symmetric matrix $C$ will satisfy
\begin{equation}
  aP(x,t)+b\cdot\nabla P(x,t)+C:\nabla^2P(x,t)=0,
  \qquad 0<t<T.
\end{equation}
After multiplying by the positive factor $(2\pi v)^{d/2}$, this becomes
\begin{equation}
  0=\sum_{k=1}^G\sum_{z\in\mathbb Z^d}
  b_ke^{-|u_{z,k}|^2/(2v)}
  \left(a(z,k)+\frac{b(z,k)}v+\frac{c(z,k)}{v^2}\right),
\end{equation}
where $a(z,k)=a$, $b(z,k)=-b\cdot u_{z,k}-\operatorname{tr}C$, and $c(z,k)=u_{z,k}^TCu_{z,k}$.

For complex $y$ with $\operatorname{Re}y>0$, define
\begin{equation}
  g(y)=\sum_{k=1}^G\sum_{z\in\mathbb Z^d}
  b_ke^{-y|u_{z,k}|^2/2}
  \bigl(a(z,k)+b(z,k)y+c(z,k)y^2\bigr).
\end{equation}
This series converges normally on the open right half-plane. Indeed, for a compact set $K_*$ there, let $h=\inf_{y\in K_*}\operatorname{Re}y>0$ and $M=\sup_{y\in K_*}|y|<\infty$. Since $x,w_k\in[0,1]^d$,
\begin{equation}
  |a(z,k)|+|b(z,k)|+|c(z,k)|\leq C(1+|z|^2),
  \qquad |u_{z,k}|^2\geq\tfrac12|z|^2-C,
\end{equation}
with constants independent of $z,k$. Each summand is consequently bounded on $K_*$ by $C_{K_*}(1+|z|^2)e^{-h|z|^2/4}$, whose lattice sum is finite. The identity above gives $g(1/(s_0^2+t))=0$ for $0<t<T$. These real values form an interval inside $\operatorname{Re}y>0$; the identity theorem therefore gives $g\equiv0$ throughout that half-plane.

Split $g=g_{\mathrm{near}}+h_{\mathrm{tail}}$, where the near sum has $z\in Z_1$ and the tail has $z\in\mathbb Z^d\setminus Z_1$.

\begin{lemma}\label{lem:lem5_tail_bound}
For every $\eta>0$ there is $C_\eta<\infty$ such that
\begin{equation}
  |h_{\mathrm{tail}}(y)|\leq C_\eta e^{-d^2y/2},
  \qquad y\geq\eta,\quad y\in\mathbb R.
\end{equation}
\end{lemma}
\begin{proof}
Write $q_{z,k}=|x+z-w_k|^2$. If $z\notin Z_1$, some coordinate of $z$ has absolute value at least $d+2$. Since $x-w_k\in[-1,1]^d$,
\begin{equation}
  q_{z,k}\geq(d+1)^2,\qquad q_{z,k}-d^2\geq2d+1.
\end{equation}
The coefficient definitions give
$
 |a(z,k)|+|b(z,k)|+|c(z,k)|\leq C(1+q_{z,k}).
$
For $y\geq\eta$ and $r\geq2d+1$, the quantities $y^m e^{-yr/4}$, $m=0,1,2$, are uniformly bounded by a constant depending on $\eta$. Thus
\begin{equation}
  e^{-yq_{z,k}/2}
  |a(z,k)+b(z,k)y+c(z,k)y^2|
  \leq C_\eta e^{-d^2y/2}
       (1+q_{z,k})e^{-\eta(q_{z,k}-d^2)/4}.
\end{equation}
The sum of the last factors is finite. To see this, let $|z|_\infty=M\geq d+2$. There are $O(M^{d-1})$ lattice points in this shell, while
\begin{equation}
  (M-1)^2\leq q_{z,k}\leq d(M+1)^2.
\end{equation}
The shell sum is bounded by a constant times
$
 \sum_{M=d+2}^{\infty}M^{d+1}
 e^{-\eta((M-1)^2-d^2)/4}<\infty.
$
There are only finitely many $k$, so summation proves the lemma.
\end{proof}

\begin{lemma}\label{lem:lem5_exp_zero}
Let $d_1,\ldots,d_L$ be distinct nonnegative numbers, let $d'>0$, and suppose
\begin{equation}
  \sum_{\ell=1}^L e^{-d_\ell y}
  (A_\ell+B_\ell y+C_\ell y^2)+h_1(y)=0,
  \qquad y\geq\eta>0,
\end{equation}
where $|h_1(y)|\leq Ce^{-d'y}$. Then $A_\ell=B_\ell=C_\ell=0$ whenever $d_\ell<d'$.
\end{lemma}
\begin{proof}
Order the exponents increasingly and put $m=\#\{\ell:d_\ell<d'\}$. If $m=0$, there is nothing to prove. Multiply the identity by $e^{d_1y}$. All terms with larger exponents and the tail tend to zero as $y\to\infty$, so the polynomial $A_1+B_1y+C_1y^2$ tends to zero. Its three coefficients therefore vanish. Remove that term and repeat through index $m$, including the case $m=L$. The argument also applies when $d_1=0$.
\end{proof}

Group the finitely many terms of $g_{\mathrm{near}}$ by their squared distance $q=|x+z-w_k|^2$. Lemmas~\ref{lem:lem5_tail_bound} and \ref{lem:lem5_exp_zero}, applied with exponent $q/2$ and threshold $d^2/2$, show that each grouped coefficient of $1,y,y^2$ vanishes whenever $q<d^2$.

For each direction $j$, choose four indices $n_i$ from Lemma~\ref{lem:ext_c_i_torus} and put $w(i,j)=2^{n_i}c_j\mu_j$. Every coordinate of this constructed centre lies strictly between zero and one, so $|x-w(i,j)|^2<d\leq d^2$. It may be zero; the preceding lemma explicitly permits that. Conditions 1 and 2 of Lemma~\ref{lem:ext_c_i_torus} say that no other centre and lattice shift in $Z_1$ has this distance. The sign of the lattice shift in the definition of $d(n,j;x,z)$ is immaterial here because $Z_1=-Z_1$. Hence the corresponding grouped term consists only of $(w(i,j),0)$. Its weight is positive, so
\begin{equation}
  a=0,\qquad
  -b\cdot(x-2^{n_i}c_j\mu_j)-\operatorname{tr}C=0,\qquad
  (x-2^{n_i}c_j\mu_j)^TC(x-2^{n_i}c_j\mu_j)=0.
\end{equation}
The four values $2^{n_i}c_j$ are distinct. The last expression is a quadratic polynomial in that value; three of its zeros imply $\mu_j^TC\mu_j=0$. The middle expression is affine; two zeros imply $b\cdot\mu_j=0$. Since the matrices $\mu_j\mu_j^T$ span $\mathrm{Sym}_d$ and the vectors $\mu_j$ span $\mathbb R^d$, we obtain $C=0$ and $b=0$, contradicting the choice of $(a,b,C)\neq0$. This proves Lemma~\ref{lem:ext_on_torus}.

Choose $0<\theta<1$ so small that $2\theta<\varepsilon/2$. Apply Lemma~\ref{lem:ext_on_torus} with $\delta=\theta$ and set
\begin{equation}
  \rho_0=(1-\theta)\rho_L+\theta\rho_{(S,s_0)}.
\end{equation}
Then every point is non-degenerate, and
\begin{equation}
  \|\rho_0-\rho\|_{L^1}
  \leq\|\rho_L-\rho\|_{L^1}
     +\theta\|\rho_{(S,s_0)}-\rho_L\|_{L^1}
  <\varepsilon/8+2\theta<\varepsilon.
\end{equation}

It remains to obtain an $L^1$ neighborhood of $\rho_0$. Choose $0<t_0<t_1<T$. For complex $t$ with $\operatorname{Re}(s_0^2+t)>0$, choose the holomorphic branch of $(s_0^2+t)^{-d/2}$. On every compact subset of this half-plane, $\operatorname{Re}(1/(s_0^2+t))$ has a positive lower bound. Thus the explicit Gaussian series above, together with its first two spatial derivatives, converges normally there and is holomorphic in $t$. In particular $t\mapsto G(x,t;0,I_d,\rho_0)$ is real analytic for each fixed $x$ and $t>0$. If its values for $t\in[t_0,t_1]$ fail to span $\mathbb R^D$, a nonzero linear functional will annihilate the jet throughout that interval. Real analyticity will make it vanish throughout $(0,T)$, contradicting the non-degenerate property. Thus each $x$ has $D$ spanning witness times in $[t_0,t_1]$.

For $x\in\mathbb{T}^d$ and $\mathbf t=(t_1',\ldots,t_D')\in[t_0,t_1]^D$, let $R(x,\mathbf t)$ be the distance, in the maximum column norm, from the tuple
$
  (G(x,t_1';0,I_d,\rho_0),\ldots,G(x,t_D';0,I_d,\rho_0))
$
to the closed set of rank-deficient $D$-tuples. The distance is attained in finite dimension and is positive exactly when the displayed vectors span. Distance to a closed set is Lipschitz in its argument; joint continuity of the heat jet therefore makes $R$ jointly continuous in $x,\mathbf t$. Set
\begin{equation}
  Q(x)=\max_{\mathbf t\in[t_0,t_1]^D}R(x,\mathbf t).
\end{equation}
Compactness of the time cube makes $Q$ continuous. It is positive at every $x$, and compactness of $\mathbb{T}^d$ gives
\begin{equation}
  q_*:=\min_{x\in\mathbb{T}^d}Q(x)>0.
\end{equation}

For any $\rho_v\in\mathcal P_{L^1}(\mathbb{T}^d)$ and $t>0$, write the periodic heat kernel and its first two spatial derivatives as
\begin{equation}
\begin{aligned}
  K_0(x,y,t)
    &=\sum_{z\in\mathbb Z^d}\gamma_t(x+z-y),\\
  K_1(x,y,t)
    &=\sum_{z\in\mathbb Z^d}
      \left(-\frac{x+z-y}{t}\right)\gamma_t(x+z-y),\\
  K_2(x,y,t)
    &=\sum_{z\in\mathbb Z^d}
      \left(\frac{(x+z-y)(x+z-y)^T}{t^2}
            -\frac{I_d}{t}\right)\gamma_t(x+z-y),
\end{aligned}
\qquad
  \gamma_t(u)=\frac{e^{-|u|^2/(2t)}}{(2\pi t)^{d/2}}.
\end{equation}
These series converge normally with the derivatives needed for the heat equation on each compact positive-time strip. Consequently $P(\cdot,\cdot;0,I_d,\rho_v)\in C^{1,2}((0,T)\times\mathbb{T}^d)$, and
\begin{equation}
  G(x,t;0,I_d,\rho_v)
  =\int_{\mathbb{T}^d}
    \bigl(K_0,K_1,\operatorname{upper}(K_2)\bigr)(x,y,t)
    \rho_v(y)\,dy.
\end{equation}
In particular,
\begin{equation}
  B:=\sup_{\substack{x,y\in\mathbb{T}^d\\t_0\leq t\leq t_1}}
  \left\|\bigl(K_0,K_1,\operatorname{upper}(K_2)\bigr)(x,y,t)\right\|
  <\infty
\end{equation}
and, uniformly in $x$ and $t\in[t_0,t_1]$,
\begin{equation}
  \|G(x,t;0,I_d,\rho_1)-G(x,t;0,I_d,\rho_0)\|
  \leq B\|\rho_1-\rho_0\|_{L^1}.
\end{equation}
Let $r=q_*/(4B)>0$. For each $x$, choose a time tuple attaining $Q(x)$. If $\rho_1\in\mathcal P_{L^1}(\mathbb{T}^d)$ and $\|\rho_1-\rho_0\|_{L^1}<r$, every column of its jet tuple is perturbed by less than $q_*/4<R(x,\mathbf t)$. The tuple still spans $\mathbb R^D$. Thus every $x$ is non-degenerate for $(0,I_d,\rho_1)$. The positive-time heat-kernel regularity just established allows Proposition~\ref{prop:main1-rank} to apply, so this triple is identifiable on $[0,T]$.

Finally, take the union $\mathcal U$ of all relative $L^1$ balls obtained by this construction. Each of their points is identifiable, so $\mathcal U$ is an open subset of the identifiable initial densities. The construction puts one of its centres within every prescribed $L^1$ distance of every continuous probability density. Continuous probability densities are dense in $\mathcal P_{L^1}(\mathbb{T}^d)$ by periodic mollification. Hence $\mathcal U$ is dense, as claimed.
\end{proof}

\end{document}